\documentclass[11pt,reqno]{amsart}
\usepackage[letterpaper,margin=1.08in]{geometry}
\usepackage{amsmath,amssymb,amsthm,mathtools}
\usepackage{microtype}
\usepackage[hidelinks,bookmarksnumbered]{hyperref}
\hypersetup{pdftitle={Quadratic testing for the Hilbert transform and the Riesz transform},
pdfauthor={Ji Li, Eric T. Sawyer, Chun-Yen Shen, Brett D. Wick},
pdfsubject={Two-weight inequalities for the Hilbert and Riesz transforms},
pdfkeywords={Hilbert transform, Riesz transform, quadratic testing, two-weight inequalities, Tb theorem},
bookmarksopen=true,bookmarksopenlevel=1}
\newtheorem{theorem}{Theorem}[section]
\newtheorem{proposition}[theorem]{Proposition}
\newtheorem{lemma}[theorem]{Lemma}
\newtheorem{corollary}[theorem]{Corollary}
\newtheorem*{corollaryplain}{Corollary}
\theoremstyle{remark}
\newtheorem{remark}[theorem]{Remark}
\numberwithin{equation}{section}
\newcommand{\R}{\mathbb R}
\newcommand{\one}{\mathbf 1}
\newcommand{\s}{\sigma}
\newcommand{\w}{\omega}
\newcommand{\T}{\mathfrak T}
\newcommand{\N}{\mathfrak N}
\newcommand{\A}{\mathcal A}
\newcommand{\cN}{\mathcal N}
\newcommand{\cT}{\mathcal T}
\newcommand{\cM}{\mathcal M}
\newcommand{\G}{\mathcal G}
\newcommand{\loc}{\mathrm{loc}}
\newcommand{\out}{\mathrm{out}}
\newcommand{\av}[1]{\langle #1\rangle}
\newcommand{\vn}[3]{\left\|#1\right\|_{L^{#2}(#3;\ell^2)}}
\newcommand{\nm}[3]{\left\|#1\right\|_{L^{#2}(#3)}}
\newcommand{\PP}{\mathfrak P}

\newcommand{\step}[1]{\par\smallskip\noindent\emph{#1.}\enspace}
\DeclareMathOperator{\dist}{dist}
\newcommand{\cP}{\mathcal P}
\newcommand{\cD}{\mathcal D}
\newcommand{\cB}{\mathcal B}
\DeclareMathOperator{\ch}{ch}
\DeclareMathOperator{\supp}{supp}
\DeclareMathOperator{\ran}{ran}
\newcommand{\Pn}{\mathcal P_n}
\newcommand{\proofstep}[1]{%
  \par\medskip\noindent\emph{#1}\par\nobreak\smallskip\noindent\ignorespaces}
\allowdisplaybreaks[2]
\title[Quadratic testing for the Hilbert and Riesz transforms]{Quadratic testing for the Hilbert transform and the Riesz transforms}

\author[J. Li]{Ji Li}
\address{School of Mathematical and Physical Sciences, Macquarie University,
NSW 2109, Australia}
\email{ji.li@mq.edu.au}

\author[E. T. Sawyer]{Eric T. Sawyer}
\address{Department of Mathematics and Statistics, McMaster University,
Hamilton, Ontario L8S 4K1, Canada}
\email{sawyer@mcmaster.ca}

\author[C.-Y. Shen]{Chun-Yen Shen}
\address{Department of Mathematics, National Taiwan University,
Taipei 10617, Taiwan}
\email{cyshen@math.ntu.edu.tw}

\author[B. D. Wick]{Brett D. Wick}
\address{Department of Mathematics, Washington University in St. Louis,
St. Louis, MO 63130, USA}
\email{bwick@wustl.edu}



\date{}
\begin{document}
\begin{abstract}

Let $1<p<\infty$ and let $\s$ and $\w$ be two positive Radon
measures on $\R^n$, $n\ge1$. We prove that the two local quadratic
testing conditions on cubes are necessary and sufficient for the
two-weight $L^p$ inequality for the Riesz transform. The
measures may have common point masses. For $p=2$, our result
includes the recent two-weight $T1$ theorem of Li, Shen, Volberg
and Wick. We consider both the uniform estimate for the truncations
and the estimate for a given pair of formal adjoints.
For $n=1$ we obtain the two characterizations of the boundedness
of the Hilbert transform proposed by Hyt\"onen and Vuorinen.
We also show that on the real line the two quadratic
Muckenhoupt--Poisson conditions are equivalent to the two
quadratic testing conditions outside the intervals. For each
$n\ge2$ we give an example for which both Poisson conditions
hold and testing outside the cubes fails.

\end{abstract}
\vspace*{-4pt}
\maketitle

\setcounter{tocdepth}{2}
\begingroup
\vspace*{-21pt}
\small
\setlength{\baselineskip}{9.6pt}
\let\plainentry\tocsection
\renewcommand{\tocsection}[3]{\textbf{\plainentry{#1}{#2}{#3}}}
\renewcommand{\tocsubsection}[3]{\hspace*{2em}\plainentry{#1}{#2}{#3}}
\tableofcontents\removelastskip
\endgroup
\newpage

\section{Introduction}\label{intro}
The aim of this article is to characterize the pairs of positive
Radon measures $\s$ and $\w$ on $\R^n$ for which the Riesz
transform is bounded from $L^p(\s)$ to $L^p(\w;\R^n)$, where
$n\ge1$ and $1<p<\infty$.

For $n\geq1$, let $K(z)=z/|z|^{n+1}$ for $z\ne0$. For $0<a<b$ we write
$$
 R_\s^{a,b} f(x)=\int_{a<|x-y|<b} K(x-y)f(y)\,d\s(y),\qquad
 \N_p=\sup_{0<a<b}\|R_\s^{a,b}\|_{L^p(\s)\to L^p(\w;\R^n)} .
$$

We first recall the local quadratic testing condition. Denote by
$\T_{p,\loc}$ the smallest constant such that
\begin{equation}\label{test}
 \vn{(c_i\one_{Q_i}R_\s^{a,b}\one_{Q_i})_i}{p}{\w}
 \le\T_{p,\loc}\vn{(c_i\one_{Q_i})_i}{p}{\s}.
\end{equation}
Here $\{Q_i\}$ is any finite collection of bounded closed cubes of
positive side length with sides parallel to the coordinate axes,
and $\{c_i\}$ is any finite sequence of scalars. We use the Euclidean
norm of $R_\s^{a,b}\one_{Q_i}$ in the square sum. In \eqref{test}
the same $a,b$ are used for all $i$ and the constant is independent
of $a,b$.

Omitting the factor $\one_{Q_i}$ in front of $R_\s^{a,b}$ in
\eqref{test}, we obtain the global quadratic testing condition.
We denote the corresponding constant by $\T_p$. Interchanging
$\s$ and $\w$ and replacing $p$ by $p'=p/(p-1)$, we denote the
two constants by $\T^*_{p',\loc}$ and $\T^*_{p'}$, respectively.

\begin{theorem}\label{thm}
Let $n\ge1$ and $1<p<\infty$. Then
$$
 \N_p\simeq_{n,p}\T_{p,\loc}+\T^*_{p',\loc}
       \simeq_{n,p}\T_p+\T^*_{p'} .
$$
Here $\s$ and $\w$ may have common atoms. Moreover, for any finite
sequence of functions $f_i\in L^p(\s)$ and any $0<a_i<b_i$, we have
$$
 \vn{(R_\s^{a_i,b_i}f_i)_i}{p}{\w}
 \lesssim_{n,p}(\T_{p,\loc}+\T^*_{p',\loc})\vn{(f_i)_i}{p}{\s}.
$$
The same conclusions hold for the smooth truncations defined in
Section~\ref{hilbert}.
\end{theorem}

In \eqref{test} we use the same two radii for all the cubes.
In the last inequality of Theorem~\ref{thm} both radii may
depend on $i$.

For $p=2$ it suffices to test on one cube at a time. Indeed,
we square the estimates for the individual cubes and add them.
On the line, Lacey, Sawyer, Shen and Uriarte-Tuero \cite{LSSU}
and Lacey \cite{Lacey} proved the two-weight $L^2$ theorem for
the Hilbert transform for measures with no common point masses.
Hyt\"onen \cite{Hyt} proved it for general measures.
Sawyer and Wick showed that the two local testing conditions
alone suffice. See \cite[Corollary~4]{SawyerReprise}.

For $n\ge2$, Lacey and Wick \cite{LW} proved a two-weight $L^2$
theorem for the Riesz transform under a geometric condition on
the measures. For measures with no common point masses, Sawyer,
Shen and Uriarte-Tuero \cite{SSUrev} proved a two-weight $L^2$
theorem for fractional singular integrals under an energy side
condition. They later showed in \cite{SSUenergy} that the energy
conditions are not necessary for boundedness.
Li, Shen, Volberg and Wick \cite[Theorem~1.1 and the last remark
in Section~10]{V} proved the case $p=2$ of Theorem~\ref{thm} in
all dimensions, allowing common point masses. Here we treat the
case $p\ne2$.

For $1<p<\infty$, Hyt\"onen and Vuorinen conjectured in
\cite[Conjecture~4.2]{HV} that the two global quadratic testing
conditions characterize the boundedness of the Hilbert transform.
They also proposed in \cite[(4.10)]{HV} a characterization in
terms of the two local quadratic testing conditions, the two
quadratic Muckenhoupt--Poisson conditions and a quadratic weak
boundedness condition on adjacent intervals. Sawyer and Wick
\cite{SWH} proved versions of these two results for $4/3<p<4$
under extended energy conditions when the measures have no common
point masses.

On the line Theorem~\ref{thm} proves the global testing
conjecture for the truncations. Theorem~\ref{formal} gives
the result for a given pair of formal adjoints. In Section~\ref{sec:further} we show
that the two local tests imply both Poisson conditions and
quadratic weak boundedness. This also answers the question
following \cite[(4.10)]{HV}. For disjoint adjacent intervals
we give a direct proof of quadratic weak boundedness from the
two Poisson conditions alone in Section~\ref{sec:outside-line}.

For the two-weight $L^p$ inequality for Riesz transforms with
doubling measures, see Sawyer and Wick \cite{SW} and Alexis,
Luna-Garcia, Sawyer and Uriarte-Tuero \cite{ALSU}.

We note a difference between the Hilbert transform and the vector
Riesz transform. If $u<v$ and $y\notin[u,v]$, then
$$
 \frac1{u-y}-\frac1{v-y}=\frac{v-u}{(u-y)(v-y)}>0 .
$$
Thus integrating over $y>v$ gives a lower bound for the integral
over $\R\setminus[u,v]$.

For $n\ge2$ consider $\delta_{e_1}+n\delta_{e_2}$, where
$e_1,e_2$ are the first two coordinate vectors. We have
$$
 DK(e_1)e_1=-ne_1,\qquad DK(e_2)e_1=e_1 .
$$
Since $DK$ is even, the terms of order $t$ in
$K(te_1-e_1)+nK(te_1-e_2)$ cancel. The change from $0$ to
$te_1$ is therefore $O(t^2)$ for the two masses together and
of order $|t|$ for either mass alone.

\subsection*{Idea of the proof of Theorem~\ref{thm}}
We explain how to obtain the sequence inequality from the two
local testing conditions for $p>2$. Let $r=(p/2)'$. By duality
it suffices to estimate $\sum_i\int_{\R^n}|R_\s^{a_i,b_i}f_i|^2v_0\,d\w$
for $v_0\ge0$ with $\|v_0\|_{L^r(\w)}\le1$.

\medskip
\noindent{Step 1. The choice of the two weights.}

In Section~\ref{factor} we choose $u,v>0$ with $v\ge v_0$ and
$\|u\|_{L^r(\s)}+\|v\|_{L^r(\w)}\le C_{n,p}$. Put
$$
 d\mu=u^{-1}\,d\s,\qquad d\nu=v\,d\w.
$$
Since $R_\s^{a,b}f=R_\mu^{a,b}(uf)$ and
$\|uf\|_{L^2(\mu)}^2=\int_{\R^n}|f|^2u\,d\s$, we need only
prove the two-weight $L^2$ inequality for $\mu,\nu$ uniformly
in $v_0,a,b$. We then sum in $i$ and apply H\"older's inequality
to $\sum_i|f_i|^2$ and $u$.

We first take weak limits in the two tests along a common
sequence of truncations. We obtain $v$ from $v_0$ by the Rubio
de Francia iteration. For this $v$, taking $c_i=\sqrt{\lambda_i}$
in \eqref{test} and its dual allows us to sum the squares with
arbitrary $\lambda_i\ge0$. By separation and weak compactness
we obtain $u_1$ for the first inequality in \eqref{mixed} and
$u_2$ for the second, both independent of $Q$. Since increasing
$u$ preserves both inequalities, we apply the same iteration
to $u_1+u_2$. See Lemma~\ref{weight}.

\medskip
\noindent{Step 2. Reduction to the two-weight $Tb$ theorem.}

Since $u\,d\mu=d\s$ and $v^{-1}\,d\nu=d\w$, the original tests on
$\one_Q$ give tests on $u\one_Q$ and $v^{-1}\one_Q$ for the new
measures. In the local $Tb$ theorem of Sawyer, Shen and
Uriarte-Tuero \cite{SSU} for the Hilbert transform, the testing
functions may vary from interval to interval. Here the same
two functions suffice for all cubes.

We prove the two one-tailed estimates for $\mu,\nu$ in
Section~\ref{tails} and pass from the weak limits to arbitrary
truncations in Section~\ref{finish}. We can then apply
Theorem~\ref{Tb} to obtain Theorem~\ref{thm} in Section~\ref{sec:two-tests}.

\medskip
\noindent{Step 3. The two changes of measure.}

This is the main step in passing from $p=2$ to $p>2$.
In Section~\ref{sec:tbside} we prove Theorem~\ref{Tb} by applying
Lemma~\ref{lem:tbside} twice. Starting with the tests on indicators,
we first replace $\one_Q$ by $v^{-1}\one_Q$ on the $\nu$ side.
The constant is independent of $\mu$. We can therefore change
$\mu$ while keeping $\nu$ and $v^{-1}$ fixed.

Let $m_Q$ be the average of $u$ over $Q$ with respect to $\mu$.
Testing on $\one_Q$ for $(u/m_Q)\,d\mu$ amounts to testing on
$u\one_Q/m_Q$ for $\mu$. To control the opposite test we use
$\min\{u/m_Q,M\}\,d\mu$. On small cubes $A$ with $m_A\le\kappa m_Q$
the reverse H\"older inequality controls the error. On those with
$m_A>\kappa m_Q$ we suppress the kernel near the diagonal.
Since we use the same $u$ on every cube, summing
$\kappa m_Q\mu(A)<\int_Au\,d\mu$ over the maximal such cubes
in $Q$ gives $\sum_A\mu(A)\le\mu(Q)/\kappa$ in each of the $15^n$ grids.
We estimate the integral over their union before changing $\mu$.
The bound is independent of $M$, so we choose $\kappa$ first and then $M$.

\medskip
\noindent{Step 4. Reduction to polynomial testing.}

For Step~3 we need an estimate for the suppressed Riesz
transforms uniform in the suppression function. We state it as
Theorem~\ref{thm:main} in Section~\ref{sec:suppressed}. Following
\cite{V}, we use cancellation up to degree $n$ to sum over the
larger cubes. In Section~\ref{ordered} we deduce the $L^2$ bound
from the two one-tailed conditions and testing on polynomials
of degree at most $n$.

\medskip
\noindent{Step 5. From indicators to polynomials.}

On the line we write $p(y)=p(x)+p'(x)(y-x)$. We use the test on
indicators for the first term and $|(y-x)k(x,y)|\le C$ and
\eqref{eq:off} for the second. This gives Corollary~\ref{cor:line}
in Section~\ref{sec:affine}.

For $n\ge2$ we prove the polynomial tests in Section~\ref{induction}.
Away from the zero sets of the polynomial and its nonzero first
partial derivatives we use the tests on indicators. For the
remaining integral we argue by induction on the dimension of
the exceptional set. On a graph of dimension $d$ we use polynomials
in the $d$ horizontal variables. A nonzero polynomial in these
variables vanishes on a set of dimension at most $d-1$. Both measures stay on $\R^n$.

\medskip
This paper is organized as follows. In Sections~\ref{sec:reduction}
and~\ref{sec:tbside} we reduce Theorem~\ref{thm} to
Theorem~\ref{thm:main}, which we prove in
Sections~\ref{sec:suppressed}--\ref{induction}. In
Section~\ref{sec:further} we treat a given pair of formal
adjoints, the Poisson conditions, weak boundedness and testing
outside the cubes.

\section{Reduction of Theorem~\ref{thm} to a two-weight \texorpdfstring{$Tb$}{Tb} theorem}\label{sec:reduction}
We first state the $L^2$ estimate we need. We use one testing
function for each measure.

\subsection{The testing conditions at exponent two}\label{hilbert}
Let $\chi$ be a fixed smooth nondecreasing function on $[0,\infty)$
which is zero on $[0,1]$ and one on $[2,\infty)$. We denote by
$S_\mu^{a,b}$ the operator with kernel $\chi(|z|/a)\chi(b/|z|)K(z)$
for $z\ne0$ and zero at $z=0$.

For $z_0\in\R^n$ and an odd positive integer $d$, let
$$
 \G_d=\{z_0+2^k(m+[0,d]^n): k\in\mathbb Z,\ m\in\mathbb Z^n\},
 \qquad \G=\bigcup_{d\in\{1,3,9,15,45\}}\G_d .
$$
We choose $z_0$ so that the boundary of each cube in $\G$ has
measure zero with respect to both $\s$ and $\w$. In fact, on
any compact set, at most countably many hyperplanes perpendicular
to a given coordinate axis have positive measure.

Note that, up to the boundaries, each $\G_d$ is the union of $d^n$
dyadic grids. To see this, we group the cubes of a given generation
according to the residue of $m$ modulo $d$. The residue at generation
$k$ is twice that at generation $k+1$ modulo $d$. Since $d$ is odd,
this determines the residues in both directions. We use half-open
cubes whenever we form a partition.

For two positive Radon measures $\mu,\nu$, let
$$
 \A(\mu,\nu)^2=
 \sup_Q\mu(Q)\int_{Q^c}\frac{d\nu(x)}{(\ell(Q)+|x-c_Q|)^{2n}}
 +\sup_Q\nu(Q)\int_{Q^c}\frac{d\mu(y)}{(\ell(Q)+|y-c_Q|)^{2n}} .
$$
Here $c_Q$ and $\ell(Q)$ denote the center and the side length of
$Q$. In the two one-tailed $A_2$ conditions the suprema are over
all cubes with sides parallel to the original axes. A product
is zero if the factor in front of the integral is zero. We
write $\A=\A(\mu,\nu)$ when the measures are clear.

For the tests below we take $Q\in\G_{15}=\{15J:J\in\G_1\}$.
In Section~\ref{sec:tbside} we shall test on $15J$ and take the
norm over $J$.
We assume $\mu(\partial Q)=\nu(\partial Q)=0$ for all such $Q$.
For $L\ge2$ and $g\in L^2_{\rm loc}(\mu)$, set
\begin{align*}
 \cN_L&=\sup_{0<a<b,\ b/a\le L}
          \|S_\mu^{a,b}\|_{L^2(\mu)\to L^2(\nu;\R^n)},\\
 \cT_L(g)&=\sup_{\substack{Q\in\G_{15}\\0<a<b,\ b/a\le L}}
       \frac{\nm{\one_Q S_\mu^{a,b}(g\one_Q)}{2}{\nu}}{\nm{g\one_Q}2\mu}.
\end{align*}
Interchanging $\mu$ and $\nu$ in the second supremum and
replacing $g$ by $g_*\in L^2_{\rm loc}(\nu)$ gives
$\cT_L^*(g_*)$. We omit quotients with zero denominator
throughout the paper.

Here and in Section~\ref{sec:tbside} we assume that $g>0$
$\mu$-almost everywhere and $g_*>0$ $\nu$-almost everywhere.
For $(h,\alpha)=(g,\mu)$ or $(g_*,\nu)$ put
$m_A=\av h_A^\alpha=\alpha(A)^{-1}\int_A h\,d\alpha$
for $A\in\G_{15}$ with $\alpha(A)>0$. We assume that there
exist $\delta>0$ and $C_h\ge1$ such that for all these $A$
and $0<t<1$,
\begin{equation}\label{eq:g-reg}
 \av{h^{2+\delta}}_A^\alpha\le C_h m_A^{2+\delta},\qquad
 \alpha\{x\in A:h(x)<t m_A\}\le C_h t^\delta\alpha(A).
\end{equation}

\begin{theorem}\label{Tb}
Suppose that \eqref{eq:g-reg} holds for both $(g,\mu)$ and
$(g_*,\nu)$. Then for each $L\ge2$,
$$
 \cN_L\le C\big(\A(\mu,\nu)+\cT_L(g)+\cT_L^*(g_*)\big).
$$
The constant $C$ depends only on $n$, the cutoff $\chi$ and
the constants in \eqref{eq:g-reg}. The exponents $\delta$ for $g$ and $g_*$
need not be the same.
\end{theorem}

We postpone the proof to Section~\ref{sec:tbside}. In truncating
$h$ from above we use the first inequality in \eqref{eq:g-reg}
to estimate the error. The second is used to estimate the integral
over $\{x\in A:h(x)<t m_A\}$ before dividing by $h$ on the
remaining part of $A$.

We first give an estimate on annuli. Denote the $L^2(\alpha)$
norm by $\|\cdot\|_{2,\alpha}$ and let
$\cM(Q)=\iint_{Q\times Q}\one_{\{x\ne y\}}\,d\mu(y)d\nu(x)$.
We claim that if $\cM(Q)\le B^2\ell(Q)^{2n}$ for all cubes $Q$,
then for each $s>0$,
\begin{equation}\label{ann}
 \|A_s^\mu\|_{L^2(\mu)\to L^2(\nu)}\lesssim_n B,\qquad
 A_s^\mu f(x)=s^{-n}\int_{s\le|x-y|<2s} f(y)\,d\mu(y).
\end{equation}
To see this, decompose $\R^n$ into half-open cubes of side
length $s$. For a fixed cube $I$ in this decomposition we need
only consider those cubes $J$ for which $s\le |x-y|<2s$ for
some $x\in I$ and $y\in J$. Denote the collection of all such
$J$ by $\mathcal J(I)$. Since the centers
of $I$ and $J$ differ by at most $3s$ in each coordinate, we have
$\#\mathcal J(I)\le7^n$. Also $J\in\mathcal J(I)$ if and only if
$I\in\mathcal J(J)$. For each such pair we choose a cube $P$ of
side length $8s$ containing $I$ and $J$. Then the square of the
Hilbert--Schmidt norm of $\one_I A_s^\mu\one_J$ is bounded by
$s^{-2n}\cM(P)\le 8^{2n}B^2$. Hence, by the Cauchy--Schwarz inequality,
$$
 \|A_s^\mu f\|_{2,\nu}^2
 \le 7^n\sum_I\sum_{J\in\mathcal J(I)}
                \|\one_I A_s^\mu(\one_J f)\|_{2,\nu}^2
 \le C_n B^2\sum_J\|\one_Jf\|_{2,\mu}^2 .
$$
We note that we can take $B=C_n \A$ in \eqref{ann}. In fact, by
enlarging $Q$ and translating its center slightly we can find
a cube containing $Q$, of side length at most $2\ell(Q)$, for
which all dyadic boundaries have measure zero for both measures.
In fact, in each coordinate only countably many translations
are excluded. Thus we may assume that $Q$ itself has this
property. For $x,y\in Q$, $x\ne y$, let $P$ be the smallest
dyadic subcube containing both points. Then $x$ and $y$ belong
to distinct children $P_1$ and $P_2$ of $P$, respectively.
In the one-tailed condition for $P_2$ we may restrict the
integral to $P_1$. Thus $\nu(P_1)\mu(P_2)\le C_n\A^2\ell(P)^{2n}$.
Summing first over pairs of children and then over the $2^{jn}$
parents of side length $2^{-j}\ell(Q)$, we get
$\cM(Q)\le C_n\A^2\ell(Q)^{2n}\sum_{j\ge0}2^{-jn}$.
Since $b/a\le L$, at most $1+\log_2 L$ applications of
\eqref{ann} give $\cN_L\lesssim_n(1+\log L)\A$.
In particular, $\cN_L<\infty$ for fixed $L$ if $\A<\infty$.

\subsection{The choice of the two weights}\label{factor}
To prove sufficiency in Theorem~\ref{thm}, we first take
$2<p<\infty$ and set
$$
 r=\frac p{p-2},\qquad q=\frac{r+1}2>1,\qquad
 \T=\T_{p,\loc}+\T^*_{p',\loc}<\infty .
$$
In the rest of this section the implicit constants
may depend on $n,p$ and the fixed cutoff.

Recall that $r=(p/2)'$. Fix $v_0\ge0$ with $\|v_0\|_{L^r(\w)}\le1$.
We seek $u,v$ with $v\ge v_0$ satisfying \eqref{mixed} on all
cubes in $\G$.

We give the proof for sharp truncations. Taking a single
$Q\in\G$ in \eqref{test} and its dual, we see that
$\one_Q R_\s^{1/j,j}\one_Q$ and $\one_Q R_\w^{1/j,j}\one_Q$
are bounded in $L^p(\w;\R^n)$ and $L^{p'}(\s;\R^n)$,
respectively, uniformly in $j\ge2$. For smooth truncations
we use the cutoff in the tests when taking weak limits.
In either case we may choose $\chi$ in the definition of $S$
independently. By reflexivity and a diagonal argument over
the countable family $\G$, both sequences converge weakly
along a common subsequence for every $Q\in\G$.
Denote the limits by $h_Q$ and $h_Q^*$,
respectively. By weak lower semicontinuity the same quadratic
testing inequalities hold for any finite family of these limits.

We first note that for $A,Q\in\G$ with $A\subset Q$,
\begin{equation}\label{diff}
 h_Q(x)-h_A(x)=\int_{Q\setminus A}K(x-y)\,d\s(y)
 \quad\text{for }\w\text{-almost every }x\in A^\circ .
\end{equation}
In fact, on each compact subset of $A^\circ$ the difference
before taking the weak limits is just the integral on the right
for all sufficiently large $j$. We also have, for $c=c_Q$,
\begin{align}
 &\iint_{\substack{x,y\in Q\\x\ne y}}|x-y|^{1-n}\,d\s(y)d\w(x)
=
 \int_Q(x-c)\cdot h_Q(x)\,d\w(x)+
 \int_Q(y-c)\cdot h_Q^*(y)\,d\s(y).
 \label{comm}
\end{align}
In fact, replacing $h_Q$ and $h_Q^*$ by the same truncations
as above and interchanging $x$ and $y$ in the second integral,
we obtain $(x-c)\cdot K(x-y)+(y-c)\cdot K(y-x)=|x-y|^{1-n}$
for $x\ne y$. Thus \eqref{comm} follows by weak convergence on
the right and monotone convergence on the left. For $n=1$ the
left-hand side is simply
$$
 \s(Q)\w(Q)-\sum_{t\in Q}\s(\{t\})\w(\{t\}).
$$
Here $(x-y)K(x-y)=1$ for $x\ne y$, and the sum is over the
common point masses in $Q$.

\begin{lemma}\label{weight}
For $v_0$ as above, there exist strictly positive functions
$u\in L^r(\s)$ and $v\in L^r(\w)$ such that $v\ge v_0$,
$\|u\|_{L^r(\s)}+\|v\|_{L^r(\w)}\le C_{n,p}$ and, for all $Q\in\G$,
\begin{equation}\label{mixed}
 \int_Q |h_Q|^2v\,d\w\lesssim_{n,p} \T^2\int_Q u\,d\s,\qquad
 \int_Q |h_Q^*|^2u^{-1}\,d\s\lesssim_{n,p} \T^2\int_Q v^{-1}\,d\w .
\end{equation}
Moreover, for $(b,\lambda)=(u,\s)$ or $(v,\w)$, we have
\begin{equation}\label{reg}
 \av{b^q}_Q^\lambda\le A_{n,p}\mathop{\rm ess\,inf}_{Q,\lambda} b^q ,
\end{equation}
where the average is with respect to $\lambda$ and $A_{n,p}$
depends only on $n$ and $p$.
\end{lemma}

\begin{proof}
We first show how to obtain \eqref{reg}. For $\lambda=\s$ or $\w$,
let $M_\lambda$ be the maximal function given by the supremum of the averages
of the absolute value over the cubes in $\G$ containing the given
point. Since $r/q>1$, the dyadic maximal inequality gives the
bound $r/(r-q)$ on $L^{r/q}(\lambda)$ for each grid. Here we
first restrict the supremum to finitely many generations and
then use monotone convergence. Since $\G$ is a finite union of grids,
the norm of $M_\lambda$ on $L^{r/q}(\lambda)$ is bounded by some
$B_{n,p}\ge1$. For any nonnegative $b_0\in L^r(\lambda)$, let
$$
 b=\bigg(\sum_{j=0}^\infty
          (2B_{n,p})^{-j}M_\lambda^j(b_0^q)\bigg)^{1/q}.
$$
The first term gives $b\ge b_0$. Taking the $L^{r/q}(\lambda)$ norm of $b^q$
and summing the series, we get $\|b\|_r\le 2^{1/q}\|b_0\|_r$.
By sublinearity, $M_\lambda(b^q)\le2B_{n,p}b^q$, giving
\eqref{reg} with $A_{n,p}=2B_{n,p}$. To have
$b^{-1}\in L^\infty_{\rm loc}(\lambda)$, we first add to $b_0$
a function of $L^r(\lambda)$ norm at most one, taking a sufficiently
small positive constant on each annulus $\{j\le|x|<j+1\}$,
$j=0,1,\ldots$.

Taking $b_0=v_0$ and $\lambda=\w$ gives $v$. We keep this $v$
fixed in both estimates in \eqref{mixed}. If $\T=0$, then
$h_Q=h_Q^*=0$ for all $Q$ and we obtain $u$ as above with
$b_0=0$ and $\lambda=\s$. Suppose now that $\T>0$.

Let $Q_i\in\G$ be any finite family of cubes and $\lambda_i\ge0$.
By H\"older's inequality and \eqref{test} with $c_i=\sqrt{\lambda_i}$,
we have
$$
 \sum_i\lambda_i\int_{Q_i} |h_{Q_i}|^2v\,d\w
 \le \T^2\|v\|_r
       \bigg\|\sum_i\lambda_i\one_{Q_i}\bigg\|_{L^{r'}(\s)} .
$$
By duality the last norm is the supremum of
$\sum_i\lambda_i\int_{Q_i}u_1\,d\s$ over the nonnegative functions
$u_1$ in the closed unit ball of $L^r(\s)$. We need one such
$u_1$ for which
$\T^2\|v\|_r\int_{Q_i}u_1\,d\s\ge\int_{Q_i}|h_{Q_i}|^2v\,d\w$
for every $i$.

The vectors $(\T^2\|v\|_r\int_{Q_i}u_1\,d\s)_i$ form a compact
convex set by weak compactness. If this set were disjoint from
the closed convex set given by $a_i\ge\int_{Q_i}|h_{Q_i}|^2v\,d\w$,
we could strictly separate the two by a linear functional
$\sum_i\lambda_i a_i$, larger on the second set. Each $\lambda_i$
must be nonnegative since we can increase $a_i$ arbitrarily
in the second set. This contradicts the above estimate.
For each $Q$ the condition on $u_1$ is weakly closed. Since
we can satisfy any finite number of these conditions, weak
compactness gives one $u_1$ for all $Q\in\G$.

For the second inequality let
$F=(\sum_i\lambda_i|h_{Q_i}^*|^2)^{1/2}$. Since $p'=2r/(r+1)$,
$$
 \inf_{\substack{u_2\ge0\\ \|u_2\|_{L^r(\s)}\le1}}
       \int_{\R^n} F^2/u_2\,d\s=\nm{F}{p'}{\s}^2 .
$$
Here $0/0=0$ and $a/0=+\infty$ for $a>0$. The inequality
$\ge$ follows by applying H\"older's inequality to
$F=(F/\sqrt{u_2})\sqrt{u_2}$ when the integral is finite.
For $F\ne0$ we obtain equality by taking $u_2$ proportional
to $F^{2/(r+1)}$ with $\|u_2\|_r=1$.
Putting $G=(\sum_i\lambda_i\one_{Q_i})^{1/2}$ and applying the
dual testing condition and H\"older's inequality, we have
$$
 \nm{F}{p'}{\s}^2\le \T^2\nm{G}{p'}{\w}^2
 \le \T^2\|v\|_r\sum_i\lambda_i\int_{Q_i}v^{-1}\,d\w .
$$
Consider now all real vectors $(a_i)_i$ for which some $u_2\ge0$
in the closed unit ball of $L^r(\s)$ satisfies
$\int_{Q_i}|h_{Q_i}^*|^2/u_2\,d\s\le a_i$ for every $i$. Taking
all $\lambda_i=1$ gives a function $u_2'$ in this ball for
which all the integrals are finite.

Each integral is convex in $u_2$. By Fatou's lemma applied to
an almost everywhere convergent subsequence it is lower
semicontinuous in norm, hence also weakly lower semicontinuous
by convexity. Thus the set of vectors is convex and, by weak
compactness of the ball, closed.

We claim that $(\T^2\|v\|_r\int_{Q_i}v^{-1}\,d\w)_i$ belongs
to this set. Otherwise, strict separation as above gives
$\lambda_i\ge0$ such that the infimum of $\sum_i\lambda_i a_i$
on the set exceeds $\T^2\|v\|_r\sum_i\lambda_i\int_{Q_i}v^{-1}\,d\w$.
Take a minimizer $u_2$ in the formula for $\nm{F}{p'}{\s}^2$.
If $\lambda_i=0$, the $i$th integral may be infinite. We replace
$u_2$ by $(1-\eta)u_2+\eta u_2'$, $0<\eta<1$. All integrals
are then finite and their weighted sum is at most
$(1-\eta)^{-1}\nm{F}{p'}{\s}^2$. Letting $\eta\to0$ and using
the upper bound for $\nm{F}{p'}{\s}^2$ gives a contradiction.
Weak compactness
again gives one $u_2$ for all $Q\in\G$.

Finally, taking $b_0=u_1+u_2$ and $\lambda=\s$ in the above
construction gives $u$. Since $u\ge u_1$ and $u^{-1}\le u_2^{-1}$,
both estimates in \eqref{mixed} hold for this $u$.
\end{proof}

For the rest of the proof we set
$$
 d\mu=u^{-1}d\s,\quad d\nu=v\,d\w,\qquad
 U(E)=\int_E u\,d\s,\quad V(E)=\int_E v^{-1}\,d\w .
$$
By the Cauchy--Schwarz inequality and \eqref{reg}, for any
$Q\in\G$ we have
\begin{equation}\label{a2}
 1\le\frac{\mu(Q)U(Q)}{\s(Q)^2}\le A_{n,p}^{1/q},\qquad
 1\le\frac{\nu(Q)V(Q)}{\w(Q)^2}\le A_{n,p}^{1/q}.
\end{equation}
As before, we omit quotients with zero denominator. Moreover,
for any measurable set $E\subseteq Q$,
\begin{equation}\label{ratio}
 \frac{\mu(E)}{\mu(Q)}\le A_{n,p}^{1/q}\frac{\s(E)}{\s(Q)},\qquad
 \frac{\nu(E)}{\nu(Q)}\le A_{n,p}^{1/q}
                    \left(\frac{\w(E)}{\w(Q)}\right)^{1-1/q}.
\end{equation}
Indeed, the first inequality follows from
$\mu(Q)\ge\s(Q)/\av u_Q^\s$ and
$u\ge A_{n,p}^{-1/q}\av u_Q^\s$ almost everywhere on $Q$.
For the second inequality, we apply H\"older's inequality with
exponent $q$ to the integral of $v$ over $E$ and then use \eqref{reg}.

When $p=2$, we take $u=v=1$ and $1/q=0$. In this case \eqref{mixed}
follows directly from the testing conditions on a single cube.

\subsection{The one-tailed estimates}\label{tails}
We shall show that
\begin{equation}\label{tailsbound}
 \A(\mu,\nu)\lesssim_{n,p} \T .
\end{equation}
Recall that the functions $h_Q$ and $h_Q^*$ in \eqref{mixed}
are defined with respect to $\s$ and $\w$, respectively. For
this reason we will group the cubes according to their $\s$-
or $\w$-measure and then use \eqref{ratio} to sum the estimates
for $\mu$ and $\nu$. For $p=2$ we have $u=v=1$, and
\eqref{tailsbound} is the estimate of \cite[Lemma~2.1]{V}.
For $p>2$ we use \eqref{comm} and the cone estimate below to
pass from testing for the original measures to the two one-tailed
conditions for $\mu$ and $\nu$.

\step{Pairs away from the diagonal}
We first prove that for every cube $Q$,
\begin{equation}\label{puncture}
 \cM(Q)\lesssim_{n,p} \T^2\ell(Q)^{2n}.
\end{equation}
To this end, for each dyadic $s$ we partition $\R^n$ into cubes
$I$ of side length $s$ with origin $z_0$. For any such $I$, let
$P=9I\in\G_9$. We claim that
\begin{equation}\label{patch}
 \iint_{\substack{y\in I\\s\le|x-y|<2s}}d\mu(y)d\nu(x)
 \lesssim_{n,p} \T^2 s^{2n}.
\end{equation}
Note that both $x$ and $y$ in \eqref{patch} belong to $5I$.
We may assume that $\s(P)\w(P)>0$, since otherwise the integral
vanishes. By \eqref{comm} and the Cauchy--Schwarz inequality,
together with \eqref{mixed}, we obtain
$$
 \iint_{\substack{x,y\in P\\ x\ne y}}d\s(y)d\w(x)
 \lesssim_{n,p} s^n \T\sqrt{U(P)V(P)} .
$$
In fact, the first integral on the right of \eqref{comm} is
bounded by $C_{n,p}s\|h_P\|_{L^2(\nu)}\sqrt{V(P)}$, and the second
by $C_{n,p}s\|h_P^*\|_{L^2(\mu)}\sqrt{U(P)}$. Also
$|x-y|^{1-n}\ge c_ns^{1-n}$ for distinct points of $P$.

Let $\epsilon>0$ be sufficiently small, to be chosen below. If the
left hand side is at least $\epsilon\s(P)\w(P)$, then squaring the
last estimate and using \eqref{a2} gives
$\mu(P)\nu(P)\lesssim_{n,p,\epsilon}\T^2s^{2n}$. This proves
\eqref{patch} in this case.

We now consider the case where the left hand side is less than
$\epsilon\s(P)\w(P)$. We claim that $\s$ and $\w$ have a common
point mass at some $z\in P$ with
$\s(\{z\})\ge(1-2\epsilon)\s(P)$ and
$\w(\{z\})\ge(1-2\epsilon)\w(P)$. Indeed, after normalizing the
restrictions of both measures to $P$ to have mass one, the
product measure of the diagonal exceeds $1-\epsilon$. This is
bounded above by the largest point mass of the first measure.
If $z$ is a point where this mass is attained, the diagonal
away from $(z,z)$ has product measure at most $\epsilon$. This
proves the claim.

Let $E=\{x\in5I:|x-z|\ge s/2\}$. To estimate $\nu(E)$, we fix a
dyadic $\eta<1/(64\sqrt n)$ and consider all the cubes $J$ of
side length $\eta s$ with origin $z_0$ meeting $E$, including
those meeting the boundary of $5I$. Then $A=3J$ belongs to
$\G_3$, $A\subset P$ and $z\notin A$. For $x\in E\cap J$,
$\dist(x,A^c)\ge\eta s$. Thus, in the integral in \eqref{diff}
for $P,A$, the contribution of the point mass at $z$ has length
at least $c_n\s(P)s^{-n}$. The remaining integral has length at
most $2\epsilon \eta^{-n}\s(P)s^{-n}$. We choose $\epsilon$ so small
that the latter is at most half the former. Squaring and integrating
over $E\cap J$, and then summing over $J$, we have
$$
 \s(P)^2s^{-2n}\nu(E)
 \lesssim_n\int_P |h_P|^2\,d\nu+
            \sum_J\int_{3J}|h_{3J}|^2\,d\nu
 \lesssim_{n,p} \T^2 U(P).
$$
Here we used \eqref{mixed} and the bounded overlap of the cubes
$3J$. It follows from \eqref{a2} that
$\mu(P)\nu(E)\lesssim_{n,p} \T^2s^{2n}$. Applying the same estimates
to $h_P^*,h_{3J}^*$ gives $\nu(P)\mu(E)\lesssim_{n,p}\T^2s^{2n}$.
Since $|x-y|\ge s$ in \eqref{patch}, at least one of $x$ and $y$
belongs to $E$. This proves \eqref{patch}.

For each $s\le\sqrt n\,\ell(Q)$, at most $C_n(\ell(Q)/s)^n$
cubes $I$ meet $Q$. Summing \eqref{patch} over these cubes and
then over all such dyadic $s$, we obtain \eqref{puncture}, since
every pair of distinct points belongs to exactly one of the annuli.

\step{The sum over annuli}
We first estimate the term in $\A(\mu,\nu)^2$ with $\mu(Q)$ in
front of the integral. Fix a cube $Q$ with $\mu(Q)>0$ and let
$c=c_Q$. Choose a dyadic $r_0\in[\ell(Q),2\ell(Q))$. For each
$r_i=2^i r_0$, let $P_i\in\G_9$ be a cube of side length $9r_i$
whose center is nearest to $c$ in the maximum norm. Then
$$
 \{|x-c|_\infty\le4r_i\}\subseteq P_i
 \subseteq\{|x-c|_\infty\le5r_i\}.
$$
In particular, $P_i\subset P_{i+1}$. Since $Q$ and $P_0\setminus Q$
are disjoint, the part of the first tail over $P_0\setminus Q$
is bounded by $\ell(Q)^{-2n}\cM(P_0)$. For the remaining part let
$W_k=P_{k+1}\setminus P_k$. On $W_k$ we have
$4r_k\le |x-c|_\infty\le10r_k$.

To sum the integrals over $W_k$, we first fix $N$ and divide the
indices $0,\ldots,N$ into groups as follows. Starting with $i=0$,
let $j$ be the largest index in $[i,N]$ for which
$\s(P_j)\le(1+\epsilon)\s(P_i)$. If $j<N$, we repeat the argument
starting with $j+1$. We will show that for each such group,
\begin{equation}\label{group}
 \mu(P_i)\sum_{k=i}^{\min(j,N-1)}
        \int_{W_k}|x-c|^{-2n}\,d\nu(x)\lesssim_{n,p} \T^2 .
\end{equation}
For $k<i+2$ or $k>j-2$, there are at most four terms to estimate.
For each of these terms we use $\mu(P_i)\nu(W_k)\le \cM(P_{k+1})$
and \eqref{puncture}.

Suppose now that $i+2\le k\le j-2$. We cover $W_k$ by the grid
cubes $J$ of side length $r_k/8$ with origin $z_0$ and let $A=3J$.
For every point of $A$, its distance from $c$ in the maximum norm
is between $3r_k$ and $11r_k$. Thus $A\subset P_j\setminus P_i$,
and the cubes $A$ have bounded overlap as $k$ and $J$ vary.

For $x\in W_k\cap J$ choose a signed coordinate vector $e$ such
that $e\cdot(x-c)=|x-c|_\infty$. If $y\in P_i$, then
$e\cdot(x-y)\ge(4-5/4)r_k$ and $|x-y|\le12\sqrt n\,r_k$.
In particular, on the line $e$ is the sign of $x-c$, and
$e/(x-y)=1/|x-y|\ge1/(12r_k)$ for every $y\in P_i$.
On the other hand, $\dist(x,A^c)\ge r_k/8$. Hence, by separating
the integrals over $P_i$ and $P_j\setminus(P_i\cup A)$ in
\eqref{diff}, we obtain
$$
 e\cdot(h_{P_j}(x)-h_A(x))
 \ge c_n\s(P_i)r_k^{-n}-8^n r_k^{-n}\s(P_j\setminus P_i)
 \ge \tfrac12 c_n\s(P_i)r_k^{-n}
$$
almost everywhere, provided $\epsilon$ is sufficiently small.
Squaring and integrating over $W_k\cap J$ with respect to $\nu$,
we use the disjointness of these sets for $h_{P_j}$ and the
bounded overlap of the $A\subset P_j$ for $h_A$. Hence by
\eqref{mixed} and \eqref{a2},
$$
 \s(P_i)^2\sum_{k=i+2}^{j-2}\int_{W_k}|x-c|^{-2n}\,d\nu(x)
 \lesssim_{n,p} \T^2 U(P_j)
 \lesssim_{n,p} \T^2\frac{\s(P_i)^2}{\mu(P_i)} .
$$
The last inequality follows from $\s(P_j)\le(1+\epsilon)\s(P_i)$
and $\mu(P_i)\le\mu(P_j)$. This proves \eqref{group}.

Let $i_l$ be the first index of the $l$th group, $i_0=0$.
By the choice of $j$, $\s(P_{i_l})\ge(1+\epsilon)^l\s(P_0)$.
Hence by $Q\subseteq P_0$ and \eqref{ratio},
$$
 \sum_l\frac{\mu(Q)}{\mu(P_{i_l})}
 \lesssim_{n,p} \sum_{l\ge0}(1+\epsilon)^{-l}<\infty .
$$
Multiplying \eqref{group} by $\mu(Q)/\mu(P_{i_l})$ for $i=i_l$
and summing over $l$ gives a bound independent of $N$.
Letting $N\to\infty$, we obtain the first tail estimate.

For the other tail we use $\w(P_i)$ to choose the groups and
replace $h_{P_j}-h_A$ and $U$ by $h_{P_j}^*-h_A^*$ and $V$,
respectively. The only change in the summation is that now
$\nu(Q)/\nu(P_{i_l})\le C_{n,p}(1+\epsilon)^{-l(1-1/q)}$
by the second inequality in \eqref{ratio}. Since $q>1$, the
series still converges. This finishes the proof of \eqref{tailsbound}.

\subsection{The testing conditions for arbitrary truncations}\label{finish}
Note that in \eqref{test} the radii are the same for all the
cubes. Moreover, in choosing $u$ and $v$ we used only the weak
limits $h_Q$ and $h_Q^*$. We now show that for these same $u,v$
and for each $Q\in\G_{15}$ and $0<a<b$,
\begin{equation}\label{synthetic}
 \nm{\one_Q S_\s^{a,b}\one_Q}{2}{\nu}\lesssim_{n,p} \T\sqrt{U(Q)},\qquad
 \nm{\one_Q S_\w^{a,b}\one_Q}{2}{\mu}\lesssim_{n,p} \T\sqrt{V(Q)} .
\end{equation}
To prove the first estimate, we fix $s>0$ and consider the
integral of $K(x-y)$ over $y\in Q$ with $|x-y|>s$, for $x\in Q$.
When $s\ge\ell(Q)/8$, we have $s<|x-y|\le\sqrt n\,\ell(Q)$ in
this integral. Since $d\s=u\,d\mu$, its absolute value is bounded
by a sum of at most $C_n$ annular operators applied to $u\one_Q$
with respect to $\mu$. By \eqref{ann} and \eqref{puncture}, its
$L^2(\nu)$ norm is at most $C_{n,p}\T\sqrt{U(Q)}$.

For $s<\ell(Q)/8$, we divide $Q$ into dyadic subcubes $C$ of
side length $t$ with $s\le t<2s$. For each $C$ we choose a cube
$A_C$ consisting of three consecutive intervals of length $t$ in
each coordinate. Namely, we take the interval of $C$ and its two
neighbors. If it meets a face of $Q$ in that coordinate, we take
the first or the last three intervals in $Q$. It follows that $C\subset A_C\subset Q$, $A_C\in\G_{45}$ and 
$$
 \sum_C\one_{A_C}\le 5^n\one_Q\quad\text{almost everywhere}.
$$
In fact, $t=15\cdot2^j$ for some integer $j$, and $A_C$ has
side length $3t$ and lower corner in $z_0+2^j\mathbb Z^n$.
The overlap estimate follows from $A_C\subset5C$.

If $x\in C^\circ$ and $y\in Q\setminus A_C$, then $|x-y|>s$.
Applying \eqref{diff} to the integral over $Q\setminus A_C$,
we can thus write the integral in question for $\nu$-almost
every $x\in C$ as
$$
 h_Q(x)-h_{A_C}(x)+\int_{A_C\cap\{|x-y|>s\}}K(x-y)\,d\s(y).
$$
By \eqref{mixed} the sum over $C$ of the squared $L^2(\nu)$
norms on $C$ of the first two terms is at most
$C_{n,p}\T^2(U(Q)+\sum_C U(A_C))\lesssim_{n,p}\T^2U(Q)$.
In the last integral $s<|x-y|\le3\sqrt n\,t<6\sqrt n\,s$.
Thus on every $C$ the integral is bounded in absolute value
by $\sum_{0\le j\le\log_2(6\sqrt n)}A_{2^js}^\mu(u\one_Q)$,
to which we apply \eqref{ann} and \eqref{puncture}.

Subtracting the integral for $s=b$ from that for $s=a$ leaves
$a<|x-y|\le b$. The absolute value of the integral over $|x-y|=b$ is
at most $A_b^\mu(u\one_Q)$. On the line, for instance, $x-b$
or $x+b$ may be an atom of $\s$. The smooth truncation differs
from the sharp one only on the annuli with inner radii $a$
and $b/2$. Thus \eqref{ann} gives the first bound in
\eqref{synthetic}. For the second we use $h_Q^*-h_{A_C}^*$
and apply \eqref{ann} to $v^{-1}\one_Q$ with respect to $\nu$.

\subsection{Proof of Theorem~\ref{thm} assuming Theorem~\ref{Tb}}\label{sec:two-tests}
To apply Theorem~\ref{Tb} to \eqref{synthetic}, we next verify
\eqref{eq:g-reg} for $g=u$ and $g_*=v^{-1}$ with respect to
$\mu$ and $\nu$, respectively. Suppose first that $p>2$.
Then $q>1$. Denote by $C_1$ the constant in \eqref{reg}.

For $A\in\G_{15}$ let $m=\s(A)/\mu(A)$ and $m_*=\w(A)/\nu(A)$,
omitting zero denominators as before. These are the averages of
$u$ and $v^{-1}$ with respect to $\mu$ and $\nu$, respectively.
By the Cauchy--Schwarz inequality and \eqref{reg}, we have
$m\le\av u_A^\s\le C_1^{1/q}\mathop{\rm ess\,inf}_A u$,
where the essential infimum is taken with respect to $\s$.
Since $\mu$ and $\s$ have the same null sets, we also have
$\mathop{\rm ess\,inf}_A u\le m$. It follows that
$$
 \int_A u^{q+1}\,d\mu=\int_Au^q\,d\s
 \le C_1 m^{q}\s(A)=C_1m^{q+1}\mu(A).
$$
Moreover, $\{u<tm\}\cap A$ has $\mu$-measure zero if $t<C_1^{-1/q}$.
For larger $t$ its measure is at most $C_1^{(q-1)/q}t^{q-1}\mu(A)$.

For $v^{-1}$ we note that $1/m_*=\av v_A^\w$. Hence, by \eqref{reg},
$v^{-1}\le C_1^{1/q}m_*$ for $\nu$-almost every point of $A$.
Since $\int_A v^{-1}\,d\nu=m_*\nu(A)$, we deduce that
$$
 \int_A (v^{-1})^{q+1}\,d\nu
 \le C_1m_*^q\int_A v^{-1}\,d\nu
 = C_1m_*^{q+1}\nu(A).
$$
On the other hand, $v\le (t m_*)^{q-1}v^q$ on $\{v^{-1}<t m_*\}$.
Applying \eqref{reg} once more, we obtain
$$
 \nu\{x\in A:v(x)^{-1}<t m_*\}
 \le (t m_*)^{q-1}\int_Av^q\,d\w
 \le C_1t^{q-1}\nu(A).
$$
Thus \eqref{eq:g-reg} holds for both testing functions with
$\delta=q-1=1/(p-2)$ and constants depending only on $n,p$.

When $p=2$ we have $u=v=1$, and hence we may take $\delta=1$
and $C_h=1$ in \eqref{eq:g-reg}. In both cases we have
$u\,d\mu=d\s$, $v^{-1}\,d\nu=d\w$ and
$$
 \nm{u\one_Q}2\mu^2=U(Q),\qquad
 \nm{v^{-1}\one_Q}2\nu^2=V(Q).
$$
It follows from \eqref{synthetic} that
$\cT_L(u)+\cT_L^*(v^{-1})\le C_{n,p}\T$ for every $L$.
Combining Theorem~\ref{Tb} with \eqref{tailsbound}, we obtain
\begin{equation}\label{absorb}
 \cN_L\lesssim_{n,p} \A(\mu,\nu)+\cT_L(u)+\cT_L^*(v^{-1})
 \lesssim_{n,p} \T.
\end{equation}
The absolute value of the difference between the smooth and
sharp truncations applied to $f$ is
bounded by a constant times $A_a^\mu|f|+A_{b/2}^\mu|f|$.
It follows from \eqref{ann} that \eqref{absorb} holds also for
the sharp truncations. We can now take the supremum over $L$,
since the bound in \eqref{absorb} is independent of $L$.

To see that we can use any of the smooth cutoffs
$\widetilde\chi$ in Section~\ref{hilbert}, note that
$$
 \widetilde S_\mu^{a,b}f
 =\int_1^2\int_1^2 R_\mu^{as,b/t}f\,
       \widetilde\chi'(s)\widetilde\chi'(t)\,ds\,dt,
$$
where $R_\mu^{s,t}=0$ for $s\ge t$. In fact, integrating first
in $s$ and then in $t$ gives the two factors in the cutoff.
Since $\widetilde\chi'\ge0$ and
$\int_1^2\widetilde\chi'(t)\,dt=1$, the uniform bound for
the sharp truncations holds also for $\widetilde S_\mu^{a,b}$.

\step{Return to the original measures}
Suppose first that $p>2$. Let $\{f_i\}$ be a finite sequence of
bounded functions with compact support. Note that
$R_\s^{a_i,b_i}f_i=R_\mu^{a_i,b_i}(uf_i)$ and that the choice
of $u,v$ is independent of $i$ and of the radii $a_i,b_i$.
Using $v_0\le v$, \eqref{absorb} for each sharp truncation
and H\"older's inequality, we obtain
\begingroup\thickmuskip=4mu
\begin{align*}
 \sum_i\int_{\R^n} |R_\s^{a_i,b_i}f_i|^2v_0\,d\w
 &\le\sum_i\int_{\R^n} |R_\mu^{a_i,b_i}(uf_i)|^2\,d\nu
 \lesssim_{n,p} \T^2\int_{\R^n}\sum_i |f_i|^2 u\,d\s
 \lesssim_{n,p} \T^2\vn{(f_i)_i}{p}{\s}^2 .
\end{align*}\endgroup
Since $r=(p/2)'$, the supremum on the left over $v_0\ge0$
with $\|v_0\|_{L^r(\w)}\le1$ is
$\|\sum_i|R_\s^{a_i,b_i}f_i|^2\|_{L^{p/2}(\w)}$.
The estimate extends by density to $f_i\in L^p(\s)$.

For $p=2$ we square \eqref{absorb} and sum in $i$. For $1<p<2$
we use the estimate for $p'>2$ with $\s,\w$ interchanged.
By oddness of $K$, the adjoint of each component of
$R_\w^{a_i,b_i}$ is the negative of the corresponding component
of $R_\s^{a_i,b_i}$. Duality on the sequence spaces and summation
over the $n$ components give the result for $p$. The argument
also applies to smooth truncations. Taking one function gives
the norm bound.

For the converse, fix $a,b$ and let $\varepsilon_i$ be
independent random signs. Since the radii are the same for
all $i$, we can apply $R_\s^{a,b}$ to the sum. By Khintchine's
inequality,
$$
 \vn{(R_\s^{a,b}f_i)_i}{p}{\w}^p
 \simeq_p\mathbb E\nm{R_\s^{a,b}\big(\sum_i\varepsilon_i f_i\big)}{p}{\w}^p
 \lesssim_p\N_p^p\vn{(f_i)_i}{p}{\s}^p .
$$
Taking $f_i=c_i\one_{Q_i}$ gives $\T_{p,\loc}\le\T_p\lesssim_p\N_p$.
Applying the same argument to the adjoints of the components
gives $\T^*_{p',\loc}\le\T^*_{p'}\lesssim_{n,p}\N_p$.
The proof for $S_\s^{a,b}$ is identical. This proves
Theorem~\ref{thm}.

\section{Proof of Theorem~\ref{Tb} by two changes of measure}\label{sec:tbside}

We first consider the case where both testing functions are
equal to one. In order to replace $\one_A$ by $g\one_A$ and
$g_*\one_A$ in the two testing conditions, we shall need this
special case for a family of suppressed Riesz transforms.
Moreover, in each testing condition it suffices to take the
$L^2$ norm over the concentric cube $A^\sharp=(1/15)A$.

Let $\alpha,\beta$ be two positive Radon measures such that
$\alpha(\partial A)=\beta(\partial A)=0$ for all $A\in\G_{15}$,
where $\G_{15}$ is as in Section~\ref{hilbert}. This property
is preserved when we replace $d\alpha$ by $h\,d\alpha$.

Fix $L\ge2$, $0<B<\infty$ and a nonnegative $1$-Lipschitz
function $\psi$. We consider $a,b$ and $\phi$ satisfying
$$
 0<a<b\le B,\qquad b/a\le L,\qquad
 \phi\ge\psi,\qquad \operatorname{Lip}(\phi)\le1 .
$$
Denote by $T_{\alpha,\phi}^{a,b}$ the operator obtained by
multiplying the kernel of $S_\alpha^{a,b}$ by a symmetric function
$W_\phi(x,y)$ with $0\le W_\phi\le1$. For $x\ne y$ we require
$W_\phi(x,y)=0$ if $|x-y|\le\max\{\phi(x),\phi(y)\}/256$ and
$W_\phi(x,y)=1$ if $|x-y|\ge\max\{\phi(x),\phi(y)\}/64$.
In particular, $T_{\alpha,0}^{a,b}=S_\alpha^{a,b}$. As before,
the kernel is zero on the diagonal. We give the precise definition
of $W_\phi$ below.

We denote by $\cN_{\psi,B}(\alpha,\beta)$ the supremum over the
above $a,b,\phi$ of
$$
 \max\big\{\|T_{\alpha,\phi}^{a,b}\|_{L^2(\alpha)\to L^2(\beta;\R^n)},
             \|T_{\beta,\phi}^{a,b}\|_{L^2(\beta)\to L^2(\alpha;\R^n)}\big\}.
$$
Observe that the kernel is bounded in absolute value by
$r^{-n}\one_{\{a<r<b\}}$, where $r=|x-y|$. Applying \eqref{ann}
on the annuli $2^ja\le r<2^{j+1}a$, $0\le j<\lceil\log_2(b/a)\rceil$,
we obtain $\cN_{\psi,B}\lesssim_n(1+\log L)\A(\alpha,\beta)$.
In particular, if $\A(\alpha,\beta)<\infty$, then $\cN_{\psi,B}$
is finite for each fixed $L$. We will use this fact in the proof
of Lemma~\ref{lem:tbside}.

For $g\in L^2_{\rm loc}(\alpha)$ with $g>0$ $\alpha$-almost
everywhere, let
$$
 \cT_{\psi,B}(g;\alpha,\beta)
 =\sup_{A\in\G_{15},\,a,b,\phi}
 \frac{\nm{\one_{A^\sharp}T_{\alpha,\phi}^{a,b}(g\one_A)}2\beta}
      {\nm{g\one_A}2\alpha}.
$$
Here we omit the cubes for which the denominator is zero.
As in \eqref{eq:g-reg}, we write $m_A=\av g_A^\alpha$.
We suppress $L$ in the notation for $\cN_{\psi,B}$ and $\cT_{\psi,B}$.
Note that if $\psi_1\ge\psi$ and $B_1\le B$, then any $a,b,\phi$
satisfying the above conditions with $\psi_1,B_1$ also satisfy
them with $\psi,B$.

\subsection{Testing on indicators}
Let $\zeta$ be a nonnegative $C^\infty$ function supported in the
unit ball with $\int_{\R^n}\zeta(z)\,dz=1$. Let $\xi$ be a smooth function with
values in $[0,1]$ such that $\xi=1$ on $[0,65]$ and $\xi=0$ on
$[255,\infty)$. For $r=|x-y|>0$, we define
$$
 \phi_r(x)=\int_{\R^n}\phi(x-rz)\zeta(z)\,dz,\qquad
 W_\phi(x,y)=\xi(\phi_r(x)/r)\xi(\phi_r(y)/r).
$$
Since $\phi$ is $1$-Lipschitz, we have $|\phi_r(x)-\phi(x)|\le r$.
Hence if $\max\{\phi(x),\phi(y)\}\ge256r$, at least one of
$\phi_r(x)/r$ and $\phi_r(y)/r$ is greater than or equal to $255$.
On the other hand, if this maximum is at most $64r$, both quotients
are at most $65$. This gives the first two conditions in \eqref{eq:W}.

To verify the derivative estimates in \eqref{eq:W}, we first
regard $x$ and $r$ as independent variables. For $k\ge1$, each
derivative of order $k$ in $x,r$ of $r^{-n}\zeta((x-z)/r)$ has
integral zero with respect to $z$. Moreover, it vanishes for
$|z-x|>r$ and its $L^1$ norm is bounded by $C_k r^{-k}$. It
follows that
$$
 D^k_{x,r}\phi_r(x)
 =\int_{\R^n} \big(\phi(z)-\phi(x)\big)
         D^k_{x,r}\big[r^{-n}\zeta((x-z)/r)\big]\,dz,\qquad
 |D^k_{x,r}\phi_r(x)|\le C_k r^{1-k}.
$$
Whenever a derivative of $\xi$ at $\phi_r(x)/r$ is nonzero,
we have $\phi_r(x)\le255r$. This and the preceding estimate give
$|D^k_{x,r}(\phi_r(x)/r)|\le C_k r^{-k}$ at such points. We have
the same estimate with $x$ replaced by $y$. Now, taking $r=|x-y|$
and using $|D^k_{x,y}r|\le C_{n,k}r^{1-k}$, we deduce from the
chain rule that
$$
 |D^j_{x,y}W_\phi(x,y)|\le C_{n,j}r^{-j},\qquad 1\le j\le n+1.
$$
Here the constants are independent of $\phi$. Throughout the proof
we fix the functions $\chi,\zeta$ and $\xi$.

\step{Application of Theorem~\ref{thm:main}}
Fix a $1$-Lipschitz function $\phi\ge\psi$. We apply
Theorem~\ref{thm:main} of Section~\ref{sec:suppressed} with
$
 (\sigma,w)=(\alpha,\beta),\ z=z_0,\
 \lambda=\phi,\ W=W_\phi,\ B_0=B$ and  $R_*=L.$
 
Then $\mathcal Q_z=\G_{15}$, and $(a,b)\in\mathcal I_L$ if and
only if $0<a<b\le B$ and $b/a\le L$. For each such pair,
$T_\sigma^{(a,b)}=T_{\alpha,\phi}^{a,b}$. Thus
\begin{align*}
 \cT_0(L)
 &=\sup_{\substack{Q\in\G_{15}\\ (a,b)\in\mathcal I_L}}
 \frac{\|\one_{Q^\sharp}T_{\alpha,\phi}^{a,b}\one_Q\|_{2,\beta}}
      {\sqrt{\alpha(Q)}}\le \cT_{\psi,B}(1;\alpha,\beta),\\
 \cT_0^*(L)
 &=\sup_{\substack{Q\in\G_{15}\\ (a,b)\in\mathcal I_L}}
 \frac{\|\one_{Q^\sharp}T_{\beta,\phi}^{a,b}\one_Q\|_{2,\alpha}}
      {\sqrt{\beta(Q)}}\le \cT_{\psi,B}(1;\beta,\alpha).
\end{align*}
On the left we fix $\phi$ as $Q,a,b$ vary. On the right we also
take the supremum over $\phi$. Interchanging $\alpha$ and $\beta$
interchanges the two constants on the left and leaves
$\A(\alpha,\beta)$ unchanged.
Thus, applying \eqref{eq:main} to $(\alpha,\beta)$ and
$(\beta,\alpha)$ for this fixed $\phi$, we obtain
$$
 \sup_{(a,b)\in\mathcal I_L}
 \max\big\{\|T_{\alpha,\phi}^{a,b}\|_{L^2(\alpha)\to L^2(\beta;\R^n)},
           \|T_{\beta,\phi}^{a,b}\|_{L^2(\beta)\to L^2(\alpha;\R^n)}\big\}
 \le C_n\big(\A(\alpha,\beta)+\cT_0(L)+\cT_0^*(L)\big).
$$
By the derivative estimates for $W_\phi$, the constant $C_n$ is
independent of $\phi$. Substituting the estimates for $\cT_0(L)$
and $\cT_0^*(L)$ and then taking the supremum over $\phi\ge\psi$,
we have
\begin{equation}\label{input}
 \cN_{\psi,B}(\alpha,\beta)\le C_n
 \big(\A(\alpha,\beta)+\cT_{\psi,B}(1;\alpha,\beta)
                        +\cT_{\psi,B}(1;\beta,\alpha)\big).
\end{equation}
Here $C_n$ is also independent of $\psi,B,L,\alpha$ and $\beta$.

\subsection{Testing with a variable cutoff}
We next estimate the testing constant for $T_{\alpha,\phi}^{a,b}$
in terms of that for $S_\alpha^{a,b}$. For this purpose we use the
testing condition for $S_\alpha^{a,b}$ on the whole cube.

\begin{lemma}\label{lem:Whitney}
Let $\cT_L(g)$ be as in Section~\ref{hilbert} with $\mu,\nu$
replaced by $\alpha,\beta$, respectively. Then
$$
 \cT_{0,B}(g;\alpha,\beta)\le C_n\big(\A(\alpha,\beta)+\cT_L(g)\big).
$$
The constant is independent of $g,B,L$.
\end{lemma}
\begin{proof}
For any given $Q\in\G_{15}$ and $a,b,\phi$ as above with $\psi=0$,
we write $S=S_\alpha^{a,b}$ and $T=T_{\alpha,\phi}^{a,b}$.
In estimating $T(g\one_Q)(x)$ for $x\in Q^\sharp$, we first
consider the two cases $\phi(x)=0$ and $\phi(x)\ge\ell(Q)$.
In the first case, $\phi(y)\le|x-y|$ for all $y$ and hence
$T(g\one_Q)(x)=S(g\one_Q)(x)$. In the second case, the integral
is taken over $\ell(Q)/256\le|x-y|\le\sqrt n\,\ell(Q)$. Thus by
\eqref{ann} the $L^2(\beta)$ norm of this part is at most
$C_n\A(\alpha,\beta)\nm{g\one_Q}2\alpha$.

It remains to consider $0<\phi(x)<\ell(Q)$. For each dyadic $l$,
let $E_l=Q^\sharp\cap\{l\le\phi<2l,\ \phi<\ell(Q)\}$. We choose
a dyadic number $0<\eta<1/(4096\sqrt n)$ depending only on $n$.
We partition $\R^n$ into half-open cubes $J$ of side length
$\eta l$ with origin $z_0$. For each $J$ meeting $E_l$, let
$A$ be the closed cube $15J$. Since the lower corner of $A$ is
in $z_0+\eta l\mathbb Z^n$, we have $A\in\G_{15}$.

For $x\in J\cap E_l$ and $y\in A$, observe that
$|x-y|\le8\sqrt n\,\eta l<l/256\le\phi(x)/256$. As
$\dist(x,Q^c)\ge7\ell(Q)/15$ and $l<\ell(Q)$, we have $A\subset Q$.
Moreover, $T(g\one_A)(x)=0$. We can therefore write
$$
 T(g\one_Q)(x)
 =S(g\one_Q)(x)-S(g\one_A)(x)
      +(T-S)(g\one_{Q\setminus A})(x).
$$
The first term is the same for all $l$ and $J$. Its norm on the
union of the sets $J\cap E_l$ is bounded by $\cT_L(g)\|g\one_Q\|_{2,\alpha}$.
For the second term, note that $J\subset A$ and
$l/2\le\phi(y)\le3l$ for $y\in A$. For fixed $l$, any point
belongs to at most $16^n$ of the cubes $15J$. On the other hand,
for fixed $y$ there are at most three dyadic numbers $l$ for
which $l/2\le\phi(y)\le3l$. Applying the testing condition on
$15J$ and summing, we obtain
$$
 \sum_l\sum_J\|\one_{J\cap E_l}S(g\one_{15J})\|_{2,\beta}^2
 \le \cT_L(g)^2\sum_l\sum_J\|g\one_{15J}\|_{2,\alpha}^2
 \le C_n \cT_L(g)^2\|g\one_Q\|_{2,\alpha}^2 .
$$
To estimate the last term, let $x\in J\cap E_l$, $y\in Q\setminus A$
and $r=|x-y|$. Then $r\ge7\eta l$. If $r\ge\phi(x)/63$, we
have $\max\{\phi(x),\phi(y)\}\le64r$, so that the two kernels
coincide. We need only consider $7\eta l\le r\le2l/63$. In this
case $l/2\le\phi(y)\le3l$. For a fixed $l$ we can use the same
sum of at most $C_n$ positive annular operators for all $J$.
By the disjointness of the sets $J\cap E_l$ and \eqref{ann},
\begingroup\thickmuskip=3mu\medmuskip=3mu\thinmuskip=2mu
\begin{align*}
 \sum_l\sum_J
 \|\one_{J\cap E_l}(T-S)(g\one_{Q\setminus 15J})\|_{2,\beta}^2
 &\le C_n \A(\alpha,\beta)^2
       \sum_l\|g\one_{Q\cap\{l/2\le\phi\le3l\}}\|_{2,\alpha}^2
 \le C_n \A(\alpha,\beta)^2\|g\one_Q\|_{2,\alpha}^2 .
\end{align*}\endgroup
Combining the estimates for the three terms proves the lemma.
\end{proof}

\subsection{Changing one measure}
We now consider the testing function for $\alpha$, keeping the
measure $\beta$ and its testing function $f$ fixed. We will apply
the following lemma first with $f=1$ and then with $f=g_*$.

\begin{lemma}\label{lem:tbside}
Fix $\beta$ and $f\in L^2_{\rm loc}(\beta)$ with $f>0$
$\beta$-almost everywhere. Suppose that the measures give zero
mass to the boundaries of the cubes in $\G_{15}$. Assume that
there exists a constant $C_*\ge1$ such that for all $\alpha,\psi,B$,
\begin{equation}\label{eq:inputside}
 \cN_{\psi,B}(\alpha,\beta)\le C_*
 \big(\A(\alpha,\beta)+\cT_{\psi,B}(1;\alpha,\beta)
                    +\cT_{\psi,B}(f;\beta,\alpha)\big).
\end{equation}
Let $g\in L^2_{\rm loc}(\alpha)$ be strictly positive
$\alpha$-almost everywhere and satisfy \eqref{eq:g-reg} with
respect to $\alpha$. Then \eqref{eq:inputside} holds with
$\cT_{\psi,B}(1;\alpha,\beta)$ replaced by $\cT_{\psi,B}(g;\alpha,\beta)$
and with a constant depending only on $n,C_*,C_g$ and $\delta$.
\end{lemma}

\begin{proof}
For fixed $\alpha,\beta,\psi,B$, we let $\cN=\cN_{\psi,B}(\alpha,\beta)$
and
$$
 F=\A(\alpha,\beta)+\cT_{\psi,B}(g;\alpha,\beta)
                    +\cT_{\psi,B}(f;\beta,\alpha).
$$
We may assume that $F<\infty$. Since $\A(\alpha,\beta)\le F$,
we have $\cN<\infty$ for each fixed $L$. We claim that for any
$\varepsilon\in(0,1)$,
\begin{equation}\label{eq:smallside}
 \cT_{\psi,B}(1;\alpha,\beta)\le C_\varepsilon F+\varepsilon \cN .
\end{equation}
Here $C_\varepsilon$ depends only on $n,C_*,C_g,\delta$ and
$\varepsilon$. In fact, once \eqref{eq:smallside} is proved,
we can choose $\varepsilon$ so that $C_*\varepsilon\le1/2$
and apply \eqref{eq:inputside} to $\alpha,\beta$.

To prove \eqref{eq:smallside}, let $Q\in\G_{15}$ with
$\alpha(Q)>0$ and fix $a,b,\phi$ in the testing condition on $Q$.
Since $g>0$ $\alpha$-almost everywhere, $0<m_Q<\infty$.
We first restrict the outer radius so that later we can estimate
the test on a large cube by those on smaller cubes. Let
$s=\ell(Q)/16$, $B_0=\min\{B,s/100\}$ and $b'=\min\{b,B_0\}$.
If $b'<b$, then $b'=s/100$. For $x\in Q^\sharp$ and $y\in Q$,
the two kernels agree when $r<s/200$ and we always have
$r\le\sqrt n\,\ell(Q)$. It follows from \eqref{ann} that
$$
 \big\|\one_{Q^\sharp}(T_{\alpha,\phi}^{a,b}
       -T_{\alpha,\phi}^{a,b'})\one_Q\big\|_{2,\beta}
 \le C_n \A(\alpha,\beta)\sqrt{\alpha(Q)}.
$$
Here the second operator is taken to be zero when $b'\le a$.
In this case the required bound on $Q$ follows from the last
inequality. In what follows we assume $a<b'$. Note that
$b'/a\le b/a\le L$.

\step{Cubes with large averages}
For $\kappa>1$ we consider all $A\in\G_{15}$ with $\ell(A)\le s$,
$\alpha(A)>0$ and $m_A>\kappa m_Q$. Denote by $W$ the union of
those $A$ which are contained in $Q$. In each of the $15^n$
dyadic grids, the maximal such cubes contained in $Q$ are
pairwise disjoint up to sets of $\alpha$-measure zero. Summing
$\alpha(A)\le(\kappa m_Q)^{-1}\int_A g\,d\alpha$ over these cubes
gives
\begin{equation}\label{eq:mass-side}
 \alpha(W)\le\frac{15^n}{\kappa m_Q}\int_Qg\,d\alpha
            =\frac{15^n}{\kappa}\alpha(Q).
\end{equation}
In defining the new cutoff we must also include the cubes
which are not contained in $Q$, since \eqref{eq:inputside}
involves all the testing cubes. For the above collection of
cubes $A$ with $m_A>\kappa m_Q$, let
$$
 \lambda(x)=\sup_A\dist(x,A^c),\qquad \psi_1=\max\{\psi,\lambda\}.
$$
Here the supremum over the empty set is zero. Since
$\dist(\cdot,A^c)$ is $1$-Lipschitz and bounded by $s/2$,
$\lambda$ is $1$-Lipschitz and $\lambda\le s/2$. Thus
$\psi_1$ and $\phi_1=\max\{\phi,\lambda\}$ are $1$-Lipschitz
and $\phi_1\ge\psi_1$.

We estimate the difference of the two integrals corresponding to
$\phi$ and $\phi_1$ over $Q\setminus W$ and $W$ separately.
Let $x\in Q^\sharp$ and $r=|x-y|>0$. If $\lambda(x)>r$, there
exists a cube $A$ in the definition of $\lambda$ such that
$\dist(x,A^c)>r$. Then $x,y\in A$. Since $\ell(A)\le s$ and
$x\in Q^\sharp$, we have $A\subset Q$, which implies $y\in W$.

We claim that for $y\in Q\setminus W$,
$$
 W_{\phi_1}(x,y)=W_\phi(x,y).
$$
Indeed, by the preceding observation, $\lambda(x)\le r$ and
$\lambda(y)\le2r$. If $\max\{\phi(x),\phi(y)\}\le64r$, both
cutoffs are equal to one. Otherwise $|\phi(x)-\phi(y)|\le r$
gives $\min\{\phi(x),\phi(y)\}>63r$. Hence on $B(x,r)\cup B(y,r)$,
$$
 \phi(z)>62r,\qquad \lambda(z)\le3r .
$$
Thus $\phi_1=\phi$ on both balls. Since $\zeta$ is supported in
the unit ball, the two averages defining $W_{\phi_1}(x,y)$ agree
with those defining $W_\phi(x,y)$. This proves the claim.

On the other hand, for the integral over $W$ we can estimate
each of the two operators with respect to $\alpha$, since both
$\phi$ and $\phi_1$ are admissible for $\psi,B$. Thus
$$
 \big\|\one_{Q^\sharp}(T_{\alpha,\phi}^{a,b'}
       -T_{\alpha,\phi_1}^{a,b'})\one_W\big\|_{2,\beta}
 \le 2\cN\sqrt{\alpha(W)} .
$$
From these estimates, \eqref{eq:mass-side} and the estimate for
the difference of the two outer truncations, it follows that
\begin{align*}
 \frac{\|\one_{Q^\sharp}T_{\alpha,\phi}^{a,b}\one_Q\|_{2,\beta}}
      {\sqrt{\alpha(Q)}}
 &\le C_n \A(\alpha,\beta)+2\sqrt{15^n/\kappa}\,\cN+\frac{\|\one_{Q^\sharp}T_{\alpha,\phi_1}^{a,b'}\one_Q\|_{2,\beta}}
                  {\sqrt{\alpha(Q)}} .
\end{align*}
\step{A change of measure}
To estimate the last term, let $X=g/m_Q$, $h=\min\{X,M\}$ and
$d\alpha_1=h\,d\alpha$, where $M\ge \kappa$ will be chosen later.
Since $0<h\le M$ $\alpha$-almost everywhere, $\alpha_1$ is locally
finite and has the same null sets as $\alpha$. In particular,
$d\alpha=h^{-1}d\alpha_1$.
We shall apply \eqref{eq:inputside} with $\alpha,\psi,B$ replaced
by $\alpha_1,\psi_1,B_0$, respectively.

Since $h\le M$ and each product in the definition of $\A^2$
contains $\alpha$ only once, we have
$\A(\alpha_1,\beta)^2\le M \A(\alpha,\beta)^2$. For the testing
condition in the reverse direction, the denominator
$\|f\one_A\|_{2,\beta}$ is unchanged. As for the numerator, for
any $a_2,b_2,\phi_2$ admissible for $\psi_1,B_0$, we have
$$
 \|\one_{A^\sharp}T_{\beta,\phi_2}^{a_2,b_2}(f\one_A)\|_{2,\alpha_1}^2
 \le M\|\one_{A^\sharp}T_{\beta,\phi_2}^{a_2,b_2}(f\one_A)\|_{2,\alpha}^2 .
$$
Since $\psi_1\ge\psi$ and $B_0\le B$, we can take the supremum
over these parameters and $A$ to obtain
\begin{equation}\label{eq:opposite-side}
 \A(\alpha_1,\beta)+\cT_{\psi_1,B_0}(f;\beta,\alpha_1)
 \le\sqrt M F .
\end{equation}
For the other testing condition we claim that
\begin{equation}\label{eq:newside}
 \cT_{\psi_1,B_0}(1;\alpha_1,\beta)
 \le C\big(\sqrt M F+\kappa^{(1+\delta)/2}M^{-\delta/2}\cN\big)
\end{equation}
provided $C_g(\kappa/M)^{1+\delta}\le1/2$. Here $C$ depends only
on $n,C_g,\delta$.

For fixed $a_2,b_2,\phi_2$ as above, we estimate the left hand
side on each $A\in\G_{15}$ with $\alpha_1(A)>0$. We consider
the following two cases.

\step{Case 1. $\ell(A)\le s$}
Suppose first that $m_A>\kappa m_Q$. Then $A$ is one of the cubes
in the definition of $\lambda$. For $x\in A^\sharp$ we have
$\phi_2(x)\ge\lambda(x)\ge\dist(x,A^c)\ge7\ell(A)/15$.
Thus it suffices to consider
$7\ell(A)/(15\cdot256)\le|x-y|\le\sqrt n\,\ell(A)$. By
\eqref{ann} with the measures $\alpha_1,\beta$, the norm of
the integral on $A^\sharp$ is bounded by
$C_n \A(\alpha_1,\beta)\sqrt{\alpha_1(A)}$.

Suppose next that $d=m_A/m_Q\le \kappa$. We write $h=X-e$, where
$e=(X-M)_+$. It follows from the first inequality in
\eqref{eq:g-reg} that
$\int_A X^{2+\delta}\,d\alpha\le C_g d^{2+\delta}\alpha(A)$.
Since $e^j\le M^{j-2-\delta}X^{2+\delta}$ for $j=1,2$, we have
$$
 \int_A e\,d\alpha\le C_g M^{-1-\delta}d^{2+\delta}\alpha(A),
 \qquad
 \int_A e^2\,d\alpha\le C_g M^{-\delta}d^{2+\delta}\alpha(A).
$$
We use the first estimate to obtain a lower bound for $\alpha_1(A)$.
In fact, the average of $X$ on $A$ with respect to $\alpha$
is $d$. Hence
$$
 \alpha_1(A)=d\alpha(A)-\int_A e\,d\alpha
 \ge d\alpha(A)\big(1-C_g(d/M)^{1+\delta}\big)
 \ge \tfrac12 d\alpha(A).
$$
Moreover, by H\"older's inequality,
$\|X\one_A\|_{2,\alpha}^2\le C_g^{2/(2+\delta)}d^2\alpha(A)$.
Combining this with the estimate for $\int_A e^2\,d\alpha$
and the lower bound for $\alpha_1(A)$, we obtain
$$
 \frac{\|X\one_A\|_{2,\alpha}}{\sqrt{\alpha_1(A)}}
 \le \sqrt 2\,C_g^{1/(2+\delta)}d^{1/2},\qquad
 \frac{\|e\one_A\|_{2,\alpha}}{\sqrt{\alpha_1(A)}}
 \le \sqrt{2C_g}\,d^{(1+\delta)/2}M^{-\delta/2}.
$$
Let $T=T_{\alpha,\phi_2}^{a_2,b_2}$. By the definition of
$\alpha_1$, we have
$T_{\alpha_1,\phi_2}^{a_2,b_2}\one_A=T(X\one_A)-T(e\one_A)$.
For the first term we use the testing condition for $g$ since
$X=g/m_Q$. For the second term we use the norm of $T$ with
respect to the original measures $\alpha,\beta$. It follows that
\begin{align*}
 \frac{\|\one_{A^\sharp}T_{\alpha_1,\phi_2}^{a_2,b_2}\one_A\|_{2,\beta}}
      {\sqrt{\alpha_1(A)}}
 &\le \frac{F\|X\one_A\|_{2,\alpha}+\cN\|e\one_A\|_{2,\alpha}}
             {\sqrt{\alpha_1(A)}}
 \le C\big(\sqrt d\, F+d^{(1+\delta)/2}M^{-\delta/2}\cN\big).
\end{align*}
This proves \eqref{eq:newside} in Case 1 since $d\le \kappa\le M$.

\step{Case 2. $\ell(A)>s$}
Recall that $s=\ell(Q)/16$ and $Q\in\G_{15}$. Thus $s/15$ is
dyadic and $\ell(A)\ge2s$. Consider the partition of $\R^n$ into
half-open cubes $J$ of side length $s/15$ with origin $z_0$.
For each $J$ meeting $A^\sharp$, the closed cube $15J$ belongs
to $\G_{15}$ and has side length $s$. Moreover, every point in
$15J$ is at distance at most $8s/15$ from $A^\sharp$ in the
maximum norm. Since $8s/15<7\ell(A)/15$, we have $15J\subset A$.

Let $T_1=T_{\alpha_1,\phi_2}^{a_2,b_2}$. For $x\in J\cap A^\sharp$,
$\dist(x,(15J)^c)\ge7s/15>B_0\ge b_2$. This is the reason for
reducing the outer radius at the beginning of the proof. We have
$T_1\one_A(x)=T_1\one_{15J}(x)$. Since $J\subset(15J)^\sharp$,
applying Case 1 to each $15J$ gives
\begin{align*}
 \|\one_{A^\sharp}T_1\one_A\|_{2,\beta}^2
 &\le\sum_J\|\one_{(15J)^\sharp}T_1\one_{15J}\|_{2,\beta}^2
 \le C\big(\sqrt M F+\kappa^{(1+\delta)/2}M^{-\delta/2}\cN\big)^2
       \sum_J\alpha_1(15J).
\end{align*}
As $\sum_J\one_{15J}\le16^n\one_A$, the last sum is bounded by
$16^n\alpha_1(A)$. Taking the supremum over $A,a_2,b_2,\phi_2$
in the two cases proves \eqref{eq:newside}.

\step{Returning to the original measure}
Let $\cN_1=\cN_{\psi_1,B_0}(\alpha_1,\beta)$. Applying
\eqref{eq:inputside} to $\alpha_1,\psi_1,B_0$ and using
\eqref{eq:opposite-side} and \eqref{eq:newside}, we obtain
$$
 \cN_1\le C C_*\big(\sqrt M F+\kappa^{(1+\delta)/2}M^{-\delta/2}\cN\big).
$$
We now estimate $T_{\alpha,\phi_1}^{a,b'}\one_Q$. To use
$d\alpha=h^{-1}d\alpha_1$, we first separate the part of $Q$
on which $h$ is small. For $0<t<1$, let $E=Q\cap\{g<t m_Q\}$.
As $\phi_1\ge\psi$ and $b'\le B$, we deduce from the second
inequality in \eqref{eq:g-reg} that
$$
 \|T_{\alpha,\phi_1}^{a,b'}\one_E\|_{2,\beta}
 \le \cN\sqrt{\alpha(E)}
 \le C_g^{1/2} t^{\delta/2}\cN\sqrt{\alpha(Q)} .
$$
On $Q\setminus E$, $h\ge t$ since $M\ge \kappa>1$. Hence
$$
 \int_{Q\setminus E}h^{-2}\,d\alpha_1
 =\int_{Q\setminus E}h^{-1}\,d\alpha\le t^{-1}\alpha(Q).
$$
On the other hand, $\phi_1\ge\psi_1$, $b'\le B_0$ and $b'/a\le L$.
Thus, by the definition of $\cN_1$,
\begin{align*}
 \|T_{\alpha,\phi_1}^{a,b'}\one_{Q\setminus E}\|_{2,\beta}
 &=\|T_{\alpha_1,\phi_1}^{a,b'}(h^{-1}\one_{Q\setminus E})\|_{2,\beta}
 \le \cN_1\|h^{-1}\one_{Q\setminus E}\|_{2,\alpha_1}
 \le t^{-1/2}\cN_1\sqrt{\alpha(Q)} .
\end{align*}
Combining the estimates on $E$ and $Q\setminus E$ with those
for the differences of the kernels, we have
$$
 \frac{\|\one_{Q^\sharp}T_{\alpha,\phi}^{a,b}\one_Q\|_{2,\beta}}
      {\sqrt{\alpha(Q)}}
 \le C_n \A(\alpha,\beta)
   +\big(2\sqrt{15^n/\kappa}+C_g^{1/2}t^{\delta/2}\big)\cN+t^{-1/2}\cN_1 .
$$
Note that $W$ was used to estimate the difference of the
two kernels, while $E$ was used to estimate the integral with
$\phi_1$. Thus $W$ and $E$ may intersect. Substituting the
estimate for $\cN_1$, we obtain
\begin{equation}\label{eq:finalerr}
\begin{aligned}
 \frac{\|\one_{Q^\sharp}T_{\alpha,\phi}^{a,b}\one_Q\|_{2,\beta}}
      {\sqrt{\alpha(Q)}}
 &\le C(1+C_*\sqrt{M/t})F\\
 &\quad+\left(2\sqrt{15^n/\kappa}+C_g^{1/2}t^{\delta/2}
    +C C_* t^{-1/2}\kappa^{(1+\delta)/2}M^{-\delta/2}\right)\cN .
\end{aligned}
\end{equation}
\step{Choice of the constants}
In \eqref{eq:finalerr}, $C$ depends only on $n,C_g,\delta$ and
the fixed cutoff functions. Since we estimated both integrals
over $W$ with respect to $\alpha$, the term $2\sqrt{15^n/\kappa}$ is
independent of $M$. For any given $\varepsilon\in(0,1)$, we
first choose
$$
 \kappa=36\cdot15^n\varepsilon^{-2},\qquad
 t=\left(\frac{\varepsilon}{3\sqrt{C_g}}\right)^{2/\delta}.
$$
Then $2\sqrt{15^n/\kappa}=C_g^{1/2}t^{\delta/2}=\varepsilon/3$.
With $\kappa$ and $t$ fixed, we let
$$
 M=\max\bigg\{\kappa(2C_g)^{1/(1+\delta)},\
 \bigg(\frac{3C C_*t^{-1/2}\kappa^{(1+\delta)/2}}{\varepsilon}\bigg)^{2/\delta}
 \bigg\}.
$$
It follows from the choice of $M$ that
$$
 C_g(\kappa/M)^{1+\delta}\le\tfrac12,\qquad
 C C_* t^{-1/2}\kappa^{(1+\delta)/2}M^{-\delta/2}\le\varepsilon/3 .
$$
The first inequality gives the condition on $M$ in
\eqref{eq:newside}. By the second inequality, the coefficient
of $\cN$ in \eqref{eq:finalerr} is at most $\varepsilon$. Since
$\kappa,t,M$ are independent of $Q,a,b,\phi$ and, for fixed $C_*$,
of $L$, taking the supremum in \eqref{eq:finalerr} gives
\eqref{eq:smallside} with $C_\varepsilon=C(1+C_*\sqrt{M/t})$.

We now apply \eqref{eq:inputside} to the original measures
$\alpha,\beta$ and the original $\psi,B$. By \eqref{eq:smallside},
$$
 \cN\le C_*\big(F+\cT_{\psi,B}(1;\alpha,\beta)\big)
   \le C_*(1+C_\varepsilon)F+C_*\varepsilon \cN .
$$
Taking $\varepsilon=(2C_*)^{-1}$ and using the fact that
$\cN<\infty$, we subtract $\cN/2$ from both sides to obtain
$\cN\le2C_*(1+C_\varepsilon)F$. In particular, the constant is
uniform in $L$ if the same $C_*$ works for all $L$. This proves
the lemma.
\end{proof}

\subsection{Completion of the proof of Theorem~\ref{Tb}}
To complete the proof of Theorem~\ref{Tb}, we apply
Lemma~\ref{lem:tbside} twice. Suppose that $g_*$ satisfies
\eqref{eq:g-reg} with respect to $\beta$. We first apply the
lemma with the measures interchanged and $f=1$. Thus for each
fixed $\alpha$, the testing function on the $\alpha$ side
is $\one_A$. By \eqref{input}, the hypothesis \eqref{eq:inputside}
holds for every choice of the other measure and every $\psi,B$.
Since $\cN_{\psi,B}$ and $\A$ are symmetric in the two measures,
we obtain
$$
 \cN_{\psi,B}(\alpha,\beta)
 \le C_*\big(\A(\alpha,\beta)+\cT_{\psi,B}(1;\alpha,\beta)
                           +\cT_{\psi,B}(g_*;\beta,\alpha)\big).
$$
Observe that $C_*$ depends only on $n$, the fixed cutoff functions
and the constants for $g_*$ in \eqref{eq:g-reg}. In particular,
it is independent of $\alpha,\psi,B,L$. Hence, keeping $\beta,g_*$
fixed, we can replace $\alpha,\psi,B$ by $\alpha_1,\psi_1,B_0$
in this inequality. All the averages of $g_*$ are still taken
with respect to $\beta$.

We can now apply Lemma~\ref{lem:tbside} with $f=g_*$, using the
last inequality as \eqref{eq:inputside}. For $g$ satisfying
\eqref{eq:g-reg} with respect to $\alpha$, this gives
\begin{equation}\label{eq:tbsideboth}
 \cN_{\psi,B}(\alpha,\beta)\lesssim
 \A(\alpha,\beta)+\cT_{\psi,B}(g;\alpha,\beta)
                       +\cT_{\psi,B}(g_*;\beta,\alpha).
\end{equation}
The first application uses the exponent in \eqref{eq:g-reg} for
$g_*$ and the second uses that for $g$. Thus the two exponents
may be different.

Finally, let $\psi=0$ and $(\alpha,\beta)=(\mu,\nu)$. Since
$T_{\mu,0}^{a,b}=S_\mu^{a,b}$ and each $0<a<b$ with $b/a\le L$
is admissible for $B\ge b$, it follows from \eqref{eq:tbsideboth}
and Lemma~\ref{lem:Whitney} applied in both directions that
$$
 \cN_L\le\sup_{B>0}\cN_{0,B}(\mu,\nu)
 \lesssim \A(\mu,\nu)+\cT_L(g)+\cT_L^*(g_*).
$$
This proves Theorem~\ref{Tb}. Taking $g=u$ and $g_*=v^{-1}$
gives the first inequality in \eqref{absorb}.\qed

\section{The \texorpdfstring{$L^2$}{L²} estimate for suppressed Riesz transforms}\label{sec:suppressed}

In Section~\ref{sec:tbside} we used \eqref{input} for different
pairs of measures and different lower bounds $\psi$ for $\phi$.
We first fix $\phi\ge\psi$ and prove an $L^2$ estimate independent
of $\phi$. We then take the supremum over all such $\phi$.

In Sections~\ref{sec:suppressed}--\ref{induction} we denote the two positive Radon
measures by $\sigma$ and $w$. Recall that
$K(x)=x/|x|^{n+1}$ for $x\ne0$, and let $\chi$ be as in
Section~\ref{hilbert}.

Let $\lambda$ be a nonnegative $1$-Lipschitz function on $\R^n$.
For $x\ne y$, write $r=|x-y|$ and
$\Lambda(x,y)=\max(\lambda(x),\lambda(y))$. Suppose that
$W(x,y)=W(y,x)$ is smooth off the diagonal, $0\le W\le1$ and
\begin{equation}\label{eq:W}
 W=0\ \text{if } r\le\Lambda/256,\qquad
 W=1\ \text{if } r\ge\Lambda/64,\qquad
 |D^j W(x,y)|\le C_W r^{-j}\quad(1\le j\le n+1).
\end{equation}
Here we take derivatives with respect to $x$ and $y$. Note that
when $\lambda=0$ we have $W=1$ off the diagonal. We fix
$\lambda$ and $W$ independently of the truncation parameters.
For $\tau=(a,b)$ with $0<a<b<\infty$, let
$$
 K_\tau(z)=\chi(|z|/a)\chi(b/|z|)K(z),\qquad
 \mathcal K_\tau(x,y)=W(x,y)K_\tau(x-y).
$$
We set both kernels equal to zero on the diagonal and define
$$
 T_\sigma^\tau f(x)=\int_{\R^n}\mathcal K_\tau(x,y)f(y)\,d\sigma(y)
$$
and $T_w^\tau$ by interchanging $\sigma$ and $w$.
We use $\|\cdot\|_{2,w}$ for the $L^2(w)$ norm of either a
scalar-valued or a vector-valued function.

Unless otherwise specified, $Q$ denotes a bounded closed cube of
positive side length with sides parallel to the given coordinate
axes. We denote its center and side length by $c_Q$ and $\ell(Q)$,
respectively, and by $tQ$ the cube with center $c_Q$ and side
length $t\ell(Q)$. For fixed $z\in\R^n$, let
$$
 \mathcal Q_z=\{z+2^k(m+[0,15]^n): k\in\mathbb Z,\ m\in\mathbb Z^n\}.
$$
In the local testing conditions we use only cubes in $\mathcal Q_z$.
Observe that for any fixed integer $j$, replacing $2^k$ by
$\theta 2^k$ with $\theta=2^{-j}$ amounts to replacing $k$ by
$k-j$. Thus we obtain the same collection of cubes.

Let $Q^\sharp=(1/15)Q$ and fix $0<B_0\le\infty$. For $R_*\ge2$,
let
$$
 \mathcal I_{R_*}=\{(a,b):0<a<b<\infty,\quad b\le B_0,\quad b/a\le R_*\}.
$$
In the following definitions we keep $B_0,z,\lambda,W$ fixed as
the cube and the two radii vary. We allow the boundaries of the
testing cubes to have positive measure. Set
\begin{align*}
 \cN(R_*)&=\sup_{\tau\in\mathcal I_{R_*}}
      \|T_\sigma^\tau\|_{L^2(\sigma)\to L^2(w;\R^n)},\\
 \cT_0(R_*)&=\sup_{\tau\in\mathcal I_{R_*},\,Q\in\mathcal Q_z}
      \frac{\|\one_{Q^\sharp} T_\sigma^\tau\one_Q\|_{2,w}}{\sqrt{\sigma(Q)}},
 &\cT_0^*(R_*)&=\sup_{\tau\in\mathcal I_{R_*},\,Q\in\mathcal Q_z}
      \frac{\|\one_{Q^\sharp} T_w^\tau\one_Q\|_{2,\sigma}}{\sqrt{w(Q)}} .
\end{align*}
As before we omit the quotients with zero denominator. In the
two one-tailed conditions we take the suprema over all cubes
with sides parallel to the original axes. More precisely, let
$$
 A=\sup_Q w(Q)\int_{Q^c}\frac{d\sigma(y)}{(\ell(Q)+|y-c_Q|)^{2n}},
 \qquad
 A^*=\sup_Q \sigma(Q)\int_{Q^c}\frac{dw(x)}{(\ell(Q)+|x-c_Q|)^{2n}} .
$$
In the notation of Section~\ref{hilbert}, we have
$$
 \A=\A(\sigma,w)=\sqrt{A+A^*},\qquad
 G(R_*)=\A+\cT_0(R_*)+\cT_0^*(R_*).
$$

\begin{theorem}\label{thm:main}
Let $n\ge1$. For every $R_*\ge2$ and all positive Radon measures
$\sigma,w$ on $\R^n$,
including those with common atoms,
\begin{equation}\label{eq:main}
 \cN(R_*)\le C_{n,\chi,C_W}\big(\A+\cT_0(R_*)+\cT_0^*(R_*)\big).
\end{equation}
The constant is independent of $R_*,B_0,z,\lambda$ and the measures.
\end{theorem}

In the test on $Q$ we take the norm over $Q^\sharp$.
On the line we apply this test to
$Q=15J$ and estimate the integral over $J$. In higher dimensions
we apply it on the sets $E_A\subset A^\sharp$ in the proof of
Lemma~\ref{signed}.

We first fix $\tau$ and then take the supremum over
$\tau\in\mathcal I_{R_*}$. We write $G=G(R_*)$,
$\cT_0=\cT_0(R_*)$ and $\cT_0^*=\cT_0^*(R_*)$.

Both tests are for the Riesz transform. To compare them
with the tests for the adjoints of the individual components,
let $f,g$ be bounded functions with compact support. For each
coordinate vector $e_i$, by the antisymmetry of $\mathcal K_\tau$
and Fubini's theorem we have
$$
    \int_{\R^n} (T_\sigma^\tau f)\cdot e_i\,g\,dw
    =
    -\int_{\R^n} f\,(T_w^\tau g)_i\,d\sigma
$$
since $|K_\tau|\le a^{-n}$ and both measures are locally finite.
Hence, whenever $T_\sigma^\tau$ is bounded, we obtain by density
$$
    (T_\sigma^\tau)^*(e_i g)=-(T_w^\tau g)_i.
$$
It follows that $\cT_0^*$ is comparable to the maximum of the
testing constants for the adjoints of the $n$ components. The
constants of comparison depend only on $n$.

In the definition of $A$ and $A^*$ the integration over $Q^c$
is essential when the two measures have common point masses.
For example, if $\sigma=w=\delta_z$, both testing constants
are zero, while $\sigma(Q)w(Q)/\ell(Q)^{2n}$ tends to infinity
as $Q$ shrinks to $z$.

\subsection{The polynomial testing conditions}
Let $J$ be a cube at distance $R$ from $y$. Subtracting the
value of the kernel at the center of $J$ gives a bound of order
$\ell(J)/R^{n+1}$. With cancellation up to degree $n$ we obtain
$C\ell(J)^{n+1}/R^{2n+1}$. In Section~\ref{prelim} we explain
why this suffices for the sum over the larger cubes.

Let $\Pn$ denote the space of real polynomials of total degree
at most $n$. We will show that for any $p\in\Pn$, any cube $Q$
in the original axes and any $\tau\in\mathcal I_{R_*}$,
\begin{equation}\label{eq:polytest}
 \|T_\sigma^\tau(p\one_Q)\|_{2,w}\le CG\|p\one_Q\|_{2,\sigma}
\end{equation}
with the same estimate when $\sigma$ and $w$ are interchanged.
Here the norm on the left is taken over $\R^n$, and the constant
is independent of $p,Q$ and $\tau$.

Rahm, Sawyer and Wick \cite{RSW} constructed weighted Alpert wavelets
for locally finite measures. In their conjecture on the real line
\cite[Section~4]{RSW} (Conjecture~16 in the arXiv version), they
used local polynomial testing with the normalization in
\eqref{eq:polytest}, together with higher order energy conditions.
Sawyer \cite[Theorem~3]{SawyerPoly} estimated the global testing
constants for rescaled monomials in terms of the global testing
constants for indicators and a small multiple of the operator norm.

We point out why it is necessary to keep $\|p\one_Q\|_{2,\sigma}$
on the right hand side of \eqref{eq:polytest}. Let
$m_{\beta,Q}(x)=((x-c_Q)/\ell(Q))^\beta$, $|\beta|\le n$.
Suppose $\|T_\sigma^\tau(m_{\beta,Q}\one_Q)\|_{2,w}\le M\sqrt{\sigma(Q)}$
for each $\beta$. Then for $p=\sum_\beta c_\beta m_{\beta,Q}$
the triangle inequality gives
$$
 \|T_\sigma^\tau(p\one_Q)\|_{2,w}
 \le M\sqrt{\sigma(Q)}\sum_\beta|c_\beta|.
$$
For example, let $Q=[-1,1]^n$, $p(x)=x_1=2m_{e_1,Q}(x)$
and $\sigma_\delta=\delta_0+\delta_{\delta e_1}$, $0<\delta<1$.
A direct calculation gives
$$
 \sqrt{\sigma_\delta(Q)}\sum_\beta|c_\beta|=2\sqrt2,\qquad
 \sqrt{\sigma_\delta(Q)}\sup_Q|p|=\sqrt2,\qquad
 \|p\one_Q\|_{2,\sigma_\delta}=\delta .
$$
As $\delta$ tends to zero, neither of the first two quantities
is bounded by a constant times the third.

On the real line $p$ is affine. For $p\not\equiv0$ we choose
subintervals away from its zero and from the endpoints of the
testing interval. On each subinterval we use
$p(y)-p(x)=p'(x)(y-x)$ to estimate the error in replacing $p(y)$
by $p(x)$. We give the details in Section~\ref{sec:affine}.

For $n\ge2$, to prove \eqref{eq:polytest} we consider the zero
sets of $p$ and of its nonzero first partial derivatives. Away from these
sets we choose cubes on which the supremum and infimum of $|p|$
are comparable. On each of these cubes we can use the testing
condition for the indicator of the cube. For the remaining part
of the integral we prove an $L^2$ inequality with a truncation
depending on the distance to a closed semialgebraic set $S$.

The induction is on the dimension of $S$. Both measures are
still on $\R^n$. In fact, on a smooth graph of dimension $d$
we need only consider polynomials of the $d$ horizontal variables.
The zero set of any such nonzero polynomial on the graph has
dimension at most $d-1$ if it is nonempty. This use of induction
is related to Guth's induction on the dimension of algebraic
varieties in polynomial partitioning for Fourier restriction
\cite{Guth}. In our case the polynomial arises from the orthogonal
projection on a cube.

\subsection{Outline of the proof of Theorem~\ref{thm:main}}\label{prelim}
We first deduce the norm inequality from the two one-tailed
conditions and the polynomial tests. In Section~\ref{ordered}
we follow \cite[Sections~3--5]{V}. We first sum over the
ancestors using ordinary averages. As in \cite{V}, we do this
between successive regular cubes. We then pass to polynomial projections
by the matrix Carleson embedding theorem of Culiuc and Treil
\cite{CT}. The moment matrices may be singular and their ranks
may vary from cube to cube.

Lemma~\ref{rad} and \eqref{eq:variable} are Lemma~2.2 and (2.3)
of \cite{V}. Theorem~\ref{abstract}, Proposition~\ref{orderprop}
and Lemma~\ref{matemb} correspond to Theorem~3.1,
Proposition~3.2 and Lemma~4.1 of \cite{V}, respectively.

To deduce the polynomial tests from the tests on indicators
in dimension $n\ge2$, we adapt the induction in
\cite[Sections~6--10]{V}. Here we need estimates uniform in
$W_\phi$. For $Q\in\mathcal Q_z$ we test on $\one_Q$ and take
the norm only over $Q^\sharp=\tfrac1{15}Q$. Even when we enlarge
the interval of integration in Section~\ref{pos}, we use these
tests only for $b\le B_0$ and $b/a\le R_*$.

Throughout the proof of Theorem~\ref{thm:main} all kernels are zero on the
diagonal. We consider real-valued functions. The result for
complex-valued functions follows by taking real and imaginary
parts. Unless otherwise specified, $C$ denotes a positive constant
depending only on $n,\chi,C_W$ and may vary from line to line.
We write $X\lesssim Y$ if $X\le CY$ and $X\sim Y$ if $X\lesssim Y$
and $Y\lesssim X$.

\proofstep{The degree of cancellation.}
Let $Q$ be a cube of side length $s$ for the measure $\sigma$
and let $J\subset Q$ be a cube for $w$ with $\ell(J)=2^{-h}s$,
where $h$ is a fixed large integer. Suppose that $P$ is a strict
dyadic ancestor of $Q$ and $\ell(P)=L$. To apply \eqref{eq:critical}
we need the factor $s^n/L^{2n}$. If we use only the mean zero
property on $J$, then even at distance $L$ the first derivative
estimate gives
$$
 \frac{\ell(J)}{L^{n+1}}
 =2^{-h}\left(\frac Ls\right)^{n-1}\frac{s^n}{L^{2n}} .
$$
For $n\ge2$ the factor $(L/s)^{n-1}$ can be arbitrarily large.

Suppose now that $J$ satisfies \eqref{eq:good} and that $y$ lies
outside the child of $P$ containing $Q$. Taking $\gamma=1/(2n+1)$,
we have
$$
 R=\dist(y,J)\ge 2^{-h/2}s^\gamma(L/2)^{1-\gamma},
 \qquad
 \frac{\ell(J)^{n+1}}{R^{2n+1}}
 \le 2^{2n-h/2}\frac{s^n}{L^{2n}} .
$$
By Taylor's formula, the remainder after subtracting the
polynomial of degree $n$ is bounded by $C\ell(J)^{n+1}/R^{2n+1}$.
Since $(1-\gamma)(2n+1)=2n$, we obtain the required power of $L$.

When $n=1$, the mean zero property already gives the factor
$s/L^2$ if the distance from $y$ to $J$ is comparable to $L$.
However, from \eqref{eq:good} we have only $R\ge R_0$, where
$$
    R_0=2^{-h/2}s^{1/3}(L/2)^{2/3},
$$
which may be much smaller than $L$. At this distance the two
estimates involve, respectively,
$$
    \frac{\ell(J)}{R_0^2}
    =2^{4/3}\left(\frac{L}{s}\right)^{2/3}\frac{s}{L^2},
    \qquad
    \frac{\ell(J)^2}{R_0^3}
    =4\cdot 2^{-h/2}\frac{s}{L^2}.
$$
The first bound contains the extra factor $(L/s)^{2/3}$. Thus
even on the line we use cancellation with respect to both $1$
and $x$.

We next explain the summation over the ancestors in
Proposition~\ref{orderprop}. For $P$ in a dyadic tree with largest cube $O$ and
$\sigma(O)>0$, let
$$
 m_P=\sum_{P\subseteq I\subseteq O}
          \left(\frac{\ell(P)}{\ell(I)}\right)^{2n}\sigma(I).
$$
Here the sum includes $P$ and $O$. For two cubes which are $k$
generations apart, both \eqref{eq:out} and \eqref{eq:in} contain
the factor $2^{-2nk}$. The contribution of $P$ itself contains
$\sigma(P)^2/m_P$, whereas that of its strict ancestors contains
$m_P$.

If $m_P\le 2^{2n}\sigma(P)$, we can estimate the latter by
$2^{2n}\sigma(P)$. We therefore select the successive cubes for
which this inequality holds. Between two successive selections
we use the Carleson estimate \eqref{eq:bad} for $\sigma(P)^2/m_P$.
We give an example at the end of Section~\ref{sec:tree} to explain
why we need this restriction in the Carleson estimate.

\proofstep{The dependence on the polynomial.}
For a nonzero $p\in\Pn$, let
$$
 V(p)=\{p=0\}\cup
       \bigcup_{i:\,\partial_i p\not\equiv0}\{\partial_i p=0\}.
$$
To see why we include the zero sets of the derivatives, consider
$p(x)=x_1^2+\delta^2$ with $\delta>0$ and $n\ge2$. This polynomial
has no real zeros. However, for $Q=[-1,1]^n$ we have
$$
    \frac{\sup_Q|p|}{\inf_Q|p|}
    =1+\delta^{-2},
$$
which tends to infinity as $\delta$ tends to zero. In this
example $\partial_1p$ vanishes on the hyperplane $x_1=0$.

We describe the argument for $n\ge2$. For a given $Q$ and $p$,
let $S$ be the union of $V(p)$ and the
hyperplanes containing the faces of $Q$. We split the integral
into two parts by using the cutoff
$$
 \chi\left(\frac{|x-y|}{\theta\,\dist(x,S)}\right),
$$
where $\theta>0$ is small. We take this factor to be one when
$x\in S$ and $x\ne y$. Consider first the integral with one
minus this cutoff. In this case $|x-y|<2\theta\,\dist(x,S)$.
For $y\in Q$ we can find cubes $A\subset Q$ containing $x,y$
such that a fixed enlargement of each $A$ is disjoint from $V(p)$.
Consequently $p$ and each of its nonzero first partial derivatives
have constant sign on this enlargement. In the proof of
Lemma~\ref{signed} we show that
$$
 \sup_A|p|+\ell(A)\sup_A|\nabla p|\le C_n\inf_A|p|.
$$
We write $p(y)=p(x)+(p(y)-p(x))$. For the first term we apply
the testing condition on $A$ and use
$\sup_A|p|\sqrt{\sigma(A)}\le C_n\|p\one_A\|_{2,\sigma}$.
For the second term, by the mean value theorem the estimate for
the gradient gives the factor $|x-y|/\ell(A)$, which is summable
over the successive annuli.

For the integral with the cutoff we prove an $L^2$ estimate for
arbitrary functions by induction on $\dim S$. The estimate is
uniform for $S$ in a fixed semialgebraic family. When $\dim S=0$,
$S$ is a finite set and the estimate follows from Lemma~\ref{rad}.

To see how the dimension enters the proof, consider a smooth
graph $\Phi(u)=(u,\varphi(u))$ of dimension $1\le d<n$. Write
$x=(u_x,v_x)$ and $y=(u_y,v_y)$. We replace $x-y$ in the kernel
by $\Phi(u_x)-\Phi(u_y)$ and introduce cutoffs depending on the
heights of $x$ and $y$ above the graph. We use the normal component
of the Riesz transform to estimate the error. In fact, in the proof
of \eqref{eq:sourceheight}, summing over the dyadic subcubes of
a $d$-dimensional cube gives the series
$$
    \sum_{j\geq 0}2^{(d-n)j}.
$$
This series converges since $d<n$. When $d=n$ we apply
Lemma~\ref{signed} with $t=0$ and do not use this sum.

For a cube $J$ near the graph and $y$ sufficiently far from $J$,
the new kernel depends on $x\in J$ only through $u_x$. Hence on
such cubes we need only the cancellation and testing conditions
for polynomials $q(u)$ in $d$ variables. For $q\not\equiv0$, the
set $\Phi(V(q))$, if nonempty, has dimension at most $d-1$.

We choose the axes of the polynomial testing cube so that the
intersection of each of its face hyperplanes with the graph also
has dimension at most $d-1$. We can then apply the induction
hypothesis to the union of these intersections and $\Phi(V(q))$.
We point out that the smaller cubes $A$ on which we test the
indicators still belong to $\mathcal Q_z$. Thus all the testing
conditions on indicators are taken in the original coordinates.
We use both one-tailed conditions throughout the proof.

\subsection{Consequences of the one-tailed conditions}
For any cube $Q$, let
$$
    \cM(Q):=\iint_{Q\times Q}
    \one_{\{x\ne y\}}\,dw(x)d\sigma(y)
$$
denote the mass of $w\times\sigma$ on $Q\times Q$ off the
diagonal. Equivalently,
$$
    \cM(Q)=w(Q)\sigma(Q)
    -\sum_{z\in Q}w(\{z\})\sigma(\{z\}).
$$

\begin{lemma}\label{lem:tails}
For every cube $Q$ we have
\begin{equation}\label{eq:off}
    \cM(Q)\leq C\A^2\ell(Q)^{2n}.
\end{equation}
\end{lemma}
\begin{proof}
We first assume that the boundary of every dyadic subcube of
$Q$, including $Q$ itself, has measure zero with respect to
both $\sigma$ and $w$. For any two distinct points of $Q$ off
these boundaries there is a unique smallest dyadic subcube
$P$ of $Q$ containing both points. The two points belong to
different children of $P$. For any two such children $C_1,C_2$,
by the definition of $A$ we have
$$
 w(C_1)\sigma(C_2)
 \le C\ell(P)^{2n} w(C_1)\int_{C_1^c}
               \frac{d\sigma(y)}{(\ell(C_1)+|y-c_{C_1}|)^{2n}}
 \le C\A^2\ell(P)^{2n} .
$$
Summing over all ordered pairs of distinct children of $P$
and then over $P$, we obtain
\begin{align*}
 \cM(Q)&=\sum_{P\subseteq Q}
       \sum_{\substack{C_1,C_2\in\ch(P)\\ C_1\ne C_2}}
                        w(C_1)\sigma(C_2)
 \le C\A^2\sum_{j\ge0}2^{nj}(2^{-j}\ell(Q))^{2n}
 \le C\A^2\ell(Q)^{2n}.
\end{align*}
Here the sum over $P$ includes $Q$. For a general cube $Q$ we
start with the concentric cube of side length $2\ell(Q)$ and
translate it slightly so that it still contains $Q$. By Fubini's
theorem we can choose the translation so that all the dyadic
boundaries have measure zero for both measures. Applying the above
estimate to this larger cube gives \eqref{eq:off}.
\end{proof}

We give three consequences of Lemma~\ref{lem:tails} which we
will use below. First, for a positive Radon measure $\mu$, let
$$
 \mu^\circ(Q)=\mu(Q)-\sup_{z\in Q}\mu(\{z\}).
$$
Since the mass of the diagonal in $Q\times Q$ is
$\sum_{z\in Q}w(\{z\})\sigma(\{z\})$, we have
$$
 \sigma(Q)w^\circ(Q)\le \cM(Q),\qquad
 w(Q)\sigma^\circ(Q)\le \cM(Q).
$$
In fact, it suffices to take the supremum over the set
$\mathcal Z_{\sigma,w}$ of common point masses. With the
convention $\sup\varnothing=0$, we have
$$
 \sum_{z\in Q\cap\mathcal Z_{\sigma,w}}w(\{z\})\sigma(\{z\})
 \le\sigma(Q)\sup_{z\in Q\cap\mathcal Z_{\sigma,w}}w(\{z\}),
$$
which gives the punctured inequality
$$
 \sigma(Q)\left(w(Q)-\sup_{z\in Q\cap\mathcal Z_{\sigma,w}}w(\{z\})\right)
 \le \cM(Q)\le C\A^2\ell(Q)^{2n}.
$$
The same estimate holds with $\sigma$ and $w$ interchanged.

Second, we can use the estimates for $\cM(Q)$ and for the two
tails on cubes with arbitrary orientations and with any choice
of open or closed faces. To see this, let $Q'$ be the cube with
the same center as $Q$, with sides parallel to the original axes
and with side length $2\sqrt n\,\ell(Q)$. Then $\cM(Q)\le \cM(Q')$.
Writing $l=\ell(Q)$ and splitting $Q^c$ into $Q'\setminus Q$ and
$(Q')^c$, we obtain
\begin{align*}
 w(Q)\int_{Q^c}\frac{d\sigma(y)}{(l+|y-c_Q|)^{2n}}
 &\le l^{-2n}w(Q)\sigma(Q'\setminus Q)
    +C_n w(Q')\int_{(Q')^c}
            \frac{d\sigma(y)}{(\ell(Q')+|y-c_{Q'}|)^{2n}}\\
 &\le l^{-2n}\cM(Q')+C_n A\le C_n \A^2 .
\end{align*}
Interchanging $w$ and $\sigma$ gives the other estimate. The
same proof applies to a ball if we take $l$ to be its diameter.

Third, for $s>0$, let $A_s=A_s^\sigma$. Then
\begin{equation}\label{eq:ann}
 A_s f(x)=s^{-n}\int_{s\le |x-y|<2s} f(y)\,d\sigma(y),
 \qquad \|A_s f\|_{2,w}\le C\A\|f\|_{2,\sigma}.
\end{equation}
This follows from \eqref{ann} with $\mu=\sigma$, $\nu=w$ and
the estimate for $\cM(Q)$ in \eqref{eq:off}. By positivity the
estimate also holds if we restrict the integral to any measurable
set of pairs $(x,y)$. In particular, if $\A<\infty$ and the kernel
is bounded in absolute value by
$C|x-y|^{-n}\one_{\{a\le|x-y|\le b\}}$, summing \eqref{eq:ann}
over the annuli gives an operator norm at most $C\A(1+\log(b/a))$.
This proves the finiteness of the norm for each fixed truncation.

\step{Increasing the range of radii}
Let $\tau=(a,b)\in\mathcal I_{R_*}$ and $F\ge1$. For
$a/F\le a'\le a$ and $b\le b'\le Fb$, we have
\begin{equation}\label{eq:increase}
 \|T_\sigma^{(a',b')}-T_\sigma^{(a,b)}\|_{L^2(\sigma)\to L^2(w;\R^n)}
 \le C_n(1+\log F)\A .
\end{equation}
In fact, the two kernels coincide unless
$r\in[a/F,2a]\cup[b/2,Fb]$, and their difference is bounded by
$r^{-n}$ in absolute value. Covering these two intervals by
$O(1+\log F)$ dyadic annuli and applying \eqref{eq:ann}, we
obtain \eqref{eq:increase}. The same proof applies if we multiply
the difference by a function of absolute value at most one, or
if we interchange the two measures. We will use this observation
in Section~\ref{pos} when $b'$ may exceed $B_0$.

\subsection{Carleson embedding and estimates on annuli}\label{elementary}
For $0<\mu(Q)<\infty$ we write
$\av{f}_Q^\mu=\mu(Q)^{-1}\int_Q f\,d\mu$ and set this average
equal to zero when $\mu(Q)=0$.

We recall the following form of the Carleson embedding inequality.
Let $\mathcal F$ be a collection of measurable sets of finite
$\mu$-measure such that any two sets are disjoint or one contains
the other. Suppose that $\lambda_F\ge0$ and
$\sum_{F\subseteq S}\lambda_F\le B\mu(S)$ for each $S\in\mathcal F$.
Then
$$
 \sum_{F\in\mathcal F}\lambda_F|\av{f}_F^\mu|^2
 \le 4B\|f\|_{2,\mu}^2 .
$$
It suffices to prove this for finite collections. Let
$M_{\mathcal F}f(x)$ be the supremum of the averages of $|f|$
over all $F\in\mathcal F$ containing $x$, with value zero if
there is no such $F$. For $\lambda>0$ we consider the maximal
sets $F$ for which $\av{|f|}_F^\mu>\lambda$. These sets are
pairwise disjoint and their union is $\{M_{\mathcal F}f>\lambda\}$.
Thus
$$
 \sum_{\av{|f|}_F^\mu>\lambda}\lambda_F
 \le B\mu\{M_{\mathcal F}f>\lambda\},\qquad
 \lambda\mu\{M_{\mathcal F}f>\lambda\}
 \le\int_{\{M_{\mathcal F}f>\lambda\}}|f|\,d\mu .
$$
Integrating the second inequality with respect to $2\,d\lambda$
and using the Cauchy--Schwarz inequality, we obtain
$\|M_{\mathcal F}f\|_2^2\le2\|f\|_2\|M_{\mathcal F}f\|_2$.
The required estimate now follows by integrating the first inequality
with respect to $2\lambda\,d\lambda$.

We will also need to estimate the integral over those pairs $x,y$
for which $|x-z|$ and $|y-z|$ are both bounded by $C|x-y|$.
For this purpose we prove the following lemma.

\begin{lemma}\label{rad}
Assume that $\A<\infty$. For $z\in\R^n$, let
$$
 L_z(x,y)=\frac{\one_{\{x\ne y\}}}{\max(|x-z|,|y-z|)^n},
 \qquad L_z(z,z)=0 .
$$
Then the operator with kernel $L_z$ is bounded from $L^2(\sigma)$
to $L^2(w)$ with norm at most $C\A$, independently of $z$.
\end{lemma}
\begin{proof}
Let $D_k=\{y:|y-z|\le2^{k-1}\}$ and $E_k=D_{k+1}\setminus D_k$.
We first consider the case $0<|x-z|/2\le |y-z|\le2|x-z|$.
Then $x\in E_k$ and $y\in E_j$ for some $j,k$ with $|j-k|\le1$.
On each such product $E_k\times E_j$, the square of the
Hilbert--Schmidt norm is bounded by
$2^{-2n(k-1)}\cM(D_{k+2})\le C\A^2$. Summing the absolute values
of the pairings and using Cauchy--Schwarz, we obtain the bound
$$
 C\A\sum_{|j-k|\le1}\|\one_{E_j}f\|_{2,\sigma}
                       \|\one_{E_k}g\|_{2,w}
 \le 3C\A\|f\|_{2,\sigma}\|g\|_{2,w}.
$$
Next suppose that $|x-z|>2|y-z|$. If $x\in E_k$, then $y\in D_k$.
Let $u_k=\sigma(D_k)$ and $v_k=2^{-2nk}w(E_k)$. By the one-tailed
condition on $D_k$,
$$
 u_k\sum_{j\ge k}v_j\le C\A^2.
$$
We claim that $\sum_{k\le m}v_ku_k^2\le C\A^2u_m$ for every $m$.
It suffices to consider $u_m>0$ and a finite range of $k\le m$.
For each $i\ge0$ we group together those $k$ for which
$2^{-i-1}u_m<u_k\le2^{-i}u_m$. If this group is nonempty, let
$k_i$ be its least index. Applying the last inequality at $k_i$
gives
$$
 \sum_{k\ {\rm in\ group}\ i}v_ku_k^2
 \le 2^{-2i}u_m^2\sum_{j\ge k_i}v_j
 \le C\A^2\frac{2^{-2i}u_m^2}{u_{k_i}}
 \le C\A^2 2^{-i}u_m .
$$
The terms with $u_k=0$ vanish. Summing in $i$ and letting the
lower endpoint of the range of $k$ tend to $-\infty$ proves
the claim. Applying the preceding Carleson embedding inequality
with $\lambda_{D_k}=v_ku_k^2$, we obtain
$$
 \sum_k v_k\left(\int_{D_k}|f|\,d\sigma\right)^2
 \le C\A^2\|f\|_{2,\sigma}^2 .
$$
For $x\in E_k$ the integral over $|y-z|<|x-z|/2$ is bounded
in absolute value by $2^{-n(k-1)}\int_{D_k}|f|\,d\sigma$.
Thus the last estimate gives the desired bound after squaring,
integrating over $E_k$ and summing over $k$.

Finally, for $|y-z|>2|x-z|$ we interchange the measures in
the second case and use duality. The last two cases also cover
all pairs for which exactly one of $x,y$ is equal to $z$.
\end{proof}

\step{Annuli with a varying radius}
Suppose that $\lambda\ge0$ is $2$-Lipschitz and $0<c<C_1\le1/8$.
Writing $r=|x-y|$, we claim that the operator associated with
any measurable kernel bounded in absolute value by
\begin{equation}\label{eq:variable}
 r^{-n}\one_{\{0<c\lambda(x)\le r\le C_1\lambda(x)\}}
\end{equation}
has norm at most $C_{n,c}\A$ from $L^2(\sigma)$ to $L^2(w)$.

In fact, on the set in \eqref{eq:variable} we have
$|\lambda(y)-\lambda(x)|\le2r\le\lambda(x)/4$. Hence, for
$2^j\le\lambda(x)<2^{j+1}$, the integral is taken over
$2^{j-1}\le\lambda(y)<2^{j+2}$ and $c2^j\le r\le C_1 2^{j+1}$.
The number of dyadic annuli needed to cover this range of $r$
depends only on $c$. Denoting the operator by $V$, we deduce
from \eqref{eq:ann} that
$$
 \|Vf\|_{2,w}^2
 \le C_{n,c} \A^2\sum_j\int_{\{2^{j-1}\le\lambda<2^{j+2}\}}
                         |f|^2\,d\sigma
 \le 3C_{n,c}\A^2\|f\|_{2,\sigma}^2 .
$$
Here we used the fact that for each $y$ there are at most three
integers $j$ satisfying $2^{j-1}\le\lambda(y)<2^{j+2}$. The same
estimate holds if we further restrict the integral to any measurable
set of pairs $(x,y)$.

\section{The norm estimate from polynomial testing}\label{ordered}

Our aim in this section is to
deduce the $L^2$ boundedness of a scalar integral operator from
the two one-tailed conditions and testing on polynomials.
We shall apply this result to each component of the Riesz transform
and also to the operators in Section~\ref{model}. For the latter
operators, when the cube is close to the graph, we need to test
only on polynomials in the horizontal variables.

We first specify the polynomials used in the testing conditions.
We fix orthonormal axes for the cubes in the definition of $\A$
and use the same axes for the testing cubes. Let $u=(u_1,\dots,u_d)$,
$1\le d\le n$, be $d$ coordinates in another orthonormal system,
which may coincide with the first one. We denote by $\cP_n(u)$
and $\cP_n(x)$ the spaces of real polynomials of total degree at
most $n$ in $u$ and in all $n$ variables, respectively.
For a fixed nonnegative $2$-Lipschitz function $t$ on $\R^n$,
we say that a cube $Q$ is near if $\inf_Q t\le\ell(Q)$ and far
otherwise. We set
$$
 \cP(Q)=
 \begin{cases}
   \cP_n(u),& Q\text{ near},\\
   \cP_n(x),& Q\text{ far}.
 \end{cases}
$$
Observe that every subcube of a far cube is far. It follows that
$\cP(S)\subseteq\cP(Q)$ whenever $Q\subseteq S$. If $d=n$ and
$t\equiv0$, then $\cP(Q)=\cP_n(x)$ for every cube $Q$.
For $n=1$ both spaces are $\operatorname{span}\{1,x\}$.

\begin{theorem}\label{abstract}
Let $\sigma,w$ be positive Radon measures on $\R^n$ and let
$Tf(x)=\int_{\R^n} k(x,y)f(y)\,d\sigma(y)$, where $k$ is real,
measurable and zero unless $a\le |x-y|\le b$ for some
$0<a<b<\infty$. Suppose that
$$
 |k(x,y)|\le C_0|x-y|^{-n},\qquad
 |k(x,y)-k(x',y)|\le C_0|x-x'|\,|x-y|^{-n-1}
$$
for $x\ne y$ and $|x-x'|\le |x-y|/2$. Assume the corresponding
difference estimate in $y$.
Suppose also that for every cube $J$ of side $s$, every $x_0\in J$
and every $y$ with $R=\dist(y,J)\ge C_0s$, there is a polynomial
$q\in\cP(J)$ such that
\begin{equation}\label{eq:third}
 q(x_0)=k(x_0,y),\qquad
 \sup_{x\in J}|k(x,y)-q(x)|\le C_0s^{n+1}R^{-2n-1}.
\end{equation}
Assume the same approximation property for $k(y,x)$ as a function
of $x$. Write $T^*g(y)=\int_{\R^n} k(x,y)g(x)\,dw(x)$ and put
$$
 \cB_T=\sup_{Q,\,p\in\cP(Q)}
   \frac{\|T(p\one_Q)\|_{2,w}}{\|p\one_Q\|_{2,\sigma}},\qquad
 \cB_{T^*}=\sup_{Q,\,p\in\cP(Q)}
   \frac{\|T^*(p\one_Q)\|_{2,\sigma}}{\|p\one_Q\|_{2,w}} ,
$$
omitting zero denominators. If $\A+\cB_T+\cB_{T^*}<\infty$, then
$$
 \|T\|_{L^2(\sigma)\to L^2(w)}
 \le C(n,C_0)(\A+\cB_T+\cB_{T^*}).
$$
The constant is independent of $a,b,t$ and the choice of axes.
\end{theorem}

In this section we write
$$
 \cB=\A+\cB_T+\cB_{T^*},\qquad
 \mathfrak t=\sup_Q
 \frac{\|\one_Q T\one_Q\|_{2,w}}{\sqrt{\sigma(Q)}}\le \cB_T.
$$

Recall that by \eqref{eq:off} and \eqref{eq:ann} we have
$$
 \cM(Q)\le C\A^2\ell(Q)^{2n},\qquad
 \|A_s f\|_{2,w}\le C\A\|f\|_{2,\sigma}\quad(s>0).
$$
Hence, for fixed $a,b$, the size estimate for $k$ and a summation
over finitely many annuli give the boundedness of $T$. It remains
to obtain a bound independent of $b/a$.

In the proof we shall also use half-open cubes. For such a cube
$Q$ with $(\sigma+w)(\partial Q)=0$ we have
$$
 \one_Q=\one_{\overline Q}\quad(\sigma+w)\text{-a.e.},\qquad
 \inf_Q t=\inf_{\overline Q}t,\qquad \cP(Q)=\cP(\overline Q).
$$
Here the second equality follows from the continuity of $t$.
Hence the testing conditions on $\overline Q$ give those on $Q$
with the same constants. In the proof of Theorem~\ref{abstract},
$C$ may depend on $n$ and $C_0$. We may assume that
$C_0\ge10\sqrt n$ by increasing $C_0$.

Let us first verify the kernel estimates in Theorem~\ref{abstract}
for the $i$th component $k(x,y)=\mathcal K_{\tau,i}(x,y)$ of the
truncated Riesz kernel. In this case we take $d=n$ and $t\equiv0$.
For $v\ne0$ and $1\le j\le n+1$, the chain rule gives
$$
 \left|D^j\!\left[\chi(|v|/a)\right]\right|
 \le C_{n,\chi,j}|v|^{-j}\one_{\{a\le |v|\le2a\}},\qquad
 \left|D^j\!\left[\chi(b/|v|)\right]\right|
 \le C_{n,\chi,j}|v|^{-j}\one_{\{b/2\le |v|\le b\}}.
$$
In fact, we have $a^{-1}\le2|v|^{-1}$ on the first annulus
and $b\le2|v|$ on the second. From these estimates and the
homogeneity of $K$ of degree $-n$, it follows that
$$
 |D^j K_\tau(v)|\le C_{n,\chi,j}|v|^{-n-j},\qquad 0\le j\le n+1.
$$
Using \eqref{eq:W} to estimate the derivatives of $W$, we obtain
$|D^j\mathcal K_\tau(x,y)|\le C_{n,\chi,C_W,j}|x-y|^{-n-j}$
for the same orders. The size estimate follows by taking $j=0$.
For the difference estimate we take $j=1$ and note that
$|z-y|\ge |x-y|/2$ on $[x,x']$ when $|x-x'|\le |x-y|/2$.
The estimate in the other variable follows by antisymmetry.

To verify \eqref{eq:third}, let $J$ have side $s$ and suppose
$R=\dist(y,J)\ge C_0s$. For any fixed $x_0\in J$, let
$$
 q(x)=\sum_{|\alpha|\le n}
       \frac{\partial_x^\alpha k(x_0,y)}{\alpha!}(x-x_0)^\alpha .
$$
Then $q\in\cP_n(x)$ and $q(x_0)=k(x_0,y)$. For $x\in J$ and
$z\in[x_0,x]$, we have $|z-y|\ge R$ and $|x-x_0|\le\sqrt n\,s$.
Thus by Taylor's formula and the estimate for $j=n+1$,
$$
 |k(x,y)-q(x)|
 \le C_n |x-x_0|^{n+1}\sup_{z\in[x_0,x]}|D_x^{n+1}k(z,y)|
 \le C_{n,\chi,C_W}\frac{s^{n+1}}{R^{2n+1}} .
$$
Since $k(y,x)=-k(x,y)$, the polynomial $-q$ gives the same
estimate for $k(y,x)$.

We point out why we shall take $\gamma=1/(2n+1)$ below.
For $R\ge s^\gamma L^{1-\gamma}$, the remainder in \eqref{eq:third}
has the power $L^{-2n}$ required in the one-tailed conditions. Indeed,
$$
 \frac{s^{n+1}}{R^{2n+1}}
 \le\frac{s^{n+1}}{s^{(2n+1)\gamma}L^{(2n+1)(1-\gamma)}}
 =\frac{s^n}{L^{2n}} .
$$

\subsection{The two sums over larger cubes}
Let $\cD^\sigma$ and $\cD^w$ be two dyadic grids of half-open cubes
parallel to the testing axes of Theorem~\ref{abstract}. We allow
the grids to be translated independently, with the same side lengths
$p_j=2^{-j}p_0$ in both grids. We assume that the boundaries of
all these cubes are null for both measures. We consider the levels
$0\le j\le m$ and subdivide further when needed.

For $f\in L^2(\sigma)$ let $E_j f$ and $\Pi_j f$ be the orthogonal
projections onto constants and polynomials, respectively, on each
$Q\in\cD^\sigma$ of side $p_j$. More precisely, on $Q$ we have
$$
 E_j f=\av{f}_Q^\sigma,\qquad
 \Pi_j f=p_Q,\qquad
 \int_Q(f-p_Q)p\,d\sigma=0\quad(p\in\cP(Q)),
$$
where $p_Q\in\cP(Q)$. The restrictions of the polynomials to $Q$
form a finite dimensional subspace of $L^2(\sigma|_Q)$. Note that
if $p'_Q$ also satisfies the last identity, then by subtraction
and the choice $p=p_Q-p'_Q$ we have
$\int_Q|p_Q-p'_Q|^2\,d\sigma=0$. Thus $\Pi_j f$ is well defined
in $L^2(\sigma)$ even if the moment matrix is singular.
Since $\cP(S)\subseteq\cP(Q)$ for $Q\subseteq S$ and constants
belong to $\cP(Q)$, we have
$$
 \Pi_i\Pi_j=\Pi_j\Pi_i=\Pi_i\quad(i\le j),\qquad
 E_j\Pi_j=\Pi_j E_j=E_j .
$$

Fix an integer $h\ge10$ with $2^{h/2}\ge4C_0$. Let
$a_j=2^{-h}p_j$ and $U=2^{-h/2}$. For a given cube $J\in\cD^w$
of side $a_j$, we consider the sum of the differences of the
projections of $f$ over all $I\in\cD^\sigma$ satisfying
$2^{h+1}\ell(J)\le\ell(I)\le p_0$. Since $2^{h+1}\ell(J)=2p_j$,
the sum is over $0\le i<j$. Hence in $L^2(\sigma)$ we have
$$
 \sum_{i=0}^{j-1}\sum_{\ell(I)=p_i}
       \one_I(\Pi_{i+1}-\Pi_i)f
 =\sum_{i=0}^{j-1}(\Pi_{i+1}-\Pi_i)f
 =\Pi_j f-\Pi_0 f .
$$
Since the cubes at each level form a partition of $\R^n$ and the
differences at distinct levels are orthogonal, we also have
$$
 \sum_{i=0}^{j-1}\sum_{\ell(I)=p_i}
 \|\one_I(\Pi_{i+1}-\Pi_i)f\|_{2,\sigma}^2
 =\|\Pi_j f\|_{2,\sigma}^2-\|\Pi_0 f\|_{2,\sigma}^2
 \le\|f\|_{2,\sigma}^2 .
$$
For $j=0$ both sums are empty. In Section~\ref{sec:polynorm} the function
$f^o$ satisfies $\Pi_0 f^o=0$, so the first sum reduces to
$\Pi_j f^o$.

For each $j$ we choose a collection of cubes $J\in\cD^w$ of
side $a_j$ satisfying
\begin{equation}\label{eq:good}
 \dist(J,\partial\cD^\sigma_{p_k})\ge U p_j^\gamma p_k^{1-\gamma}
 \qquad(0\le k\le j).
\end{equation}
Here $\partial\cD^\sigma_{p_k}$ is the union of the boundaries of
the source cubes of side $p_k$. For each selected $J$ let $B_J$ be
an orthogonal projection in $L^2(w)$ with range supported on $J$.
Assume that the ranges are mutually orthogonal over all selected
cubes at all levels and that
$$
 B_J(p\one_J)=0\qquad(p\in\cP(J)).
$$
In Section~\ref{sec:polynorm} we take $B_J$ to be the difference of
successive polynomial projections on $J$.

Taking $k=j$ in \eqref{eq:good}, we see that
$\dist(J,\partial\cD^\sigma_{p_j})\ge Up_j>0$. In particular,
there is a unique cube $Q\in\cD^\sigma$ of side $p_j$ containing
$J$. In what follows, the sums over $J$ are taken over the selected
cubes only. We write
$$
 B[Q]=\sum_{\substack{J\subseteq Q\\\ell(J)=a_j}}B_J,\qquad
 B_j=\sum_{\ell(J)=a_j}B_J=\sum_{\ell(Q)=p_j}B[Q].
$$
The series defining $B_j$ converges strongly by orthogonality.
Each $B[Q]$ is an orthogonal projection with range supported on $Q$.
For $v\in L^2(w)$ we have
$$
 B[Q]v=B[Q](\one_Qv),\qquad
 \sum_Q\|B[Q]v\|_{2,w}^2\le\|v\|_{2,w}^2 .
$$
In particular,
$$
 \bigg\|\sum_{j=0}^m B_j T\Pi_j f\bigg\|_{2,w}^2
 =\sum_{j=0}^m\sum_{\ell(Q)=p_j}\|B[Q]T\Pi_j f\|_{2,w}^2 .
$$
To estimate the sum on the right, we write
$\Pi_j f=E_j f+(\Pi_j f-E_j f)$. We first estimate
the part corresponding to $E_j f$ by using $\A$ and the local
testing condition on indicators. In Section~\ref{matsec} we
estimate the part corresponding to $\Pi_j f-E_j f$ by testing
on polynomials. More precisely, we shall prove the following.

\begin{proposition}\label{orderprop}
For every $f\in L^2(\sigma)$,
\begin{align}
 \bigg\|\sum_{j=0}^m B_j T E_j f\bigg\|_{2,w}
   &\le C(\A+\mathfrak t)\|f\|_{2,\sigma},\label{eq:scalar}\\
 \bigg\|\sum_{j=0}^m B_j T\Pi_j f\bigg\|_{2,w}
   &\le C_h \cB \|f\|_{2,\sigma}.\label{eq:matrix}
\end{align}
Both bounds are uniform in $m$ and in the choice of the projections
$B_J$. The constant in \eqref{eq:scalar} is independent of $h$.
\end{proposition}

\subsection{The estimate for ordinary averages}\label{sec:averages}
We first prove \eqref{eq:scalar}. Let $d_0=E_0 f$ and
$d_k=(E_k-E_{k-1})f$ for $k\ge1$. For $k\le j$ and a selected
cube $J$ of side $a_j$, denote by $P_k(J)$ the cube of side
$p_k$ in $\cD^\sigma$ containing $J$. Since $d_k$ is constant
on $P_k(J)$, we split the integral over $P_k(J)$ and its
complement. From $E_j f=\sum_{k=0}^j d_k$ we obtain
$$
 B_j T E_j f
 =\sum_{k=0}^j\sum_{\ell(J)=a_j} B_J T(\one_{P_k(J)} d_k)
   +\sum_{k=0}^j V_{j,k},\qquad
 V_{j,k}=\sum_{\ell(J)=a_j} B_J T(\one_{P_k(J)^c}d_k).
$$
We first justify the two sums over $J$ for fixed $j,k$. By the
orthogonality of the $B_J$ and the disjointness of the cubes at
level $k$,
$$
 \sum_{\ell(J)=a_j}\|B_J T(\one_{P_k(J)}d_k)\|_{2,w}^2
 \le\sum_{\ell(P)=p_k}\|T(\one_Pd_k)\|_{2,w}^2
 \le\|T\|^2\|d_k\|_{2,\sigma}^2.
$$
Thus the first series converges in $L^2(w)$, and so does the second
one, which is the difference of $B_jTd_k$ and the first series.
For this we only used the finiteness of $\|T\|$ for fixed $a,b$.

We now estimate the sum of the $V_{j,k}$ uniformly in $a,b$.
Let $R_{jk}=U p_j^\gamma p_k^{1-\gamma}$. For $x\in J$ and
$y\notin P_k(J)$, it follows from \eqref{eq:good} that
$$
 |x-y|\ge R_{jk}\ge U p_j=2^{h/2}a_j\ge2\operatorname{diam}J.
$$
Since the constants belong to $\cP(J)$, we may subtract
$T(\one_{P_k(J)^c}d_k)(c_J)$ on $J$ before applying $B_J$.
Using the difference estimate in the first variable, we have
for $x\in J$,
\begin{align*}
 &\left|\int_{P_k(J)^c}(k(x,y)-k(c_J,y))d_k(y)\,d\sigma(y)\right|\\
 &\qquad\le C a_j\int_{|x-y|\ge R_{jk}}
                   |x-y|^{-n-1}|d_k(y)|\,d\sigma(y)
 \le C\sum_{i\ge0}\frac{a_j}{2^iR_{jk}}A_{2^iR_{jk}}|d_k|(x).
\end{align*}
Observe that the last sum is independent of $J$. Moreover, the
cubes $J$ of side $a_j$ are disjoint and $B_J$ is a contraction
on $L^2(w|_J)$. Hence, by \eqref{eq:ann} and the definition of
$R_{jk}$, we obtain
$$
 \|V_{j,k}\|_{2,w}\le
 C\sum_{i\ge0}\frac{a_j}{2^iR_{jk}}\|A_{2^iR_{jk}}|d_k|\|_{2,w}
 \le C\A U\,2^{-(1-\gamma)(j-k)}\|d_k\|_{2,\sigma}.
$$
To sum in $j,k$, we fix $l=j-k$. Then the vectors $V_{k+l,k}$
are orthogonal as $k$ varies. This, together with the identity
$\sum_{k=0}^m\|d_k\|_{2,\sigma}^2=\|E_m f\|_{2,\sigma}^2$, gives
\begin{align*}
 \left\|\sum_{0\le k\le j\le m}V_{j,k}\right\|_{2,w}
 &\le\sum_{l=0}^m
       \left(\sum_{k=0}^{m-l}\|V_{k+l,k}\|_{2,w}^2\right)^{1/2}
 \le C\A U\sum_{l\ge0}2^{-(1-\gamma)l}\|f\|_{2,\sigma}
 \le C\A\|f\|_{2,\sigma}.
\end{align*}

\step{The sum inside the containing cubes}
We turn to the integrals over $P_k(J)$. Fix $O\in\cD^\sigma$
of side $p_0$. In the following sums $P,Q,S$ are dyadic subcubes
of $O$ of side at least $p_m$. We write $f_P=\av{f}_P^\sigma$
and take $f_P=0$ if $\sigma(P)=0$. For $Q\subsetneq P$, let
$P[Q]$ denote the child of $P$ containing $Q$. To collect the
terms corresponding to a given $Q$, we define the vectors $a_{P,Q}$ and $b_{S,Q}$ in
the range of $B[Q]$ by
\begin{align*}
 a_{P,Q}&=B[Q]T\one_{P\setminus P[Q]}\quad(P\supsetneq Q),&
 a_{Q,Q}&=B[Q]T\one_Q,\\
 b_{S,Q}&=\sum_{Q\subseteq P\subseteq S}a_{P,Q}=B[Q]T\one_S .
\end{align*}
The last equality follows by writing $S$ as the disjoint
union of $Q$ and the sets $P\setminus P[Q]$ with
$Q\subsetneq P\subseteq S$.

For each $J$ occurring in $B[Q]$, the cubes $P_k(J)$ are exactly
the successive ancestors of $Q$ in $O$, including $Q$. For $k>0$
and $P=P_k(J)$ we have $d_k=f_P-f_{\widehat P}$ on $P$,
$\sigma$-almost everywhere, where $\widehat P$ denotes the
dyadic parent of $P$. Thus the sum of the terms corresponding
to $Q$ is
\begin{equation}\label{eq:row}
 Lf(Q)=b_{O,Q} f_O+
 \sum_{Q\subseteq P\subsetneq O} b_{P,Q}(f_P-f_{\widehat P})
 =\sum_{Q\subseteq P\subseteq O}a_{P,Q}f_P .
\end{equation}
To see the last equality, note that the coefficient of $a_{P,Q}$
in the middle expression is
$f_O+\sum_{P\subseteq S\subsetneq O}(f_S-f_{\widehat S})=f_P$.
For $P=O$ the sum is empty, whereas for $P=Q$ every difference
occurs. By the orthogonality of the ranges of $B[Q]$, we have
$$
 \left\|\sum_{j=0}^m\sum_{k=0}^j\sum_{\ell(J)=a_j}
 B_J T(\one_{P_k(J)}d_k)\right\|_{2,w}^2
 =\sum_{\ell(O)=p_0}\ \sum_{Q\subseteq O}\|Lf(Q)\|_{2,w}^2.
$$
It suffices to prove, uniformly in $O$ and $m$, that
$$
 \sum_{Q\subseteq O}\|Lf(Q)\|_{2,w}^2
 \le C(\A+\mathfrak t)^2\|\one_O f\|_{2,\sigma}^2.
$$
For $Q\subseteq S$, we have $b_{S,Q}=B[Q](\one_S T\one_S)$.
Hence by orthogonality and the local testing condition on $S$,
\begin{equation}\label{eq:rowtest}
 \sum_{Q\subseteq S}\|b_{S,Q}\|_{2,w}^2\le \mathfrak t^2\sigma(S).
\end{equation}
In \eqref{eq:rowtest} we sum the $a_{P,Q}$ over $P$ before
taking the norm. We use the cancellation in this sum for the
regular cubes below.

\step{Estimates at a fixed difference of generations}
To bound $Lf(Q)$ in \eqref{eq:row}, we estimate each $a_{P,Q}$
with $P\supsetneq Q$ and the sum of these terms over $P\supsetneq S$
for $Q\subseteq S\subseteq O$. Recall the definition of $w^\circ$
following Lemma~\ref{lem:tails}.
For a fixed cube $O$ with $\sigma(O)>0$ let
$$
 D(Q)=\sum_{Q\subseteq A_1\subseteq O}\frac{\sigma(A_1)}{\ell(A_1)^{2n}},
 \qquad m_Q=\ell(Q)^{2n}D(Q),\qquad \rho_Q=\frac{\sigma(Q)}{m_Q}.
$$
The sum is over dyadic ancestors, so $m_Q>0$ even if
$\sigma(Q)=0$. If $\sigma(O)=0$, all terms of \eqref{eq:row}
with $Q\subseteq O$ vanish.

We first prove two estimates for $w^\circ$. Let $z\in Q$ be
a point at which $w$ has a largest atom in $Q$. Such a point
exists if $Q$ contains an atom, since only finitely many atoms
have mass greater than half the supremum. Otherwise we take
any $z\in Q$. For disjoint subcubes $Q_i$ of $Q$, we have
$$
 \sum_i w^\circ(Q_i)
 \le\sum_i w(Q_i\setminus\{z\})\le w(Q\setminus\{z\})=w^\circ(Q).
$$
We also have
\begin{equation}\label{eq:mass}
 D(Q)w^\circ(Q)\le C \A^2 .
\end{equation}
To see this, for $y\in O$ let $A(y)$ denote the smallest
dyadic ancestor of $Q$ containing $y$, allowing $Q$ itself.
Since $\ell(Q)+|y-c_Q|\le(1+\sqrt n)\ell(A(y))$, summing the
geometric series in the following integral gives
\begin{align*}
 D(Q)
 &=\int_O\sum_{A(y)\subseteq A_1\subseteq O}
             \ell(A_1)^{-2n}\,d\sigma(y)
 \le C\frac{\sigma(Q)}{\ell(Q)^{2n}}
     +C\int_{O\setminus Q}\frac{d\sigma(y)}{(\ell(Q)+|y-c_Q|)^{2n}} .
\end{align*}
Multiplying both sides by $w^\circ(Q)$, we use
$\sigma(Q)w^\circ(Q)\le \cM(Q)$ and \eqref{eq:off} for the first
term. For the second term, we use $w^\circ(Q)\le w(Q)$ and the
one-tailed condition on $Q$. This proves \eqref{eq:mass}.

We next claim that for $P\supsetneq Q$,
\begin{equation}\label{eq:critical}
 \|a_{P,Q}\|_{2,w}
 \le C \frac{\sigma(P)}{\ell(P)^{2n}}\ell(Q)^n\sqrt{w^\circ(Q)} .
\end{equation}
Let $\ell(Q)=p_j$ and $\ell(P)=p_i$. The child $P[Q]$ has side
$p_{i+1}$ with $i+1\le j$. For each selected $J$ in $B[Q]$ and
$y\in P\setminus P[Q]$, \eqref{eq:good} at level $i+1$ gives
$$
 R=\dist(y,\overline J)
 \ge U p_j^\gamma p_{i+1}^{1-\gamma}\ge U p_j\ge C_0 a_j .
$$
Choose $x_0$ at a largest $w$-atom in $J$, or take any $x_0\in J$
if $J$ has no atoms. Let $q$ be the polynomial in \eqref{eq:third}
for $\overline J$ and this choice of $x_0$. Since $B_J(q\one_J)=0$
and $k(x_0,y)-q(x_0)=0$, we obtain
\begin{align*}
 \|B_J k(\cdot,y)\|_{2,w}^2
 &\le \int_{J\setminus\{x_0\}} |k(x,y)-q(x)|^2\,dw(x)
 \le C_0^2 a_j^{2n+2} R^{-4n-2}w^\circ(J).
\end{align*}
Recalling the definitions of $\gamma$ and $U$, we have
$$
 \frac{a_j^{n+1}}{(U p_j^\gamma p_{i+1}^{1-\gamma})^{2n+1}}
 =\frac{2^{-(n+1)h}p_j^{n+1}}{2^{-(2n+1)h/2}p_j(p_i/2)^{2n}}
 =2^{2n}2^{-h/2}\frac{p_j^n}{p_i^{2n}} .
$$
For any $v\in L^2(w)$ we may apply Fubini's theorem with $B_Jv$,
since $k$ is bounded on $J\times(P\setminus P[Q])$ and both
restricted measures are finite. Thus
$$
 \av{B_J T\one_{P\setminus P[Q]},v}_w
 =\int_{P\setminus P[Q]}\av{B_J k(\cdot,y),v}_w\,d\sigma(y).
$$
Note that by the difference estimate in the second variable,
$y\mapsto B_Jk(\cdot,y)$ is continuous in $L^2(w)$ on
$P\setminus P[Q]$. Thus we need only estimate the norm of
$B_Jk(\cdot,y)$ for each $y$, without making a measurable choice
of $q$. Taking the supremum over $\|v\|_{2,w}\le1$ for each $J$
and using orthogonality, we deduce that
\begin{align*}
 \|a_{P,Q}\|_{2,w}^2
 &\le\sum_{\substack{J\subseteq Q\\\ell(J)=a_j}}
 \left(\int_{P\setminus P[Q]}\|B_J k(\cdot,y)\|_{2,w}\,d\sigma(y)\right)^2\\
 &\le C2^{-h}\frac{\sigma(P)^2p_j^{2n}}{p_i^{4n}}
 \sum_{\substack{J\subseteq Q\\\ell(J)=a_j}}w^\circ(J)
 \le C2^{-h}\frac{\sigma(P)^2p_j^{2n}}{p_i^{4n}}w^\circ(Q).
\end{align*}
This proves \eqref{eq:critical}. For $P=Q$ the separation used
above fails. In this case we shall use \eqref{eq:rowtest} to
estimate $a_{P,P}$.

Until the end of the proof of \eqref{eq:scalar} we write $\|\cdot\|_2$ for
$\|\cdot\|_{2,w}$. For nested dyadic cubes $Q\subseteq P$ put
$d(P,Q)=\log_2(\ell(P)/\ell(Q))$.
For $Q\subseteq S$, denote the sum over the strict ancestors of
$S$ by $e_{S,Q}=\sum_{O\supseteq P\supsetneq S}a_{P,Q}$.
In particular, $e_{O,Q}=0$ and $b_{O,Q}=b_{S,Q}+e_{S,Q}$.
From \eqref{eq:mass} and \eqref{eq:critical}, it follows that
\begin{align}
 \sum_{d(P,Q)=k}\|a_{P,Q}\|_2^2
 &\le C\A^2 2^{-2nk}\rho_P\sigma(P) \quad(k\ge1),\label{eq:out}\\
 \sum_{d(S,Q)=k}\|e_{S,Q}\|_2^2
 &\le C\A^2 2^{-2nk}m_S\quad(k\ge0).\label{eq:in}
\end{align}
In the first sum we fix $P$, and in the second we fix $S$.
In fact, by \eqref{eq:critical} and the superadditivity of $w^\circ$,
we have
$$
 \sum_{d(P,Q)=k}\|a_{P,Q}\|_2^2
 \le C2^{-2nk}\frac{\sigma(P)^2}{\ell(P)^{2n}}w^\circ(P)
 \le C\A^2 2^{-2nk}\frac{\sigma(P)^2}{m_P}.
$$
For \eqref{eq:in}, summing \eqref{eq:critical} over $P\supsetneq S$
first, we get $\|e_{S,Q}\|_2\le CD(S)\ell(Q)^n\sqrt{w^\circ(Q)}$.
Using the superadditivity of $w^\circ$ again and \eqref{eq:mass}
for $S$, we obtain
$$
 \sum_{d(S,Q)=k}\|e_{S,Q}\|_2^2
 \le C2^{-2nk}D(S)^2\ell(S)^{2n} w^\circ(S)
 \le C\A^2 2^{-2nk}m_S.
$$
Thus in \eqref{eq:out} and \eqref{eq:in} we have the factors
$\sigma(P)^2/m_P$ and $m_S$, respectively. We shall use
\eqref{eq:in} when $m_S$ is comparable to $\sigma(S)$ and
\eqref{eq:out} when $\sigma(P)$ is small compared with $m_P$.

\subsection{Summation over the source tree}\label{sec:tree}
We say that a cube $R\in\cD^\sigma$ is regular if
$\rho_R\ge 2^{-2n}$. In this case $m_R\le 2^{2n}\sigma(R)$, and
hence \eqref{eq:in} gives an estimate for the sum over the strict
ancestors of $R$ in terms of $\sigma(R)$. For the cubes between
two consecutive regular cubes we shall use the factor
$\rho_P\sigma(P)$ in \eqref{eq:out}.

Since $m_O=\sigma(O)$, the cube $O$ is regular. For any cube $P$
in the finite tree of levels $0,\dots,m$, let $R(P)$ denote the
smallest regular cube containing $P$. In particular, $R(P)=P$ if
$P$ is regular. For a regular cube $S\ne O$ let $S^-$ denote its
smallest strict regular ancestor. We associate to each regular $R$
the family $\mathcal C_R=\{P\ne R:R(P)=R\}$.

\proofstep{Step 1. Two Carleson estimates between regular cubes.}
For each fixed regular cube $R$, we first show that for every
dyadic cube $S\subseteq O$,
\begin{align}
 \sum_{P\in\mathcal C_R,\,P\subseteq S}\rho_P\sigma(P)&\le3\sigma(S),
       \label{eq:bad}\\
 \sum_{P\in\mathcal C_R,\,P\subseteq S}\|a_{P,P}\|_2^2
       &\le C(\A+\mathfrak t)^2\sigma(S).\label{eq:diag}
\end{align}
To prove \eqref{eq:bad}, write $\nu(P)=\rho_P\sigma(P)=\sigma(P)^2/m_P$.
For the following summation we extend the definitions of
$D,m,\rho,\nu$ to the children of the cubes of side $p_m$.
For each $C\in\ch(P)$, it follows from the definition of $m_P$ that
$$
 m_C=\sigma(C)+2^{-2n}m_P,\qquad
 \sum_{C\in\ch(P)}m_C=\sigma(P)+2^{-n}m_P.
$$
Consequently, for $P\in\mathcal C_R$, Cauchy--Schwarz gives
\begin{align*}
 \sum_{C\in\ch(P)}\nu(C)
 &=\sum_{C\in\ch(P)}\frac{\sigma(C)^2}{m_C}
 \ge\frac{\big(\sum_{C\in\ch(P)}\sigma(C)\big)^2}{\sum_{C\in\ch(P)}m_C}
 =\frac{\sigma(P)^2}{\sigma(P)+2^{-n}m_P}
 =\frac{\nu(P)}{\rho_P+2^{-n}}
 \ge\frac{4}{3}\nu(P).
\end{align*}
In the last inequality we used
$\rho_P+2^{-n}<2^{-2n}+2^{-n}\le 1/4+1/2=3/4$ for $n\ge1$.
This includes $\sigma(P)=0$, as $m_P>0$.

Suppose first that $S\in\mathcal C_R$. Starting with $S$,
we stop on each branch at the first regular cube or at level
$m+1$, whichever comes first. Denote the family of cubes at
which we stop by $\operatorname{Stop}(S)$. The cubes strictly above
these cubes in the tree rooted at $S$ are precisely those
$P\in\mathcal C_R$ with $P\subseteq S$. Except for $S$, each
such $P$ occurs once as a child and once as a parent. Hence
\begin{align*}
 \frac{1}{3}\sum_{\substack{P\in\mathcal C_R\\P\subseteq S}}\nu(P)
 &\le\sum_{\substack{P\in\mathcal C_R\\P\subseteq S}}
     \left(\sum_{C\in\ch(P)}\nu(C)-\nu(P)\right)
 =\sum_{C\in\operatorname{Stop}(S)}\nu(C)-\nu(S)
 \le\sum_{C\in\operatorname{Stop}(S)}\sigma(C)=\sigma(S).
\end{align*}
For an arbitrary $S$, we apply the above estimate to the maximal
cubes of $\mathcal C_R$ contained in $S$ and use their disjointness.
This proves \eqref{eq:bad}.

To prove \eqref{eq:diag}, let $S\in\mathcal C_R$. For
$P\in\mathcal C_R$ with $P\subseteq S$ we have
$$
 a_{P,P}=b_{S,P}-\sum_{S\supseteq A_1\supsetneq P}a_{A_1,P}.
$$
The first term is estimated by \eqref{eq:rowtest}. For the
second term, observe that each $A_1$ in the sum belongs to
$\mathcal C_R$. Thus for any fixed $k\ge1$ we have
$$
 \sum_{\substack{A_1\in\mathcal C_R\\ A_1\subseteq S}}
 \ \sum_{\substack{P\in\mathcal C_R,\,P\subseteq A_1\\d(A_1,P)=k}}
 \|a_{A_1,P}\|_{2,w}^2
 \le C\A^2 2^{-2nk}
       \sum_{\substack{A_1\in\mathcal C_R\\ A_1\subseteq S}}\rho_{A_1}\sigma(A_1)
 \le C\A^2 2^{-2nk}\sigma(S)
$$
by \eqref{eq:out} and \eqref{eq:bad}. For each $P$ there is at most
one such ancestor $A_1$ with $d(A_1,P)=k$. Hence, taking the
$\ell^2$ norm in $P$ before summing in $k$ and using
\eqref{eq:rowtest}, we obtain
$$
 \bigg(\sum_{\substack{P\in\mathcal C_R\\P\subseteq S}}\|a_{P,P}\|_2^2\bigg)^{1/2}
 \le\bigg(\mathfrak t+C\A\sum_{k\ge1}2^{-nk}\bigg)\sqrt{\sigma(S)} .
$$
For arbitrary $S$, summing over the maximal cubes of $\mathcal C_R$
in $S$ as above gives \eqref{eq:diag}.

\proofstep{Step 2. Summation by parts at the regular cubes.}
To use \eqref{eq:rowtest} we first collect the terms in
\eqref{eq:row} having the same $R(P)$. To this end, we write
$f_P=f_{R(P)}+(f_P-f_{R(P)})$ and sum by parts in the terms
containing $f_{R(P)}$. We obtain
\begin{align}
 Lf(Q)={}& b_{O,Q} f_{R(Q)}
  -\sum_{\substack{O\supsetneq S\supseteq Q\\ S\ {\rm regular}}}
      e_{S,Q}(f_S-f_{S^-}) +\sum_{\substack{O\supseteq P\supseteq Q\\ P\ {\rm nonregular}}}
      a_{P,Q}(f_P-f_{R(P)}).\label{eq:stop}
\end{align}
To verify \eqref{eq:stop}, fix $P$ between $Q$ and $O$. The
coefficient of $a_{P,Q}$ in the first two terms is
$$
 f_{R(Q)}-\sum_{\substack{Q\subseteq S\subsetneq P\\S\ {\rm regular}}}
 (f_S-f_{S^-})=f_{R(P)}.
$$
Indeed, by definition $a_{P,Q}$ occurs in $e_{S,Q}$ precisely when
$Q\subseteq S\subsetneq P$. If there is a regular cube in this
range, the differences telescope from $R(Q)$ up to $R(P)$.
Otherwise $R(Q)=R(P)$. For $P=Q$ the sum is empty. For $P=O$
the coefficient is $f_O$. For nonregular $P$ the last term of
\eqref{eq:stop} adds $f_P-f_{R(P)}$, giving the coefficient $f_P$.

\proofstep{Step 3. The first term in \eqref{eq:stop}.}
For each regular cube $R$ let
$\lambda_R=\sum_{Q:R(Q)=R}\|b_{O,Q}\|_2^2$.
If $S\subseteq O$ is regular, then $R(Q)\subseteq S$ if and only
if $Q\subseteq S$. By \eqref{eq:rowtest} and \eqref{eq:in}
with $S$ fixed,
\begin{align*}
 \sum_{\substack{R\subseteq S\\ R\ {\rm regular}}}\lambda_R
 &=\sum_{Q\subseteq S}\|b_{S,Q}+e_{S,Q}\|_2^2
 \le 2\mathfrak t^2\sigma(S)+C\A^2m_S\sum_{k\ge0}2^{-2nk}
 \le C(\A+\mathfrak t)^2\sigma(S),
\end{align*}
since $m_S\le 2^{2n}\sigma(S)$. If $S$ is nonregular, each
regular $R\subseteq S$ lies in exactly one maximal regular
subcube of $S$. Summing the preceding estimate over these disjoint
subcubes gives the same bound for $S$. The scalar Carleson
embedding in Subsection~\ref{elementary} now gives
$$
 \sum_{Q\subseteq O}\|b_{O,Q} f_{R(Q)}\|_{2,w}^2
 =\sum_{R\ {\rm regular}}\lambda_R|f_R|^2
 \le C(\A+\mathfrak t)^2\|\one_O f\|_{2,\sigma}^2.
$$

\proofstep{Step 4. The two differences of averages.}
We now estimate the last two terms in \eqref{eq:stop}. For this
purpose we decompose $f-f_O$ on $O$ so that the same functions
give both differences of averages. For each regular cube $R$,
let $\mathcal S_R$ be the family of its maximal proper regular
subcubes and set
$$
 g_R=\sum_{S\in\mathcal S_R}(f_S-f_R)\one_S+
 (f-f_R)\one_{R\setminus\bigcup_{S\in\mathcal S_R}S}.
$$
By the definition of $f_S$ we have
$\int_R g_R\,d\sigma=\int_R(f-f_R)\,d\sigma=0$. If $R'$ is a
regular cube strictly contained in $R$, then $R'\subseteq S$
for some $S\in\mathcal S_R$. Consequently, $g_R$ is constant
on $R'$ and $\av{g_R,g_{R'}}_\sigma=0$. On the other hand, for
each $x\in O$, let $O=R_0\supsetneq\cdots\supsetneq R_l$
be all the regular cubes containing $x$. Then
$$
 \sum_R g_R(x)=\sum_{i=0}^{l-1}(f_{R_{i+1}}-f_{R_i})+f(x)-f_{R_l}
 =f(x)-f_O .
$$
It follows from this identity and orthogonality that
\begin{align*}
 \sum_{S\ne O\ {\rm regular}}\sigma(S)|f_S-f_{S^-}|^2
 &=\sum_R\sum_{S\in\mathcal S_R}\int_S|g_R|^2\,d\sigma
 \le\sum_R\|g_R\|_{2,\sigma}^2
 =\|\one_O(f-f_O)\|_{2,\sigma}^2\le\|\one_O f\|_{2,\sigma}^2 .
\end{align*}

For the second term in \eqref{eq:stop}, we first fix $k=d(S,Q)$.
Then for a given $Q$ there is at most one such $S$. By
\eqref{eq:in}, the regularity of $S$ and the preceding estimate,
we obtain
\begin{align*}
 &\sum_{S\ne O\ {\rm regular}}|f_S-f_{S^-}|^2
        \sum_{Q:\,d(S,Q)=k}\|e_{S,Q}\|_{2,w}^2\\
 &\qquad\le C\A^2 2^{-2nk}\sum_{S\ne O\ {\rm regular}} m_S|f_S-f_{S^-}|^2
 \le C\A^2 2^{-2nk}\|\one_O f\|_{2,\sigma}^2 .
\end{align*}
This estimate holds for all $k\ge0$, including $S=Q$ when $k=0$.

To estimate the last term of \eqref{eq:stop}, fix $R$ and
$P\in\mathcal C_R$. We claim that the difference of averages
on $P$ and $R$ is the average of $g_R$ on $P$ whenever $\sigma(P)>0$.
Indeed, since $R$ is the smallest regular cube containing $P$,
every $S\in\mathcal S_R$ meeting $P$ is strictly contained in $P$.
Thus
$$
 \int_P g_R\,d\sigma
 =\int_P(f-f_R)\,d\sigma+
    \sum_{\substack{S\in\mathcal S_R\\ S\subsetneq P}}
            \int_S(f_S-f)\,d\sigma
 =\int_P(f-f_R)\,d\sigma .
$$
Thus $f_P-f_R=\av{g_R}_P^\sigma$ if $\sigma(P)>0$. If
$\sigma(P)=0$, all $a_{P,Q}$ vanish. We apply the scalar
Carleson embedding to $g_R$ for fixed $R$, with $B=3$ by
\eqref{eq:bad}. We then sum in $R$ and use orthogonality to obtain
$$
 \sum_R\sum_{P\in\mathcal C_R}\nu(P)|f_P-f_R|^2
 \le12\sum_R\|g_R\|_{2,\sigma}^2
 \le12\|\one_O f\|_{2,\sigma}^2 .
$$
For each fixed $k=d(P,Q)\ge1$ and each $Q$ there is at most
one such $P$. Using \eqref{eq:out} we obtain
\begingroup\thickmuskip=2.5mu\medmuskip=2mu\thinmuskip=1.5mu
\begin{align*}
 \sum_R\sum_{P\in\mathcal C_R}|f_P-f_R|^2
          \sum_{Q:\,d(P,Q)=k}\|a_{P,Q}\|_{2,w}^2
 &\le C\A^2 2^{-2nk}\sum_R\sum_{P\in\mathcal C_R}
           \nu(P)|f_P-f_R|^2
 \le C\A^2 2^{-2nk}\|\one_O f\|_{2,\sigma}^2 .
\end{align*}\endgroup
When $k=0$, we apply the scalar Carleson embedding to $g_R$
with the coefficients in \eqref{eq:diag}. Hence
$$
 \sum_R\sum_{P\in\mathcal C_R}\|a_{P,P}\|_{2,w}^2|f_P-f_R|^2
 \le C(\A+\mathfrak t)^2\sum_R\|g_R\|_{2,\sigma}^2
 \le C(\A+\mathfrak t)^2\|\one_O f\|_{2,\sigma}^2 .
$$

It remains to sum in $k$. Let $V_k(Q)$ be the sum of the last
two terms of \eqref{eq:stop}, with their signs, restricted to
$d(S,Q)=k$ and $d(P,Q)=k$, respectively. In the Hilbert space
$\mathcal H=\bigoplus_{Q\subseteq O}\ran B[Q]$ the preceding
estimates give
\begin{align*}
 \|V_k\|_{\mathcal H}
 &\le C\big(\A2^{-nk}+\one_{\{k=0\}}\mathfrak t\big)
                          \|\one_O f\|_{2,\sigma},\\
 \sum_{k,l\ge0}|\langle V_k,V_l\rangle_{\mathcal H}|
 &\le \bigg(\sum_{k\ge0}\|V_k\|_{\mathcal H}\bigg)^2
 \le C(\A+\mathfrak t)^2\|\one_O f\|_{2,\sigma}^2 .
\end{align*}
Here $k$ counts ordinary dyadic generations. We have used
orthogonality in $Q$ and the triangle inequality in $k$.
This, together with the estimate in Step~3, gives
$$
 \bigg(\sum_{Q\subseteq O}\|Lf(Q)\|_{2,w}^2\bigg)^{1/2}
 \le C\bigg(\A+\mathfrak t+\A\sum_{k\ge1}2^{-nk}\bigg)
        \|\one_O f\|_{2,\sigma}.
$$
We sum the squares over the disjoint tops $O$ and add the estimate
for the exterior sum. This proves \eqref{eq:scalar}.

\begin{remark}
We give an example to show why $R$ must be fixed in
\eqref{eq:bad}. Let $O$ be a unit cube with $\sigma(O)=1$.
Fix $0<\varepsilon<2^{-4n}$. At each subdivision we choose one
child $C$ of each $P$ and assign it mass $\varepsilon\sigma(P)$.
We distribute the remaining mass equally among the other children.
At level $m$ we stop and take constant density on each cube.
For every chosen child $C$ we have
$$
 \rho_C\le 2^{2n}\varepsilon\,\frac{\sigma(P)}{m_P}<2^{-2n}.
$$
Let $\mathcal E_j$ denote the chosen children at level $j$ and set
$M_j=\sum_{P\subseteq O,\,\ell(P)=2^{-j}}m_P$.
Then $M_0=1$ and $M_j=1+2^{-n}M_{j-1}\le(1-2^{-n})^{-1}$.
Since $\sum_{C\in\mathcal E_j}\sigma(C)=\varepsilon$,
Cauchy--Schwarz yields
$$
 \sum_{\substack{P\subseteq O,\ \ell(P)\ge 2^{-m}\\P\ {\rm nonregular}}}\nu(P)
 \ge\sum_{j=1}^m
   \frac{\big(\sum_{C\in\mathcal E_j}\sigma(C)\big)^2}
        {\sum_{C\in\mathcal E_j}m_C}
 \ge (1-2^{-n})m\varepsilon^2 .
$$
Thus for fixed $\varepsilon$ the sum over all nonregular cubes
cannot be bounded by $C\sigma(O)$ uniformly in $m$. This is why
in Step~4 we apply \eqref{eq:bad} to $g_R$ for each $R$ before
using the orthogonality of the $g_R$.
\end{remark}

\subsection{Passage to polynomial projections}\label{matsec}
We now prove \eqref{eq:matrix} in Proposition~\ref{orderprop}.
Let $h_j=(\Pi_j-E_j)f$. For each $Q\in\cD^\sigma$ of side $p_j$
we write
$$
 B[Q]T\Pi_j f
 =B[Q]TE_j f+B[Q]T(\one_{Q^c}h_j)+B[Q]T(\one_Q h_j).
$$
By orthogonality, it suffices to sum the squared norms of these
three terms over $j$ and $Q$. The estimate for the first term
is \eqref{eq:scalar}. To estimate the second term, we use the
cancellation of $h_j$ on each cube of side $p_j$ and expand it
in martingale differences on cubes of side $2^{-k}p_j$, $k\ge0$.
For the third term, we first consider $f=p\one_S$ with
$p\in\cP(S)$ and sum over $Q\subseteq S$.

To pass from polynomials to arbitrary $f$, we need the following
form of the matrix Carleson embedding theorem of Culiuc and Treil
\cite{CT}. We include the proof since the moment matrices may
be singular and their ranks may vary with $Q$.

\begin{lemma}\label{matemb}
Let $\cP$ be either $\cP_n(u)$ or $\cP_n(x)$, and let $V$ be the
column of its $d_0\le\binom{2n}{n}$ basis monomials. On a finite
complete dyadic tree, let $C_Q:\R^{d_0}\to\mathcal H_Q$ be linear
maps into Hilbert spaces. Suppose that for every cube $S$ in the
tree and every $p=V^Tc\in\cP$,
$$
 \sum_{Q\subseteq S}\|C_Q c\|^2\le B^2\int_S |p|^2d\sigma.
$$
For $f\in L^2(\sigma)$ choose any coefficient vector $c_Q(f)$
such that $V^Tc_Q(f)$ is the orthogonal projection of $f$ onto
$\cP$ in $L^2(\sigma|_Q)$. Then
$$
 \sum_Q\|C_Q c_Q(f)\|^2\le C_n B^2\|f\|_{2,\sigma}^2 .
$$
\end{lemma}
\begin{proof}
Taking $S=Q$ in the hypothesis, we see that $C_Qc=0$ whenever
$V^Tc=0$ in $L^2(\sigma|_Q)$. Hence $C_Qc_Q(f)$ is independent
of the choice of the coefficients. If $B=0$, every $C_Q$ is
zero. For $B>0$ we divide each map by $B$ and assume $B=1$. Let
$$
 M_Q=\int_Q VV^T d\sigma,\quad u_Q=\int_Q Vf\,d\sigma,\quad
 S_Q=\sum_{P\subseteq Q}C_P^*C_P\le M_Q .
$$
The last inequality follows by taking $p=V^Tc$ in the hypothesis
for each $c$. In particular, for $v\in\ker M_Q$ we have
$$
 \int_Q|V^Tv|^2\,d\sigma=0,\qquad v^Tu_Q=0,\qquad
 \sum_{P\subseteq Q}\|C_Pv\|^2=0 .
$$
Hence $u_Q\in\ran M_Q$, and $\ker M_Q\subseteq\ker S_Q$.
For $0\le\lambda\le1$, we have
$
 M_Q\le M_Q+\lambda S_Q\le 2M_Q .
$

Thus the three matrices have the same range. We denote by
$A^\dagger$ the inverse of $A$ on its range, extended by zero on
its kernel. Let $z_Q(\lambda)=(M_Q+\lambda S_Q)^\dagger u_Q$
and $F_Q(\lambda)=u_Q^Tz_Q(\lambda)$. By completing the square,
we obtain
$$
 0\le F_Q(\lambda)
 =\sup_{z\in\R^{d_0}}\{2u_Q^Tz-z^T(M_Q+\lambda S_Q)z\}
 \le\int_Q |f|^2\,d\sigma .
$$
Indeed $(M_Q+\lambda S_Q)z_Q(\lambda)=u_Q$, and for every $z$,
$$
 2u_Q^Tz-z^TM_Qz=\int_Q\big(|f|^2-|f-V^Tz|^2\big)\,d\sigma.
$$

We now compare $F_Q(\lambda)$ with the sum of the corresponding
quantities on the children of $Q$. For this purpose we add one
generation of children to each leaf and set the maps on the new
cubes equal to zero. For any original cube $Q$, we take
$z=z_Q(\lambda)$ in the supremum for each child of $Q$.
Since $M_Q,u_Q$ are additive and
$\sum_{C\in\ch(Q)} S_C=S_Q-C_Q^*C_Q$, it follows that
\begin{align*}
 \sum_{C\in\ch(Q)}F_C(\lambda)
 &\ge 2u_Q^Tz-z^T\big(M_Q+\lambda S_Q-\lambda C_Q^*C_Q\big)z
 =F_Q(\lambda)+\lambda\|C_Qz_Q(\lambda)\|^2 .
\end{align*}
Denote by $O$ the root and by $\mathcal E$ the family of added
cubes. Summing over the original cubes, we have
$$
 \sum_Q\lambda\|C_Qz_Q(\lambda)\|^2
 \le\sum_{C\in\mathcal E}F_C(\lambda)-F_O(\lambda)
 \le\int_O |f|^2\,d\sigma .
$$

We need an estimate for $C_Qz_Q(0)$. Since the factor $\lambda$
on the left vanishes at zero, we shall recover the value at zero
from an integral over $0<\lambda\le1$. For each fixed $Q$ with
$r_Q=\operatorname{rank}M_Q>0$, let
$D=M_Q^{-1/2}S_Q M_Q^{-1/2}$ on $\ran M_Q$. Then $0\le D\le I$ and
$$
 C_Qz_Q(\lambda)=C_Q M_Q^{-1/2}(I+\lambda D)^{-1}M_Q^{-1/2}u_Q .
$$
By the adjugate formula, $P_Q(\lambda)=\det(I+\lambda D)\,C_Qz_Q(\lambda)$
is a polynomial of degree at most $r_Q-1$ with values in $\ran C_Q$.
Note that the determinant on $\ran M_Q$ equals one at zero and
is bounded by $2^{r_Q}$ for $0\le\lambda\le1$.

Let $b_0,\ldots,b_{d_0-1}$ be an orthonormal basis for the
scalar polynomials of degree less than $d_0$ in
$L^2([0,1],\lambda\,d\lambda)$. For $P=\sum_i b_i v_i$ with
coefficients in a Hilbert space, Cauchy--Schwarz gives
$$
 \|P(0)\|^2\le\Big(\sum_i|b_i(0)|^2\Big)\sum_i\|v_i\|^2
 \le C_n\int_0^1\lambda\|P(\lambda)\|^2\,d\lambda .
$$
Taking $P=P_Q$ and using the preceding bound for the determinant,
we obtain
$$
 \|C_Q z_Q(0)\|^2\le C_n 4^{r_Q}
             \int_0^1 \lambda \|C_Q z_Q(\lambda)\|^2\,d\lambda .
$$
If $r_Q=0$, then $C_Q=0$. Since $r_Q\le d_0\le\binom{2n}{n}$,
we can sum over $Q$ and use the preceding estimate for the sum
at each $\lambda$. Integrating in $\lambda$ gives
$\sum_Q\|C_Q z_Q(0)\|^2\le C_n\int_O |f|^2\,d\sigma$.
By the definition of the orthogonal projection,
$M_Q c_Q(f)=u_Q=M_Q z_Q(0)$. Hence $c_Q(f)-z_Q(0)$ belongs
to $\ker M_Q$, on which $C_Q$ vanishes. This proves the lemma
upon restoring the factor $B^2$.
\end{proof}

In our application the space of polynomials depends on $Q$.
Let $V_Q$ be the column of basis monomials of $\cP(Q)$.
Suppose that $C_Q$ is linear on the coefficient space and
vanishes on vectors representing zero on $Q$. Assume that for
every cube $S$ in the tree and every $p\in\cP(S)$ we have
$$
 \sum_{Q\subseteq S}\|C_Q c_Q(p)\|^2\le B^2\|p\one_S\|_{2,\sigma}^2 ,
$$
where $V_Q^Tc_Q(f)$ denotes the projection of $f$ on $\cP(Q)$
in $L^2(\sigma|_Q)$. Since $\cP(S)\subseteq\cP(Q)$, we can use
any representation of $p$ in $\cP(Q)$ on the left. Then
\begin{equation}\label{eq:mixedembedding}
 \sum_Q\|C_Q c_Q(f)\|^2\le C_n B^2\|f\|_{2,\sigma}^2 .
\end{equation}
To prove this, we first use $\cP_n(u)$ on the whole tree and
set $C_Q=0$ on the far cubes. For a near cube $S$, the testing
inequality follows by dropping the terms for the far cubes.
For a far cube $S$ all terms vanish, since every subcube of $S$
is far. Hence Lemma~\ref{matemb} gives the desired estimate for
the near cubes.

For the far cubes, let $\mathcal F$ be the family of maximal far
cubes. On each $F\in\mathcal F$ and all its descendants, the
space of polynomials is $\cP_n(x)$. Applying Lemma~\ref{matemb}
to $f\one_F$ and using the disjointness of the $F$, we obtain
$$
 \sum_{Q\ \mathrm{far}}\|C_Qc_Q(f)\|^2
 \le C_n B^2\sum_{F\in\mathcal F}\int_F |f|^2\,d\sigma
 \le C_n B^2\|f\|_{2,\sigma}^2 .
$$
Adding the estimate on the near cubes proves \eqref{eq:mixedembedding}.

\step{The integral outside the cube}
For the second term in the decomposition of $B[Q]T\Pi_j f$,
we shall prove
\begin{equation}\label{eq:outerpoly}
 \sum_{j=0}^m\sum_{\ell(Q)=p_j}\|B[Q]T(\one_{Q^c} h_j)\|_{2,w}^2
 \le C_h \A^2\|f\|_{2,\sigma}^2.
\end{equation}
Recall that $E_j\Pi_j=E_j$ since $\cP(Q)$ contains the constants.
Thus, writing $D_i=E_{i+1}-E_i$, we have
$$
 \sum_{k=0}^K D_{j+k}\Pi_j f=E_{j+K+1}\Pi_j f-E_j f
 \ \longrightarrow\ h_j \quad\text{in }L^2(\sigma).
$$
In fact, the averages converge in $L^2(\sigma)$ for continuous
functions of compact support by uniform continuity and the local
finiteness of $\sigma$. The convergence for $\Pi_j f$ then follows
by density, since the averaging operators are contractions.
We first claim that for each fixed $k\ge0$,
\begin{equation}\label{eq:shift}
 \sum_{j=0}^m\|D_{j+k}\Pi_j f\|_{2,\sigma}^2\le C_n\|f\|_{2,\sigma}^2.
\end{equation}
To see this, for $\ell(Q)=p_j$ consider the maps
$c\mapsto\one_Q D_{j+k}(p\one_Q)$ with $p=V_Q^Tc$. These maps
vanish when $p=0$ $\sigma$-almost everywhere on $Q$. We verify
the testing condition for \eqref{eq:mixedembedding}. For $\ell(S)=p_i$
and $p\in\cP(S)$ we have $p\in\cP(Q)$ for all $Q\subseteq S$.
Hence
\begin{align*}
 \sum_{j=i}^m\ \sum_{\substack{Q\subseteq S\\\ell(Q)=p_j}}
    \|\one_Q D_{j+k}(p\one_Q)\|_{2,\sigma}^2
 &=\sum_{j=i}^m\|D_{j+k}(p\one_S)\|_{2,\sigma}^2
 \le\|p\one_S\|_{2,\sigma}^2 .
\end{align*}
The equality holds since the two partitions defining $D_{j+k}$
refine the partition at level $j$. The indices $j+k$ are distinct
as $j$ varies, so the inequality follows from orthogonality.
Evaluating the map for $Q$ at $c_Q(f)$ gives
$\one_Q D_{j+k}\Pi_j f$. We now apply \eqref{eq:mixedembedding}
on each cube of side $p_0$ and sum to obtain \eqref{eq:shift}.

To sum in $k$, we use the cancellation of $D_{j+k}\Pi_j f$ on
each cube of side $2^{-k}p_j$. Fix $j,k$ and write
$v=D_{j+k}\Pi_j f$, $s=2^{-k}p_j$. Denote the kernel of $T$
by $\kappa$. For any $Q\in\cD^\sigma$ of side $p_j$, we decompose
$Q^c$ into dyadic cubes $I\in\cD^\sigma$ of side $s$. For $x\in J$
with $J$ occurring in $B[Q]$ and $y\in I$, we have $|x-y|\ge U p_j$
by \eqref{eq:good}. Since $\int_I v\,d\sigma=0$, we may subtract
from $\kappa(x,y)$ on $I$ the constant
$$
 b_I(x)=
 \begin{cases}
 \kappa(x,c_I),&|x-c_I|>2\sqrt n\,s,\\
 0,&|x-c_I|\le 2\sqrt n\,s.
 \end{cases}
$$
In the first case, $|y-c_I|\le |x-y|/2$ and we use the difference
estimate in $y$. In the second case, $|x-y|\le3\sqrt n\,s$ and
we use the size estimate. In either case we have
$$
 |\kappa(x,y)-b_I(x)|\le Cs|x-y|^{-n-1}.
$$
Here the cancellation is used on the whole of $I$ before we
divide the integral into annuli. Since $\kappa(x,y)=0$ for
$|x-y|>b$, only cubes meeting the ball of radius $b+\sqrt n\,s$
about $x$ can contribute. Thus, with $R_l=2^l U p_j$, we obtain
\begin{align*}
 |T(\one_{Q^c}v)(x)|
 &\le Cs\int_{|x-y|\ge U p_j}|x-y|^{-n-1}|v(y)|\,d\sigma(y)
 \le C\sum_{l\ge0}\frac{s}{R_l}A_{R_l}|v|(x).
\end{align*}
The last sum is independent of $Q$. Since each $B_J$ is a
contraction and the cubes $J$ at this level are disjoint,
it follows from \eqref{eq:ann} that
$$
 \bigg(\sum_{\ell(Q)=p_j}\|B[Q]T(\one_{Q^c}v)\|_{2,w}^2\bigg)^{1/2}
 \le C\A\sum_{l\ge0}\frac{s}{R_l}\|v\|_{2,\sigma}
 \le C\A U^{-1}2^{-k}\|v\|_{2,\sigma}.
$$

To pass from the finite sums of differences to $h_j$, observe
that for each $j$ and every $v\in L^2(\sigma)$,
\begin{align*}
 \sum_{\ell(Q)=p_j}\|B[Q]T(\one_{Q^c}v)\|_{2,w}^2
 &\le 2\|Tv\|_{2,w}^2+2\sum_{\ell(Q)=p_j}\|T(\one_Qv)\|_{2,w}^2
 \le4\|T\|^2\|v\|_{2,\sigma}^2.
\end{align*}
For the first inequality we have written $\one_{Q^c}v=v-\one_Qv$
and used the orthogonality of the $B[Q]$. By \eqref{eq:ann},
$\|T\|<\infty$ for fixed $a,b$. Thus for each $j$ we can pass
to the limit in the expansion of $h_j$ after applying the operators
$v\mapsto B[Q]T(\one_{Q^c}v)$, with convergence in the direct sum
over $Q$. Since $0\le j\le m$, we can take the limit in the direct
sum over $j,Q$. By the triangle inequality, the square root of the
left-hand side of \eqref{eq:outerpoly} is bounded by
$$
 C\A U^{-1}\sum_{k\ge0}2^{-k}
       \bigg(\sum_{j=0}^m\|D_{j+k}\Pi_j f\|_{2,\sigma}^2\bigg)^{1/2}
 \le C_h\A\|f\|_{2,\sigma}
$$
by \eqref{eq:shift}.

\step{The integral over the cube}
We now consider $B[Q]T(\one_Q h_j)$. To apply
\eqref{eq:mixedembedding} to this term, we set
$$
 C_Q c=B[Q]T\big(\one_Q (p-\av{p}_Q^\sigma)\big),\qquad p=V_Q^Tc .
$$
If $p=0$ $\sigma$-almost everywhere on $Q$, then $C_Qc=0$.
To verify the testing condition, fix $S\in\cD^\sigma$, let
$p\in\cP(S)$ and take $f=p\one_S$. For $p_j\le\ell(S)$ we have
$\Pi_j f=f$, since $p$ belongs to $\cP(Q)$ for every $Q\subseteq S$.
Thus for $Q\subseteq S$ of side $p_j$, we obtain
$$
 C_Q c_Q(p)=B[Q]Tf-B[Q]T E_j f-B[Q]T(\one_{Q^c}h_j).
$$
By orthogonality of the ranges of all $B[Q]$,
$$
 \begin{aligned}
 \sum_{Q\subseteq S}\|B[Q]Tf\|_{2,w}^2&\le\|Tf\|_{2,w}^2,\\
 \sum_{Q\subseteq S}\|B[Q]TE_{j(Q)}f\|_{2,w}^2
 &\le\bigg\|\sum_{j=0}^m B_j TE_j f\bigg\|_{2,w}^2,
 \end{aligned}
$$
where $\ell(Q)=p_{j(Q)}$. Estimating the last norm by
\eqref{eq:scalar} and the term over $Q^c$ by \eqref{eq:outerpoly},
we deduce that
\begin{align*}
 \sum_{Q\subseteq S}\|C_Q c_Q(p)\|_{2,w}^2
 &\le 3\|Tf\|_{2,w}^2+C_h(\A+\mathfrak t)^2\|f\|_{2,\sigma}^2
 \le C_h\cB^2\|p\one_S\|_{2,\sigma}^2 .
\end{align*}
In the last inequality we used the polynomial testing condition
$\|Tf\|_{2,w}\le \cB_T\|p\one_S\|_{2,\sigma}$.
For arbitrary $f$, we now apply \eqref{eq:mixedembedding} to
$f\one_O$ on each cube $O$ of side $p_0$. Summing over these
disjoint cubes, we obtain
$$
 \sum_Q\|C_Q c_Q(f)\|_{2,w}^2\le C_h\cB^2\|f\|_{2,\sigma}^2 .
$$
Returning to the decomposition of $B[Q]T\Pi_j f$ and recalling
that $E_j\Pi_j=E_j$, we have
$$
 B[Q]T\Pi_j f=B[Q]T E_j f+C_Q c_Q(f)+B[Q]T(\one_{Q^c}h_j).
$$
By orthogonality and the estimates for these three terms,
\begin{align*}
 \bigg\|\sum_{j=0}^m B_j T\Pi_j f\bigg\|_{2,w}^2
 &=\sum_{j=0}^m\sum_{\ell(Q)=p_j}\|B[Q]T\Pi_j f\|_{2,w}^2\\
 &\le3\bigg\|\sum_{j=0}^m B_j TE_j f\bigg\|_{2,w}^2
      +3\sum_Q\|C_Q c_Q(f)\|_{2,w}^2+3\sum_{j=0}^m\sum_{\ell(Q)=p_j}\|B[Q]T(\one_{Q^c}h_j)\|_{2,w}^2
 \\
 &\le C_h\cB^2\|f\|_{2,\sigma}^2 .
\end{align*}
This proves \eqref{eq:matrix} and completes the proof of
Proposition~\ref{orderprop}.

\subsection{Proof of Theorem~\ref{abstract}}\label{sec:polynorm}
Fix $0<a<b<\infty$. By the size estimate for $k$ and
\eqref{eq:ann}, we have
$$
 \cN_T:=\|T\|_{L^2(\sigma)\to L^2(w)}
 \le C\A\big(1+\log(b/a)\big)<\infty .
$$
To obtain a bound independent of $a,b$, we shall show that
$\cN_T\le C_h\cB+2\sqrt{\delta_h}\,\cN_T$, where
$\delta_h\to0$ as $h\to\infty$. We first estimate the contribution
of the bad cubes, which gives the second term. For the good cubes
we use polynomial testing and cancellation when the side lengths
are comparable, and Proposition~\ref{orderprop} for the two
remaining sums.

\step{The choice of the two grids}
Let $f,g$ be bounded functions with compact support. Choose $p_0$
larger than the diameter of each support. With the axes fixed as in
Theorem~\ref{abstract}, we consider the cubes
$$
 \xi+p_i\big(m+[0,1)^n\big),\quad m\in\mathbb Z^n,\quad
 p_i=2^{-i}p_0,\quad i\ge0.
$$
For the two grids we choose $\xi_\sigma$ and $\xi_w$ independently
and uniformly in $[0,p_0)^n$. For each fixed point the set of
translations placing it on the boundary of any of these cubes has
Lebesgue measure zero. Applying Fubini's theorem on bounded sets
and then exhausting $\R^n$, we see that almost surely all
boundaries have measure zero for both $\sigma$ and $w$.

For a source cube $I$ of side $p_i$ write
$$
 \Delta_I f=\one_I(\Pi_{i+1}-\Pi_i)f .
$$
We use the same notation for the projections of $g$ in $\cD^w$.
Note that multiplication by $\one_I$ commutes with both projections
in this difference. Moreover, since $\cP(I)\subseteq\cP(C)$ for
each child $C$ of $I$, we have $\Pi_i\Pi_{i+1}=\Pi_{i+1}\Pi_i=\Pi_i$.
Hence $\Delta_I$ is an orthogonal projection. Each function in its
range is supported on $I$, is orthogonal to $\cP(I)$ on $I$, and
agrees with a polynomial in $\cP(C)$ on each child $C$.
In particular, for $I'\subsetneq I$ the restriction of $\Delta_I f$
to $I'$ belongs to $\cP(I')$, which gives $\Delta_{I'}\Delta_I f=0$.
For disjoint cubes, orthogonality follows from the supports.

We next verify measurability with respect to the translations.
For fixed $i,m$, the infimum of $t$ on the translated cube is
a Lipschitz function of the translation. On each of the two
measurable sets of translations for which the cube is near or far,
the entries of $M_I,u_I$ in Lemma~\ref{matemb} are measurable by
Fubini's theorem. For the coefficients of the projection we may take
$$
 M_I^\dagger u_I=\lim_{\varepsilon\downarrow0}
               (M_I+\varepsilon\operatorname{Id})^{-1}u_I ,
 \qquad u_I\in\ran M_I .
$$
This gives measurable projections even when the ranks change.
For fixed $N$, only finitely many indices $(i,m)$ with $0\le i\le N$
can give a cube meeting either support as the translations vary. The distance
conditions in \eqref{eq:good} are measurable in both translations.
Thus the pairings below are measurable.

Fix $N\ge1$. We consider the differences at levels $0\le i<N$.
In either grid, we say that a cube at level $i\ge h$ is good if
it satisfies \eqref{eq:good} with respect to the other grid for
$j=i-h$. We take all the cubes at levels $i<h$ to be good and
call the remaining cubes bad.

To estimate the probability that a cube at level $i\ge h$ is bad,
we fix its grid. In each coordinate the translation of the other
grid is uniform modulo $p_k$. The side length of the given cube
is $2^{-h}p_j$. Thus for $k\le j$ the probability of failing
\eqref{eq:good} in this coordinate is at most
$(2^{-h}p_j+2U p_j^\gamma p_k^{1-\gamma})/p_k$.
Summing over all $n$ coordinates and $k$, we see that the
probability that the cube is bad is at most
$$
 n\sum_{k=0}^j\left(2^{-h}\frac{p_j}{p_k}
          +2U\left(\frac{p_j}{p_k}\right)^\gamma\right)
 \le 2n\cdot2^{-h}+\frac{2nU}{1-2^{-\gamma}}=:\delta_h.
$$
We write $\Pi_N f=\Pi_0 f+f^o+f^b$, where $f^o$ and $f^b$
denote the sums of the good and bad differences, respectively.
For fixed $\xi_\sigma$, by orthogonality we have
\begin{align*}
 \mathbb E_{\xi_w}\|f^b\|_{2,\sigma}^2
 &=\sum_{i=0}^{N-1}\ \sum_{\ell(I)=p_i}
   \mathbb P_{\xi_w}\{I\text{ is bad}\}\|\Delta_I f\|_{2,\sigma}^2
 \le\delta_h\|f\|_{2,\sigma}^2 .
\end{align*}
Interchanging the two grids and defining $g^o,g^b$ in the same
way, we have $\mathbb E_{\xi_\sigma}\|g^b\|_{2,w}^2\le\delta_h\|g\|_{2,w}^2$
for fixed $\xi_w$. Let $f'=\Pi_0 f+f^o$ and $g'=\Pi_0 g+g^o$.
By orthogonality, $\|f'\|_{2,\sigma}\le\|f\|_{2,\sigma}$ and
$\|g'\|_{2,w}\le\|g\|_{2,w}$. From the identity
$$
 \av{T\Pi_N f,\Pi_N g}_w-\av{Tf',g'}_w
   =\av{Tf^b,\Pi_N g}_w+\av{Tf',g^b}_w
$$
and the Cauchy--Schwarz inequality in the translations, we obtain
\begin{align*}
 \mathbb E\big|\av{T\Pi_N f,\Pi_N g}_w-\av{Tf',g'}_w\big|
 &\le \cN_T\Big((\mathbb E\|f^b\|_{2,\sigma}^2)^{1/2}\|g\|_{2,w}
            +\|f\|_{2,\sigma}(\mathbb E\|g^b\|_{2,w}^2)^{1/2}\Big)\\
 &\le2\sqrt{\delta_h}\cN_T\|f\|_{2,\sigma}\|g\|_{2,w}.
\end{align*}

We next estimate the terms containing $\Pi_0 f$ or $\Pi_0 g$.
Since the diameter of each support is less than $p_0$, its
projection onto each axis meets at most two intervals of length
$p_0$ in the grid. Thus each support meets at most $2^n$ cubes
of side $p_0$. On each such cube $O$ the function $\Pi_0 f$
agrees with a polynomial in $\cP(O)$. It follows that
$$
 \|T\Pi_0 f\|_{2,w}
 \le \cB_T\sum_{O:\,\ell(O)=p_0}\|\one_O\Pi_0f\|_{2,\sigma}
 \le 2^{n/2}\cB_T\|f\|_{2,\sigma}.
$$
For $\Pi_0g$ the adjoint test gives
$\|T^*\Pi_0 g\|_{2,\sigma}\le 2^{n/2}\cB_{T^*}\|g\|_{2,w}$. Hence
\begin{align*}
 \big|\av{Tf',g'}_w-\av{Tf^o,g^o}_w\big|
 &\le \|T\Pi_0 f\|_{2,w}\|g'\|_{2,w}
 +\|f^o\|_{2,\sigma}\|T^*\Pi_0g\|_{2,\sigma}
 \le C\cB\|f\|_{2,\sigma}\|g\|_{2,w}.
\end{align*}

\step{Comparable side lengths}
It remains to estimate $\av{Tf^o,g^o}_w$. Write
$u_I=\Delta_I f^o$ and $v_J=\Delta_J g^o$. We first consider the
pairs with $\ell(I)=p_i$, $\ell(J)=p_j$ and $|i-j|\le h$.
Fix the difference $i-j$ and let $s=\max(p_i,p_j)$.

Suppose first that $\dist(I,J)\le10\sqrt n\,s$. For a fixed $I$,
each such $J$ lies in the ball of radius $12\sqrt n\,s$ about
the center of $I$. Since the $J$ are disjoint and have side length
at least $2^{-h}s$, there are at most $C_n2^{nh}$ such cubes.
The same bound holds for the number of cubes $I$ for fixed $J$.
On each of the $2^n$ children $C$ of $I$, $u_I$ agrees with
a polynomial in $\cP(C)$. Hence by the testing condition,
$$
 |\av{Tu_I,v_J}_w|
 \le \cB_T\sum_{C\in\ch(I)}\|\one_C u_I\|_{2,\sigma}\|v_J\|_{2,w}
 \le 2^{n/2}\cB_T\|u_I\|_{2,\sigma}\|v_J\|_{2,w}.
$$
This estimate also holds when $I$ and $J$ overlap. Denote by
$\mathcal E$ the collection of all these pairs with $i-j$ fixed
and $\dist(I,J)\le10\sqrt n\,s$. By Cauchy--Schwarz and the
preceding bounds for the number of cubes, we have
\begin{align*}
 \sum_{(I,J)\in\mathcal E} |\av{Tu_I,v_J}_w|
 &\le C \cB_T\Big(\sum_{(I,J)\in\mathcal E}\|u_I\|_{2,\sigma}^2\Big)^{1/2}
           \Big(\sum_{(I,J)\in\mathcal E}\|v_J\|_{2,w}^2\Big)^{1/2}
 \le C_h \cB_T\|f\|_{2,\sigma}\|g\|_{2,w}.
\end{align*}

Suppose now that $\dist(I,J)>10\sqrt n s$. We group the pairs
according to $\dist(I,J)\in[2^l s,2^{l+1}s)$, $l\ge3$.
By the cancellation property $\int_I u_I\,d\sigma=0$, we may
replace $k(x,y)$ by $k(x,y)-k(x,c_I)$ in the pairing. For
$x\in J,y\in I$, the difference estimate in $y$ gives the bound
$C2^{-l}|x-y|^{-n}$. Let $U_i=\sum_{\ell(I)=p_i}|u_I|$ and
$V_j=\sum_{\ell(J)=p_j}|v_J|$. Then by \eqref{eq:ann}, for
fixed $i,j,l$ the sum of the absolute values of the pairings
is bounded by
$$
 C2^{-l}\sum_{q=l}^{l+1}\av{A_{2^q s}U_i,V_j}_w
 \le C\A2^{-l}\|U_i\|_{2,\sigma}\|V_j\|_{2,w}.
$$
Here we used $2^l s\le |x-y|<2^{l+1}s+2\sqrt n s<2^{l+2}s$,
since $2^{l+1}>10\sqrt n$ whenever the collection is nonempty.
By the disjointness of the cubes at each level and the
orthogonality of the differences at distinct levels, we have
$$
 \sum_i\|U_i\|_{2,\sigma}^2=\sum_I\|u_I\|_{2,\sigma}^2\le\|f\|_{2,\sigma}^2,
 \qquad
 \sum_j\|V_j\|_{2,w}^2=\sum_J\|v_J\|_{2,w}^2\le\|g\|_{2,w}^2.
$$
For each $q$ with $|q|\le h$, Cauchy--Schwarz gives
$\sum_{i-j=q}\|U_i\|_{2,\sigma}\|V_j\|_{2,w}
 \le\|f\|_{2,\sigma}\|g\|_{2,w}$.
Summing in $l$ and over the $2h+1$ values of $q$ yields
$$
 \sum_{|i-j|\le h}\ \sum_{\ell(I)=p_i,\,\ell(J)=p_j} |\av{Tu_I,v_J}_w|
 \le C_h(\cB_T+\A)\|f\|_{2,\sigma}\|g\|_{2,w}.
$$

\step{The two remaining sums}
Suppose first that $\ell(I)\ge2^{h+1}\ell(J)$. For each good cube
$J\in\cD^w$ of side $2^{-h}p_j$, take $B_J=\Delta_J$.
By definition these cubes satisfy \eqref{eq:good}. The
orthogonality and cancellation properties of the $\Delta_J$
allow us to apply Proposition~\ref{orderprop}.
If $J$ is bad, then $v_J=0$. For each good $J$, the condition
on the side lengths allows us to sum over all $I\in\cD^\sigma$
with $\ell(I)\ge 2p_j$, regardless of the position of $I$
relative to $J$. Consequently,
$$
 \sum_{\ell(I)\ge2p_j}u_I
 =\sum_{i=0}^{j-1}(\Pi_{i+1}-\Pi_i)f^o
 =\Pi_j f^o,
$$
since $\Pi_0 f^o=0$. For $j=0$ both sides vanish.
Summing over the good $J$ at this level gives
$\av{T\Pi_j f^o,B_jg^o}_w=\av{B_j T\Pi_j f^o,g^o}_w$.
Consequently, for $N>h$,
\begin{align*}
 \left|\sum_{\ell(I)\ge2^{h+1}\ell(J)}\av{Tu_I,v_J}_w\right|
 &=\left|\left\langle\sum_{j=0}^{N-h-1} B_j T\Pi_j f^o,g^o
               \right\rangle_w\right|
 \le C_h\cB\|f^o\|_{2,\sigma}\|g^o\|_{2,w}
 \le C_h\cB\|f\|_{2,\sigma}\|g\|_{2,w}.
\end{align*}
Here we applied \eqref{eq:matrix} with $m=N-h-1$. When $N\le h$
the sum is empty.

For $\ell(J)\ge2^{h+1}\ell(I)$ we apply the preceding argument
to $T^*$. Denote by $\widetilde B_j$ the sum of the good
projections in $\cD^\sigma$ at side length $2^{-h}p_j$, and
by $\Pi_j^w$ the polynomial projection in $\cD^w$. For $N>h$
we obtain
$$
 \left|\sum_{\ell(J)\ge2^{h+1}\ell(I)}\av{Tu_I,v_J}_w\right|
 =\left|\left\langle\sum_{j=0}^{N-h-1}
           \widetilde B_j T^*\Pi_j^w g^o,f^o\right\rangle_\sigma\right|
 \le C_h\cB\|f\|_{2,\sigma}\|g\|_{2,w}.
$$
Indeed, the kernel estimates in Theorem~\ref{abstract} hold in
both variables, and $\cB$ is unchanged on interchanging the
measures and taking the adjoint. Note that we have obtained
these estimates for every fixed pair of grids with null boundaries.
Thus we may use them for $f^o,g^o$ even though these functions
depend on both translations.

\step{Passage to the limit}
Combining the estimates for the cubes of side $p_0$, the bad
differences and the pairing of the good differences, we obtain
$$
 \mathbb E\big|\av{T\Pi_N f,\Pi_N g}_w\big|
 \le (C_h\cB+2\sqrt{\delta_h}\cN_T)\|f\|_{2,\sigma}\|g\|_{2,w}.
$$
To pass to the limit as $N\to\infty$, we first consider
$\phi\in C_c(\R^n)$ with modulus of continuity $\omega_\phi$.
Since the constants belong to $\cP(Q)$ on each cube $Q$, the
best approximation property of the orthogonal projection gives
$$
 \|\Pi_N\phi-\phi\|_{2,\sigma}
 \le\|E_N\phi-\phi\|_{2,\sigma}
 \le\omega_\phi(\sqrt n\,p_N)\,
   \sigma\big(\{x:\dist(x,\supp\phi)\le\sqrt n\,p_N\}\big)^{1/2}.
$$
By the local finiteness of $\sigma$, the last factor is bounded
uniformly in the translation. From the inequality
$\|\Pi_Nf-f\|_{2,\sigma}\le2\|f-\phi\|_{2,\sigma}+\|\Pi_N\phi-\phi\|_{2,\sigma}$
and the density of $C_c(\R^n)$ in $L^2(\sigma)$, it follows that
$\Pi_N f$ converges to $f$ in $L^2(\sigma)$ uniformly in the
translation. Replacing $\sigma$ by $w$ gives the corresponding
convergence for $g$. Since $\cN_T$ is finite for fixed $a,b$, we have
\begin{align*}
 \big|\av{T\Pi_N f,\Pi_N g}_w-\av{Tf,g}_w\big|
 &\le \cN_T\big(\|\Pi_N f-f\|_{2,\sigma}\|g\|_{2,w}
       +\|f\|_{2,\sigma}\|\Pi_N g-g\|_{2,w}\big)
 \longrightarrow 0
\end{align*}
uniformly in both translations. We can therefore take the limit
in the expectation. By the density of bounded functions of compact
support, we obtain
$$
 \cN_T\le C_h \cB +2\sqrt{\delta_h}\cN_T .
$$
Finally, since $\gamma>0$ and $U=2^{-h/2}$, we can choose
$h\ge10$ large enough that $2^{h/2}\ge4C_0$ and
$2\sqrt{\delta_h}<1/2$. For this choice of $h$, which depends
only on $n,C_0$, it follows that
$$
 \cN_T\le (1-2\sqrt{\delta_h})^{-1}C_h\cB\le 2C_h\cB .
$$
This proves Theorem~\ref{abstract}.

\subsection{Local testing on the real line}\label{sec:affine}

\begin{corollary}\label{cor:line}
Let $\sigma,w$ be positive Radon measures on $\R$. Let $T$ have
a real kernel $k$ satisfying the kernel assumptions of
Theorem~\ref{abstract} with $n=d=1$ and $t=0$. For fixed
$z\in\R$ let $\mathcal Q_z$ be as in Section~\ref{sec:suppressed}
and put
$$
 \cT_\sharp(T)=\sup_{A\in\mathcal Q_z}
 \frac{\|\one_{A^\sharp}T\one_A\|_{2,w}}{\sqrt{\sigma(A)}},
 \qquad
 \cT_\sharp(T^*)=\sup_{A\in\mathcal Q_z}
 \frac{\|\one_{A^\sharp}T^*\one_A\|_{2,\sigma}}{\sqrt{w(A)}}.
$$
Then
$$
 \|T\|_{L^2(\sigma)\to L^2(w)}
 \le C(C_0)\big(\A+\cT_\sharp(T)+\cT_\sharp(T^*)\big),
$$
where the constant is independent of $a,b$ and $z$.
\end{corollary}

\begin{proof}
Let $F=\A+\cT_\sharp(T)$. We show that for every interval
$I=[u,v]$ and every affine function $p$,
$$
 \|T(p\one_I)\|_{2,w}\le C F\|p\one_I\|_{2,\sigma}.
$$
Write $p(y)=\alpha y+\beta$ and suppose that $p\not\equiv0$.
Set $f=p\one_I$. Let $\mathcal V$ consist of the endpoints of $I$ and,
if $\alpha\ne0$, the point $-\beta/\alpha$, even if it lies
outside $I$.

\step{The choice of intervals}
Consider the intervals $J=z+2^k[m,m+1)$, $k,m\in\mathbb Z$, which
are maximal with respect to the property that the closed interval
concentric with $J$ and of length $31\ell(J)$ is contained in
$I\setminus \mathcal V$. These intervals are disjoint and cover $I\setminus \mathcal V$.
In fact, for each $x\in I\setminus \mathcal V$ the condition holds for all
sufficiently small intervals of this grid containing $x$ and fails
when $31\ell(J)>\ell(I)$.

For each such $J$ let $A$ be the closed interval concentric with
$J$ and of length $15\ell(J)$. Then
$$
 A=z+2^k[m-7,m+8]\in\mathcal Q_z,\qquad J\subset A^\sharp .
$$
If $x\in J$ and $h=\ell(J)$, then
$$
 15h\le\dist(x,\mathcal V)\le32h.
$$
The lower bound follows from the choice of $J$. For the upper
bound, the closed interval of length $62h$ concentric with the
parent of $J$ meets $\mathcal V$ by maximality. Its center is at distance
at most $h$ from $x$.
Since $|x-y|\le8h$ for $y\in A$, we have
$$
 7h\le\dist(y,\mathcal V)\le40h\qquad(y\in A).
$$
For fixed $y$, there are at most three dyadic lengths $h$ since
$40/7<8$. At each length the centers are at least $h$ apart, so
at most sixteen intervals $A$ contain $y$. Thus
$\sum_J\one_A\le48\one_I$ pointwise.

\step{The integral over $A$}
For $x\in J$ we have
$$
 T(p\one_A)(x)=p(x)T\one_A(x)
       +\alpha\int_A(y-x)k(x,y)\,d\sigma(y).
$$
For the first term we use the testing condition on $A^\sharp$.
For the second we have
$|(y-x)k(x,y)|\le C_0\one_{\{x\ne y\}}$. Hence, by the
Cauchy--Schwarz inequality in $y$ and \eqref{eq:off},
\begin{align*}
 \|\one_J T(p\one_A)\|_{2,w}
 &\le\big(\cT_\sharp(T)\sup_A|p|+C_0|\alpha|\sqrt{\cM(A)}\big)\sqrt{\sigma(A)}\\
 &\le C\big(\cT_\sharp(T)\sup_A|p|+\A|\alpha|\ell(A)\big)\sqrt{\sigma(A)}
 \le CF\|p\one_A\|_{2,\sigma}.
\end{align*}
In the last inequality we used the fact that for $\alpha\ne0$,
$\inf_A|p|\ge7h|\alpha|$ and
$\sup_A|p|\le\inf_A|p|+15h|\alpha|$. For $\alpha=0$ the inequality
follows from the first term alone. Squaring and summing over $J$,
we obtain
$$
 \sum_J\|\one_J T(p\one_A)\|_{2,w}^2
 \le CF^2\sum_J\int_A |p|^2\,d\sigma
 \le CF^2\|f\|_{2,\sigma}^2 .
$$

\step{The remaining integral}
Let $x\in J$ and $y\in I\setminus A$. Then $|x-y|\ge7h$.
Taking $e\in \mathcal V$ nearest to $x$, we have
$$
 \max\{|x-e|,|y-e|\}\le |x-y|+32h\le6|x-y|.
$$
If $x\notin I$, we take the endpoint of $I$ between $x$ and $y$.
If $x\in \mathcal V$, we take $e=x$. In either case the last estimate holds
for every $y\in I$. Recall that the kernel is zero when $x=y$.
It follows that
$$
 \left|T f(x)-
       \sum_J\one_J(x)T(p\one_A)(x)\right|
 \le 6C_0\sum_{e\in \mathcal V}\int_\R L_e(x,y)|f(y)|\,d\sigma(y).
$$
By Lemma~\ref{rad} the $L^2(w)$ norm of the right-hand side is at
most $C\A\|f\|_{2,\sigma}$. This also estimates the integral at
each point of $\mathcal V$ of positive $w$-measure. Adding the two bounds
gives $\cB_T\le C(\A+\cT_\sharp(T))$. Applying the same proof to
$k(y,x)$ with the measures interchanged gives
$\cB_{T^*}\le C(\A+\cT_\sharp(T^*))$. The conclusion follows from
Theorem~\ref{abstract}.
\end{proof}

In particular, let $k$ be a real $C^2$ kernel off the diagonal
on the line with
$$
 |\partial_x^j k(x,y)|+|\partial_y^j k(x,y)|
 \le C|x-y|^{-1-j},\qquad 0\le j\le2.
$$
The product rule gives the same bounds for
$\chi(|x-y|/a)\chi(b/|x-y|)k(x,y)$, uniformly in $a,b$.
The mean value theorem gives the two difference estimates.
Taylor's formula gives \eqref{eq:third} in both variables.
The difference between the sharp and smooth truncations is
supported on the union of the annuli $a\le |x-y|\le2a$ and
$b/2\le |x-y|\le b$.
By \eqref{eq:ann} its norm is at most $C'\A$. This also bounds
the change in either testing constant. Thus the estimate holds
for each sharp truncation with its own two tests.

For a general kernel on the line we assume the two one-tailed
conditions. For the Hilbert transform we deduce them in
Section~\ref{tails} from the two local tests on whole intervals
with bounds independent of the radii. We use $(x-y)K(x-y)=1$
for $x\ne y$ in \eqref{comm}. In higher
dimensions our proof of polynomial testing uses the normal
component of the Riesz transform in Section~\ref{pos}. For related
results on general kernels with doubling measures, see Sawyer
\cite{SawyerDoubling} and the weak to strong type theorem of
Alexis, Sawyer and Uriarte-Tuero \cite{ASU}.

For the suppressed Hilbert transform, \eqref{eq:W} gives the
derivative bounds above for $W(x,y)/(x-y)$ and
$(T_\sigma^\tau)^*=-T_w^\tau$. Taking the supremum over
$\tau\in\mathcal I_{R_*}$ gives \eqref{eq:main} with $n=1$.
For $W=W_\phi$ the constant is independent of $\phi$. Taking
the supremum over $\phi\ge\psi$ gives \eqref{input}.

\section{Polynomial testing in higher dimensions}\label{induction}

In this section we assume that $n\ge2$.
We now turn to the polynomial testing conditions for the vector
kernel $\mathcal K_\tau$ of Section~\ref{sec:suppressed}. We use the
same coordinate axes for the indicator tests and assume that $G<\infty$.
We first estimate the integral over those $y$ for which $|x-y|$ is
at least a small multiple of the distance from $x$ to a given set.
We will vary this set in the induction, keeping $W$ fixed.

For a smooth graph we use the normal component of the Riesz
transform to estimate a positive kernel in Section~\ref{pos}. In
Section~\ref{model} we evaluate $W$ at the two points on the graph
so that the Taylor polynomials depend only on the horizontal
variables. We use \eqref{eq:W} to estimate the Taylor remainders
in Sections~\ref{model} and~\ref{conclusion}. In
Section~\ref{sec:globalset} we pass from graphs to semialgebraic
sets using \cite{BCR,DM,KP,PR}. We then prove \eqref{eq:polytest}
in Section~\ref{conclusion}.

For any nonnegative Borel function $\rho$ on $\R^n$
and $r=|x-y|>0$, we define
$$
 m_\rho(x,y)=\chi\left(\frac{r}{\theta\rho(x)}\right),
 \qquad
 T_{\sigma,\rho}^\tau f(x)
     =\int_{\R^n} m_\rho(x,y)\mathcal K_\tau(x,y)f(y)\,d\sigma(y).
$$
Here $m_\rho(x,y)=1$ if $\rho(x)=0$ and $x\ne y$, and we set the
kernel equal to zero when $x=y$. We will choose $\theta$ below,
depending only on $n$. Observe that for $0<\theta_1\le\theta_2\le 1/1000$,
the difference of the two kernels corresponding to $\theta_1$
and $\theta_2$ is bounded in absolute value by
$$
 r^{-n}\one_{\{0<\theta_1\rho(x)\le r\le2\theta_2\rho(x)\}} .
$$
Hence if $\rho$ is $2$-Lipschitz, it follows from \eqref{eq:variable}
that the difference of the two operators has norm at most $C_{n,\theta_1}\A$.

We recall that a semialgebraic family in $\R^n$ is given by the
fibers $S_\xi=\{x:(\xi,x)\in\mathcal S\}$ of a fixed semialgebraic
set $\mathcal S\subseteq\R^p\times\R^n$, where $\xi$ varies over
a semialgebraic set. For instance, if we take the coefficients as
parameters, the zero sets of the real polynomials of degree at most
$n$ form such a family. The dimension of a nonempty semialgebraic
set is the largest dimension of its cells in a $C^{n+2}$ cell
decomposition. In Section~\ref{sec:globalset} we recall the properties
of these decompositions that we need.

\begin{proposition}\label{ind}
Let $0\le d\le n-1$ and let $S$ vary in a fixed semialgebraic
family of nonempty closed subsets of $\R^n$ of dimension at most
$d$. Set $\rho_S(x)=\dist(x,S)$. Then for any $R_*\ge2$ and
$f\in L^2(\sigma)$, we have
\begin{equation}\label{eq:ind}
 \sup_{(a,b)\in\mathcal I_{R_*}}\|T_{\sigma,\rho_S}^{(a,b)} f\|_{2,w}
 \le CG\|f\|_{2,\sigma}.
\end{equation}
The same estimate holds with the measures interchanged.
Here the constant may depend on the family, but is independent
of the parameters of the family, $R_*$ and $z$.
\end{proposition}

\subsection{Induction on the dimension and the choice of radii}\label{sec:dimension}
We prove Proposition~\ref{ind} by induction on the dimension of
the set, for both orders of the measures. To explain the induction
step, let $1\le d<n$ and assume that \eqref{eq:ind} holds for every
ratio bound and every fixed family of sets of dimension at most $d-1$.

We will apply the induction hypothesis to two different sets.
In Lemma~\ref{signed} we consider a closed subset $\mathcal V$ of a smooth
graph, and in Section~\ref{sec:globalset} a closed subset $E$ of $S$.
Both sets have dimension at most $d-1$. Thus, by \eqref{eq:ind}
we have, respectively,
$$
 \|T_{\sigma,\rho_{\mathcal V}}^\tau(q\one_D)\|_{2,w}
       \le CG\|q\one_D\|_{2,\sigma},\qquad
 \|T_{\sigma,\rho_E}^\tau f\|_{2,w}
       \le CG\|f\|_{2,\sigma}.
$$
In the first inequality $q$ is a polynomial in the horizontal
coordinates of the graph. We apply \eqref{eq:ind} with $f=q\one_D$
on $\R^n$. The dimension of the set decreases, but both measures
are still defined on $\R^n$.

We indicate how the radii in \eqref{eq:ind} enter the proof.
Let $L$ be as in the derivative estimates \eqref{eq:graph} and
fix $(a,b)\in\mathcal I_{R_*}$ with $b\le L$. For a smooth graph
we proceed as follows.
\begin{enumerate}
\item We first prove \eqref{eq:maskedtest} in Lemma~\ref{signed}
for every ratio bound. Of the estimates in \eqref{eq:graph} we
need only the one for the first derivative.
\item In Section~\ref{pos} we take $q=1$ in \eqref{eq:maskedtest}
with the original radii $(a,b)$. By \eqref{eq:increase} we may
replace them by $(a/4,48\sqrt n\,b)$, leaving $m_t$ unchanged.
Combining the estimate for the normal component of the Riesz
transform with \eqref{eq:sourceheight}, we obtain \eqref{eq:normaltest}
for $a/2\le r\le24\sqrt n\,b$. We then deduce
Proposition~\ref{prop:positive} for $a/2\le r\le3b$.
\item In Section~\ref{model} we use Proposition~\ref{prop:positive}
and \eqref{eq:model} to deduce the testing estimates for $k_\tau$
on cubes near the graph from Lemma~\ref{signed}. For cubes far
from the graph, the two tails suffice. Applying Theorem~\ref{abstract}
for each fixed kernel, we obtain \eqref{eq:graphnorm}.
\end{enumerate}
In Section~\ref{sec:globalset} we use $b_i\le\min(b,L_i)$ as the
outer radius on the $i$th graph and keep the same inner radius $a$.
Thus we obtain \eqref{eq:ind} for the original range of radii.
We enlarge the truncation interval for $\mathcal K_\tau$ only
in Section~\ref{pos}, where we use \eqref{eq:increase}.

We point out that for $d=n$ we only apply Lemma~\ref{signed} with
$t=0$. In particular, we use the convergence of
$\sum_{j\ge0}2^{(d-n)j}$ in Section~\ref{pos} only for $d<n$.

\proofstep{The case $d=0$.}
We first verify \eqref{eq:ind} when $S$ has dimension zero.
By cell decomposition with the parameter coordinates first
\cite[4.2 and 4.4]{DM}, we have $\#S\le N$, where $N$ depends
only on the family. For each $x$ choose a nearest point $z\in S$.
If $m_{\rho_S}(x,y)\ne0$ and $r>0$, then
$$
 |x-z|\le r/\theta,\qquad |y-z|\le(1+\theta^{-1})r .
$$
Consequently
$$
 |m_{\rho_S}(x,y)\mathcal K_\tau(x,y)|
 \le(1+\theta^{-1})^n\sum_{z\in S} L_z(x,y).
$$
By Lemma~\ref{rad}, the operator with kernel $L_z$ has norm at most
$C_{n,\theta}\A$ in either direction. Summing over $z\in S$ gives
the bound $C_{n,\theta}N\A$ and proves \eqref{eq:ind} for $d=0$.

\step{The graph and the testing cubes}
We now assume that $1\le d<n$ and that the induction hypothesis
holds. In orthonormal coordinates $x=(u_x,v_x)\in\R^d\times\R^{n-d}$,
let $\Phi(u)=(u,\varphi(u))$ and $\Gamma=\Phi(\R^d)$, where
$\varphi$ belongs to a fixed semialgebraic family of $C^{n+1}$
maps. Suppose that for some $L>0$,
\begin{equation}\label{eq:graph}
 \|D\varphi\|_\infty\le\epsilon_n:=\frac{1}{10\sqrt n},\qquad
 \|D^j\varphi\|_\infty\le C_j L^{1-j}\quad(2\le j\le n+1).
\end{equation}
Here we fix the constants $C_j$ but allow the coordinates to vary.
Let $h_x=v_x-\varphi(u_x)$ and $t_x=t(x)=|h_x|$. By the first
inequality in \eqref{eq:graph} we have
$$
 |t_x-t_y|\le |v_x-v_y|+\epsilon_n |u_x-u_y|\le2|x-y|,
 \qquad
 \rho_\Gamma(x)\le t_x\le2\rho_\Gamma(x).
$$
In fact, the lower bound for $t_x$ follows from $|x-\Phi(u_x)|=t_x$.
For the upper bound, we use the fact that $t$ is $2$-Lipschitz
and vanishes on $\Gamma$. In Section~\ref{model} we will prove that
\begin{equation}\label{eq:graphnorm}
 \|T_{\sigma,t}^\tau f\|_{2,w}\le CG\|f\|_{2,\sigma},
 \qquad (a,b)\in\mathcal I_{R_*},\quad b\le L .
\end{equation}
Here $C$ can depend on the family and the $C_j$.

We next choose the axes of the cubes used for polynomial testing.
In order to apply the induction hypothesis, we require the intersection
of $\Gamma$ with each hyperplane containing a face of the cube
to have dimension $d-1$. To see how to choose these axes, let
$e=(e_1,0)$ be the first horizontal unit vector. In the coordinates
$(u,v)$ we choose an orthogonal matrix whose first column is
$n^{-1/2}(1,\ldots,1)^T$. Then its rows $\nu_1,\ldots,\nu_n$ form
an orthonormal basis and $\nu_i\cdot e=1/\sqrt n$. We call a cube
with sides parallel to these vectors a transverse cube.
For any face hyperplane $F=\{x:\nu_i\cdot x=c\}$, by
\eqref{eq:graph} we have
$$
 \frac{d}{ds}\big(\nu_i\cdot\Phi(u+se_1)-c\big)
       \ge n^{-1/2}-\epsilon_n\ge(2\sqrt n)^{-1}.
$$
It follows that $s\mapsto\nu_i\cdot\Phi(u+se_1)-c$ is strictly
increasing with limits $-\infty$ and $+\infty$. Hence for each
fixed choice of the other $d-1$ coordinates there is a unique
zero. By the implicit function theorem, $\dim(\Gamma\cap F)=d-1$.
Moreover, taking $u=u_x$ and denoting the zero by $s_0$, we
obtain from the mean value theorem
$$
 |s_0|\le2\sqrt n\,|\nu_i\cdot\Phi(u_x)-c|
       \le2\sqrt n\big(t_x+\dist(x,F)\big).
$$
Since $\Phi$ is $2$-Lipschitz,
\begin{equation}\label{eq:face}
 \dist(x,\Gamma\cap F)\le t_x+2|s_0|
 \le C_n\big(t_x+\dist(x,F)\big).
\end{equation}
In \eqref{eq:face} we may take $C_n=1+4\sqrt n$. Let
$M_n=4C_n+8$ and $c_n=1/(4C_n)$. We now choose $\theta$ to be
the largest dyadic number such that
$$
 0<\theta\le\min\{2^{-14},(32M_n)^{-1},c_n/(400n)\}.
$$
With this choice we have $2M_n\theta<1/8$, $200n\theta<c_n$
and $32\theta\le1/8$. In particular, we use the same $\theta$
for every $d$, including the case $d=0$.

\subsection{Polynomial tests on a graph}

We note that the axes of the transverse cube $D$ in the following
lemma may differ from those used in defining $\cT_0$ and $\cT_0^*$.
We include the intersections of the face hyperplanes of $D$ with
the graph in the set to which we apply \eqref{eq:ind}. This will
allow us to test on indicators of cubes in the original axes.

\begin{lemma}\label{signed}
Let $1\le d<n$. Suppose that Proposition~\ref{ind} holds for every
fixed semialgebraic family of nonempty closed sets of dimension
at most $d-1$ and every ratio bound.
For every $R_*\ge2$, every transverse cube $D$, every real polynomial
$q$ of degree at most $n$ in $d$ variables and every
$\tau\in\mathcal I_{R_*}$,
\begin{equation}\label{eq:maskedtest}
 \|T_{\sigma,t}^\tau(q(u)\one_D)\|_{2,w}
 \le CG\|q(u)\one_D\|_{2,\sigma}.
\end{equation}
The same estimate holds with $w$ and $\sigma$ interchanged.
For $d<n$, the constant $C$ may depend on the fixed semialgebraic
family of graphs and is independent of the graph parameters, the
choice of coordinates, $D,q,a,b,R_*,z$ and $L$. We need only
the estimate for the first derivative in \eqref{eq:graph}.

Under the induction hypothesis for dimension $n-1$, both estimates
also hold for $d=n$ with $\Phi$ the identity, $t=0$ and $D$ in the
original axes. In this case $C$ depends only on $n,\chi,C_W$.
\end{lemma}
\begin{proof}
\proofstep{Step 1. The set of dimension at most $d-1$.}
We may assume that $q\not\equiv0$. To apply the induction hypothesis
we first consider the zeros of $q$ and of its nonzero first partial
derivatives. Let
$$
 V=\{u:q(u)=0\}\cup
      \bigcup_{i:\,\partial_iq\not\equiv0}\{u:\partial_iq(u)=0\}.
$$
Denote by $\mathcal F(D)$ the family of $2n$ hyperplanes containing
the faces of $D$. We set
$$
 \mathcal V=\Phi(V)\cup\bigcup_{F\in\mathcal F(D)}(\Gamma\cap F),
 \qquad s(x)=\dist(x,\mathcal V).
$$
We first verify that $\mathcal V$ satisfies the hypotheses of
Proposition~\ref{ind} in dimension $d-1$. The set $V$ is the zero
set of the product of the nonzero polynomials in its definition
and hence has empty interior. Since a $d$-dimensional cell in $\R^d$
is open, it follows that $\dim V\le d-1$ whenever $V$ is nonempty.
Moreover, $\Phi(V)$ is closed by the continuity of $\varphi$ and
the closedness of $V$. The horizontal projection is a semialgebraic
bijection from $\Phi(V)$ onto $V$ with inverse $\Phi$. Applying
\cite[4.7(2)]{DM} to both maps, we obtain $\dim\Phi(V)=\dim V$
for $V\ne\varnothing$. As we have seen above, the intersections
with the face hyperplanes are closed and have dimension $d-1$.
Thus $\mathcal V$ is nonempty and closed and $\dim \mathcal V\le d-1$.

To see that the sets $\mathcal V$ form a fixed semialgebraic family, we
take as parameters the polynomial coefficients, graph parameters,
orthogonal matrices, cube centers and side lengths. For $d<n$
we impose the slope bound in \eqref{eq:graph} and require
$\nu_i\cdot e=1/\sqrt n$ for every $i$. These conditions are
semialgebraic since the first derivatives of the graph functions
are semialgebraic. Also, $\partial_iq\equiv0$ amounts to finitely
many equalities among the coefficients. The assertion follows
by projection and finite union.

From $\mathcal V\subseteq\Gamma$, \eqref{eq:face} and the inequality
$|x-\Phi(u)|\le t_x+2|u_x-u|$, respectively, we deduce that
\begin{equation}\label{eq:separation}
 t_x\le 2s(x),\quad
 s(x)\le C_n(t_x+\min_F\dist(x,F)),\quad
 s(x)\le t_x+2\dist(u_x,V).
\end{equation}
Here we set $\dist(u,\varnothing)=\infty$.
In the case $d=n$ we take $\mathcal V=V\cup\bigcup_F F$. Each $F$ has
dimension $n-1$, and \eqref{eq:separation} holds with $t_x=0$.
The following argument also applies in this case.

For $f=q(u)\one_D$, we write
$$
 T_{\sigma,t}^\tau f(x)
 =T_{\sigma,s}^\tau f(x)+
    \int_D (m_t(x,y)-m_s(x,y))\mathcal K_\tau(x,y)f(y)\,d\sigma(y).
$$
Applying \eqref{eq:ind} to $\mathcal V$, we obtain
$\|T_{\sigma,s}^\tau f\|_{2,w}\le CG\|f\|_{2,\sigma}$ for all
$\tau\in\mathcal I_{R_*}$. It remains to estimate the integral
involving the difference of the two cutoffs.

\proofstep{Step 2. Reduction to cubes in the original axes.}
We consider two cases. Suppose first that $s(x)\le M_n t_x$.
When $t_x=0$, both cutoffs equal one for $r>0$. Otherwise, by
\eqref{eq:separation} we have $t_x/2\le s(x)\le M_n t_x$, so the
difference vanishes unless $\theta t_x/2\le r\le2M_n\theta t_x$.
Since $2M_n\theta<1/8$, applying \eqref{eq:variable} with the
function $t$ gives the bound $C\A\|f\|_{2,\sigma}$ for this part.

Suppose next that $s(x)>M_n t_x$. It follows from \eqref{eq:separation}
that
$$
 \min_F\dist(x,F)\ge (C_n^{-1}-M_n^{-1})s(x),\qquad
 \dist(u_x,V)\ge \tfrac12(1-M_n^{-1})s(x).
$$
In particular
\begin{equation}\label{eq:interior}
 \min_F\dist(x,F)\ge c_n s(x),\qquad
 \dist(u_x,V)\ge c_n s(x).
\end{equation}
We write $m_t-m_s=(1-m_s)-(1-m_t)$. Both terms vanish when
$r\ge2\theta s(x)$. If $x\notin D$ and $y\in D$, then the segment
joining $x$ and $y$ meets a face hyperplane. By \eqref{eq:interior}
we have $r\ge c_ns(x)$, so both integrals vanish.

We now estimate the two terms separately. Fix $\rho=s$ or $t$.
Since $1-m_\rho$ vanishes when $\rho(x)=0$, we may restrict
ourselves to $\rho(x)>0$. For each dyadic $l>0$, we partition
$\R^n$ into the half-open cubes $z+\theta l(m+[0,1)^n)$,
$m\in\mathbb Z^n$, in the original testing axes. We consider
those cubes which meet the set
$$
 \{x\in D:s(x)>M_n t_x,\ l\le\rho(x)<2l\}.
$$
For each such cube let $A$ be the concentric closed cube of
side length $15\theta l$. With $\mathbf e=(1,\ldots,1)$ we have
$$
 A=z+\theta l(m-7\mathbf e+[0,15]^n)\in\mathcal Q_z
$$
since $\theta l$ is dyadic. Denote by $E_A$ the intersection
of the above set with the corresponding half-open cube. For
fixed $\rho$, the sets $E_A$ are pairwise disjoint. For every
$x\in E_A$, by the choice of $A$ we have
$$
 B(x,4\theta l)\subset A,\quad
 \sup_{y\in A}|y-x|\le9\sqrt n\,\theta l,\quad
 \sup_{y\in10\sqrt n\,A}|y-x|\le(80n+\sqrt n/2)\theta l .
$$
Since $l\le s(x)$ and $200n\theta<c_n$, we deduce from
\eqref{eq:interior} that $A\subset D$ and that the projection of
$10\sqrt n\,A$ onto the $u$ coordinates is disjoint from $V$.

We also need to estimate the overlap of the cubes $A$. For $y\in A$
we have $|\rho(y)-\rho(x)|\le18\sqrt n\,\theta l\le l/2$, since
$\rho$ is $2$-Lipschitz. Hence $\rho(y)/3\le l\le2\rho(y)$.
For each fixed $y$ there are at most three such dyadic lengths.
For each of these lengths the centers are spaced $\theta l$ apart
in each coordinate. It follows that
$$
 \sum_A\one_A\le 3\cdot17^n\one_D .
$$
This bound holds also on all faces of the closed cubes $A$.

\proofstep{Step 3. Comparison with the minimum of the polynomial.}
To apply the indicator testing condition on $A$, we first show that
\begin{equation}\label{eq:flatq}
 \sup_A|q(u)|+\ell(A)\sup_A|\nabla q(u)|\le C_n'\inf_A|q(u)|.
\end{equation}
Let $\pi$ be the horizontal projection. Choose $u_*\in\pi A$
where $|q|$ attains its minimum. By Step~2, $q$ and each of its
nonzero first partial derivatives have constant signs on
$\pi(10\sqrt n\,A)$. Thus for each $i$ we can choose
$\varepsilon_i\in\{-1,1\}$ so that $|q|$ is nonincreasing in
the direction $\varepsilon_i e_i$ there. Put
$$
 P(z)=q\big(u_*+\ell(A)\,(\varepsilon_1 z_1,\ldots,\varepsilon_d z_d)\big).
$$
For $z\in[0,1]^d$ the argument of $q$ is within
$3\sqrt n\,\ell(A)/2$ of $\pi c_A$. The ball of this radius
about $\pi c_A$ lies in $\pi(10\sqrt n\,A)$. Moving in the
chosen directions one coordinate at a time gives
$\sup_{[0,1]^d}|P|\le |q(u_*)|$. By equivalence of norms on
the space of polynomials of degree at most $n$,
$$
 \sup_{|z|\le\sqrt n}|P(z)|+\sup_{|z|\le\sqrt n}|\nabla P(z)|
 \le C_n'\sup_{[0,1]^d}|P|.
$$
Since $\operatorname{diam}(\pi A)\le\sqrt n\,\ell(A)$, this proves
\eqref{eq:flatq}. In particular,
$$
 \big(\sup_A|q|+\ell(A)\sup_A|\nabla q|\big)\sqrt{\sigma(A)}
 \le C_n' |q(u_*)|\sqrt{\sigma(A)}
 \le C_n'\|q(u)\one_A\|_{2,\sigma}.
$$

\proofstep{Step 4. The local indicator test.}
Recall from Step~2 that for $x\in E_A$ only those $y$ in
$B(x,4\theta l)\subset A\subset D$ contribute to the integral
involving $1-m_\rho$. Thus we can write
$$
 \int_A (1-m_\rho)\mathcal K_\tau(x,y)f(y)\,d\sigma(y)
  = T_\sigma^\tau(q(u)\one_A)(x)
       -T_{\sigma,\rho}^\tau(q(u)\one_A)(x).
$$
We first estimate the second term. In this integral we have
$\theta l\le r\le16\sqrt n\,\theta l$. Covering this interval by
the annuli with inner radii $2^j\theta l$,
$0\le j\le\lceil\log_2(16\sqrt n)\rceil$, we obtain from
\eqref{eq:ann} that
$$
 \|\one_{E_A}T_{\sigma,\rho}^\tau(q(u)\one_A)\|_{2,w}
 \le C\A\|q(u)\one_A\|_{2,\sigma}.
$$
To use the indicator test in the first term, we further write
$$
 T_\sigma^\tau(q(u)\one_A)(x)
 =q(u_x)T_\sigma^\tau\one_A(x)
   +\int_A \mathcal K_\tau(x,y)\big(q(u_y)-q(u_x)\big)\,d\sigma(y).
$$
Since $E_A\subset A^\sharp$, $A\in\mathcal Q_z$ and $\tau\in\mathcal I_{R_*}$,
the $L^2(w)$ norm of the first term on $E_A$ is bounded by
$\cT_0\sup_A|q|\sqrt{\sigma(A)}$. To estimate the integral, let
$r_j=2^{-j}\sqrt n\,\ell(A)$, $j\ge0$. For $x\in E_A$, $y\in A$
and $r_j/2<r\le r_j$, the segment joining $u_x$ and $u_y$ lies in
$\pi A$. By the mean value theorem and \eqref{eq:flatq}, we have
$$
 |q(u_y)-q(u_x)|\le r_j\sup_{\pi A}|\nabla q|
 \le \sqrt n\,C_n' 2^{-j}|q(u_*)|.
$$
Consequently the integral over
this range is bounded in absolute value by
$$
 C2^{-j}|q(u_*)|\big(A_{r_j/2}\one_A(x)+A_{r_j}\one_A(x)\big).
$$
Here we include the second annulus to account for the sphere $r=r_j$.
By \eqref{eq:ann} the $L^2(w)$ norm is at most
$C\A2^{-j}|q(u_*)|\sqrt{\sigma(A)}$. Summing over $j$ and using
the last estimate in Step~3, we deduce that
$$
 \|\one_{E_A}(T_\sigma^\tau-T_{\sigma,\rho}^\tau) f\|_{2,w}
 \le CG\|q(u)\one_A\|_{2,\sigma}.
$$
By Step~2 the sets $E_A$ are disjoint and the cubes $A$ have
bounded overlap. Hence, squaring and summing over $A$, we obtain
$$
 \sum_A\|\one_{E_A}(T_\sigma^\tau-T_{\sigma,\rho}^\tau) f\|_{2,w}^2
 \le CG^2\int_D |q(u_y)|^2\sum_A\one_A(y)\,d\sigma(y)
 \le CG^2\|f\|_{2,\sigma}^2 .
$$
Combining these estimates for $\rho=s,t$ with the estimate on
$s\le M_n t$ in Step~2 and the one in Step~1 proves \eqref{eq:maskedtest}.
Interchanging $\sigma$ and $w$, we apply \eqref{eq:ind} in
Step~1 and use $\cT_0^*$ in Step~4. The other estimates
involve only $\A$ and the geometry of the cubes. In both directions
the constants are independent of the ratio bound $R_*$ and of $z$.
\end{proof}

\subsection{A positive estimate near a graph}\label{pos}

In Section~\ref{model} we will replace $x-y$ in the Riesz kernel
by $\Phi(u_x)-\Phi(u_y)$. We first estimate
the resulting error. Let $\Phi(u)=(u,\varphi(u))$ be a graph as in
Section~\ref{sec:dimension}, with $1\le d<n$. We keep the transverse
axes chosen there. After applying Lemma~\ref{signed} we need only
the bounds
$\|D\varphi\|_\infty\le1/2$ and $\|D^2\varphi\|_\infty\le C_2/L$.
Fix $\tau=(a,b)\in\mathcal I_{R_*}$ with $b\le L$. Since
$L^{1-j}\le b^{1-j}$ for $j\ge2$, we may replace $L$ by $b$
in the derivative estimates. Set
$$
 \alpha=a/2,\qquad R_0=24\sqrt n\,b,\qquad
 \tau'=(a/4,2R_0).
$$
We first note that for any transverse cube $D$, we have
$$
 \|T_{\sigma,t}^{\tau'}\one_D\|_{2,w}\le CG\sqrt{\sigma(D)},\qquad
 \|T_{w,t}^{\tau'}\one_D\|_{2,\sigma}\le CG\sqrt{w(D)}.
$$
In fact, by taking $q=1$ in Lemma~\ref{signed} we obtain the first
estimate for the original radii $(a,b)$. Since $2R_0=48\sqrt n\,b$,
applying \eqref{eq:increase} with $F=48\sqrt n$ and keeping the same
factor $m_t$, we have
$$
 \|(T_{\sigma,t}^{\tau'}-T_{\sigma,t}^{\tau})\one_D\|_{2,w}
 \le C_n \A\sqrt{\sigma(D)} .
$$
This gives the bound $CG(R_*)\sqrt{\sigma(D)}$ for the test at $\tau'$
even if $\tau'\notin\mathcal I_{R_*}$. Interchanging the measures,
we obtain the second estimate. We note that in both operators
$m_t(x,y)$ depends on $r$ and $t_x$, and in both estimates we use
Proposition~\ref{ind} only in dimensions at most $d-1$.

Recall that $x=(u_x,v_x)$, $h_x=v_x-\varphi(u_x)$, $t_x=|h_x|$
and $r=|x-y|$. Let $T_{xy}=\max(t_x,t_y)$. By the estimate for
the first derivative of $\varphi$ we have
$$
 |t_x-t_y|\le |h_x-h_y|\le |v_x-v_y|+\tfrac12|u_x-u_y|\le\tfrac32r.
$$
We use $\Lambda(x,y)=\max(\lambda(x),\lambda(y))$ and fix
$c'=1/2048$. For $c,\kappa,R>0$ let
$$
 \Omega(c,\kappa,R)
 =\{(x,y):\alpha\le r\le R,\ r\ge cT_{xy},\
                             r\ge\kappa\Lambda(x,y)\}.
$$
For $x\ne y$ put
$$
 P_{c,R}^{\kappa}(x,y)=\frac{t_x+t_y}{r^{n+1}}\,
       \one_{\Omega(c,\kappa,R)}(x,y),\qquad
 P_{c,R}^{\kappa}(x,x)=0.
$$
For a kernel $F$ we write $F(f\sigma)(x)=\int_{\R^n} F(x,y)f(y)\,d\sigma(y)$.

\begin{proposition}\label{prop:positive}
For every $0<c<1$, put $P=P_{c,3b}^{c'}$. Then
\begin{equation}\label{eq:positivestrong}
 \|P(f\sigma)\|_{2,w}\le C_cG\|f\|_{2,\sigma}.
\end{equation}
The constant may also depend on $n,C_2,\theta$ and the constant
in \eqref{eq:maskedtest}. It is independent of $L,a,b,R_*$ and $z$.
\end{proposition}

We prove Proposition~\ref{prop:positive} in several steps.
For indicators we first estimate the term with numerator $t_y$
by using the two tails. We then consider the normal component of
the Riesz transform to obtain the local testing conditions for
the kernel with numerator $t_x+t_y$. For general functions we
change the measure $\sigma$ to $t^2\sigma$ and prove the two testing
conditions for a positive dyadic operator. To exclude the diagonal,
we write the bilinear form of this operator as a sum over pairs
of distinct children of dyadic cubes.

\step{An estimate on indicators}
For every $\kappa>0$ and every bounded measurable set $E$ we have
\begin{equation}\label{eq:sourceheight}
 \left\|\int_{E\cap\{r>0,\ r\ge\kappa T_{xy}\}}
        \frac{t_y}{r^{n+1}}\,d\sigma(y)\right\|_{2,w}
 \le C_{n,\kappa}\A\sqrt{\sigma(E)} .
\end{equation}
To prove \eqref{eq:sourceheight}, let $b_{xy}=|u_x-u_y|+t_x+t_y$.
By the Lipschitz estimate for $\varphi$ and the restriction on $r$
in \eqref{eq:sourceheight}, we have
$$
 r\le|\Phi(u_x)-\Phi(u_y)|+t_x+t_y
 \le\tfrac32 b_{xy},\qquad b_{xy}\le(1+2/\kappa)r.
$$
For each half-open dyadic cube $I$ in $\R^d$ let
$$
 C_I=\{x:u_x\in I,\ t_x\le\ell(I)\}.
$$
Observe that $C_J\subseteq C_I$ if $J\subseteq I$, and that
$C_J$ and $C_I$ are disjoint if $J$ and $I$ are disjoint. Thus,
when we square a sum of multiples of $\one_{C_I}$, we need only
consider pairs of cubes with one contained in the other.

For the moment we restrict the integral to $\alpha_0\le b_{xy}\le\beta$,
where $0<\alpha_0<\beta<\infty$. We consider the dyadic lengths in
$[2\alpha_0,4\beta]$ and translate the grid uniformly modulo the
largest of these lengths. Then the translation is uniform modulo
each smaller length in this range. Denote by $\mathbb E$ the
average over the translations. For a fixed pair in the above region,
choose $s$ dyadic with $2b_{xy}\le s<4b_{xy}$. The probability
that $u_x,u_y$ belong to the same cube of side length $s$ is
$$
 \prod_{i=1}^d\left(1-\frac{|(u_x-u_y)_i|}{s}\right)\ge 2^{-d}.
$$
Indeed, in the $i$th coordinate, the translations separating the
two points form an interval of length $|(u_x-u_y)_i|$ modulo $s$,
up to its endpoints. Since both heights are at most $s$, it
follows that for $x\ne y$,
$$
 \frac{t_y}{r^{n+1}}\one_{\{r\ge\kappa T_{xy},\,\alpha_0\le b_{xy}\le\beta\}}
 \le C_{n,\kappa}\,\mathbb E
 \sum_I\frac{t_y}{\ell(I)^{n+1}}\one_{C_I}(x)\one_{C_I}(y).
$$
Here we used $s<4b_{xy}\le4(1+2/\kappa)r$. We set both kernels
to zero when $x=y$.

We now fix a translation and decompose $E\cap C_I$ according to
the size of $t_y$ relative to $\ell(I)$. For $k\ge0$ let
$$
 E_{I,k}=E\cap C_I\cap\{2^{-k-1}\ell(I)<t_y\le2^{-k}\ell(I)\},
 \qquad
 m_I=\sigma(E_{I,k}),\quad m_I(x)=\sigma(E_{I,k}\setminus\{x\}).
$$
Here we omit $k$ in the notation for $m_I$ and $m_I(x)$. For each
fixed $k$ and $t_y>0$ there is at most one dyadic length satisfying
$2^kt_y\le\ell(I)<2^{k+1}t_y$. Hence $\sum_I m_I\le\sigma(E)$.
Since the integrand vanishes for $t_y=0$, the integral of the
dyadic sum over $y\in E$ is bounded by $\sum_{k\ge0}V_k(x)$, where
$$
 V_k(x)=2^{-k}\sum_I\frac{m_I(x)}{\ell(I)^n}\one_{C_I}(x).
$$
To estimate $V_k$, observe that for $x\in C_J$ we have
$|x-\Phi(c_J)|\le (1+3\sqrt d/4)\ell(J)$. Hence $C_J$ is contained
in a cube $Q_J$ of side length $C_n\ell(J)$. By \eqref{eq:off},
$$
 \int_{C_J}m_J(x)\,dw(x)
 =\int_{C_J}\int_{E_{J,k}}\one_{\{x\ne y\}}\,d\sigma(y)\,dw(x)
 \le \cM(Q_J)\le C\A^2\ell(J)^{2n}.
$$
For $J\subseteq I$ we use $m_I(x)m_J(x)\le m_I m_J(x)$.
We keep $m_J(x)$ for the smaller cube since the preceding estimate
excludes the diagonal even at a common atom. Expanding the square
and summing first over $J\subseteq I$, we obtain
\begin{align*}
 \|V_k\|_{2,w}^2
 &\le 2^{1-2k}\sum_I\frac{m_I}{\ell(I)^n}
      \sum_{J\subseteq I}\frac{1}{\ell(J)^n}\int_{C_J}m_J(x)\,dw(x)\\
 &\le C2^{-2k}\A^2\sum_I\frac{m_I}{\ell(I)^n}
                     \sum_{J\subseteq I}\ell(J)^n
 \le C2^{-2k}\A^2\sigma(E).
\end{align*}
To see the last inequality we sum over all dyadic subcubes of $I$
in $\R^d$, including $I$ itself. Since $d<n$, we have
$$
 \sum_{j\ge0}2^{dj}(2^{-j}\ell(I))^n
 =\ell(I)^n\sum_{j\ge0}2^{(d-n)j}\le2\ell(I)^n.
$$
By Minkowski's inequality,
$\|\mathbb E\sum_kV_k\|_{2,w}\le\sum_k\mathbb E\|V_k\|_{2,w}
\le C\A\sqrt{\sigma(E)}$.
The constant is independent of $\alpha_0,\beta$. Letting
$\alpha_0\downarrow0$ and $\beta\uparrow\infty$ in the restricted
integral, we obtain \eqref{eq:sourceheight} by monotone convergence.

\step{The normal component}
Let $D$ be a transverse cube and $c_0=1/16$. We claim that
\begin{equation}\label{eq:normaltest}
 \|\one_D P_{c_0,R_0}^{1/64}(\one_D\sigma)\|_{2,w}
 \le CG\sqrt{\sigma(D)} .
\end{equation}
To estimate the term with numerator $t_x$, we use a vector normal
to the graph at $\Phi(u_x)$. Let $e_x=h_x/t_x$ for $t_x>0$ and
$e_x=0$ for $t_x=0$. Set $N_x=(-D\varphi(u_x)^Te_x,e_x)$.
Then $|N_x|\le2$, $N_x\cdot(0,h_x)=t_x$ and
$N_x\cdot D\Phi(u_x)\zeta=0$ for every $\zeta\in\R^d$.
Thus the linear term in the Taylor expansion of $\Phi$ at $u_x$
vanishes upon taking the inner product with $N_x$. By Taylor's
formula we have
\begin{align*}
 N_x\cdot(x-y)
 &=t_x-e_x\cdot h_y
   +e_x\cdot\big(\varphi(u_x)-\varphi(u_y)
                   -D\varphi(u_x)(u_x-u_y)\big)\\
 &\ge t_x-t_y-\frac{C_2}{2L}|u_x-u_y|^2.
\end{align*}
Hence for $x\ne y$,
$$
 \frac{t_x+t_y}{r^{n+1}}
 \le N_x\cdot\frac{x-y}{r^{n+1}}
      +\frac{2t_y}{r^{n+1}}+\frac{C_2}{2L r^{n-1}}.
$$
Multiplying both sides by
$\omega(x,y)=W(x,y)m_t(x,y)\chi(4r/a)\chi(2R_0/r)$, we integrate
over $y\in D\setminus\{x\}$. The integral on the left is nonnegative.
For the first term on the right we obtain
$N_x\cdot T_{\sigma,t}^{\tau'}\one_D(x)$. By the estimates at the
beginning of Section~\ref{pos}, its $L^2(w|_D)$ norm is bounded by
$2CG\sqrt{\sigma(D)}$. To estimate the second integral, observe
that on $\{\omega>0\}$ we have
$$
 t_x\le\theta^{-1}r,\qquad
 t_y\le t_x+\tfrac32r\le(\theta^{-1}+\tfrac32)r .
$$
Hence by \eqref{eq:sourceheight} with $E=D$ and
$\kappa=(\theta^{-1}+3/2)^{-1}$, the norm of the second integral
is bounded by $C\A\sqrt{\sigma(D)}$. For the last integral let
$s_j=2^{-j}R_0$ for $j\ge0$. Since $r<2R_0$ on $\{\omega>0\}$, we have
$$
 \left\|\int_{D\setminus\{x\}}\frac{\omega(x,y)}{Lr^{n-1}}\,d\sigma(y)
 \right\|_{2,w}
 \le \sum_{j\ge0}\frac{s_j}{L}\|A_{s_j}\one_D\|_{2,w}
 \le C\A\sqrt{\sigma(D)}\frac{2R_0}{L}
$$
by \eqref{eq:ann}. Here $R_0/L\le24\sqrt n$.

On the other hand, for $(x,y)\in\Omega(c_0,1/64,R_0)$, we have
$4r/a\ge2$ and $2R_0/r\ge2$. Moreover, $m_t=1$ since
$2\theta<c_0$, and $W(x,y)=1$ since $r\ge\Lambda(x,y)/64$.
Consequently $\omega=1$ on the whole support of $P_{c_0,R_0}^{1/64}$.
By positivity, the three estimates above imply \eqref{eq:normaltest}.
Interchanging $\sigma$ and $w$ and using the same normal vector
$N_x$, we obtain the corresponding estimate for the other measure.

We point out that both testing conditions also hold on half-open
transverse cubes. In fact, in the transverse coordinates let
$D=\prod_i[\alpha_i,\beta_i)$ and
$D_\varepsilon=\prod_i[\alpha_i-\varepsilon,\beta_i-\varepsilon]$.
Then $\one_{D_\varepsilon}\to\one_D$ at every point, including the
corners. By local finiteness the two masses converge as well.
Applying Fatou's lemma first to the inner integral and then to
the squared norm gives both estimates on $D$.

\step{A positive dyadic operator}
To prove \eqref{eq:positivestrong}, it suffices to estimate the
term with numerator $t_y$ for both orders of the measures.
The estimate for the term with $t_x$ then follows by duality.
For this purpose we introduce the measure
$d\eta(y)=t_y^2\,d\sigma(y)$, which is locally finite since $t$
is continuous. Set $\Omega=\Omega(c,c',3b)$ and
$\Omega_x=\{y:(x,y)\in\Omega\}$. Taking $f/t=0$ on $\{t=0\}$,
we have
\begin{align*}
 \int_{\Omega_x}\frac{t_y f(y)}{r^{n+1}}\,d\sigma(y)
 &=\int_{\Omega_x}\frac{(f/t)(y)}{r^{n+1}}\,d\eta(y),\\
 \|f/t\|_{2,\eta}^2&=\int_{\{t>0\}}|f|^2\,d\sigma\le\|f\|_{2,\sigma}^2.
\end{align*}
Thus we need to estimate the integral operator on the right from
$L^2(\eta)$ to $L^2(w)$. By positivity we may assume that all
functions under consideration are nonnegative.

\proofstep{Step 1. Reduction to dyadic cubes.}
Recall that $\alpha=a/2$. In the transverse coordinates we consider
a translated grid of half-open dyadic cubes in $\R^n$ with side
lengths in $[4\alpha,24b]$. We call the cubes of the largest such
length the top cubes. We retain a cube $D$ in this range if
$$
 \inf_D t\le c^{-1}\ell(D),\qquad \inf_D\lambda\le(c')^{-1}\ell(D).
$$
Since $t$ and $\lambda$ are Lipschitz, the two infima depend
continuously on the translation. Moreover, for each retained cube
we have
$$
 \sup_D t\le C_1\ell(D),\quad \sup_D\lambda\le C_3\ell(D),
 \quad C_1=c^{-1}+\tfrac32\sqrt n,\quad C_3=(c')^{-1}+\sqrt n .
$$
Write $\mathcal L v(x)=\int_{\R^n}\mathcal L(x,y)v(y)\,d\eta(y)$, where
$$
 \mathcal L(x,y)=\one_{\{x\ne y\}}\sum_{D\ {\rm retained}}
              \ell(D)^{-n-1}\one_D(x)\one_D(y).
$$
To compare the kernels, fix $(x,y)\in\Omega$ and choose a dyadic
length $s\in[4r,8r)$. Then $s\in[4\alpha,24b]$. Translating the grid
uniformly modulo the largest length, we see that the probability
that $x,y$ belong to the same cube $D$ of side length $s$ is at
least $(1-r/s)^n\ge(3/4)^n$. This cube is retained since
$\inf_D t\le t_x\le c^{-1}r\le c^{-1}s$ and
$\inf_D\lambda\le\lambda(x)\le(c')^{-1}r\le(c')^{-1}s$.
Consequently,
$$
 \one_{\Omega}(x,y)r^{-n-1}
 \le 8^{n+1}(4/3)^n\,\mathbb E\mathcal L(x,y)\quad(x\ne y).
$$
It remains to show that $\|\mathcal L v\|_{2,w}\le C_cG\|v\|_{2,\eta}$
with a constant independent of the grid and the two radii. Indeed,
we can then integrate against any nonnegative $g\in L^2(w)$ and
average over the translations for the same range of distances.

\proofstep{Step 2. The test for the adjoint.}
Denote by $\mathcal L_J$ the sum over the retained cubes $D\subseteq J$
and let $\mathcal L_J^*g(y)=\int_J\mathcal L_J(x,y)g(x)\,dw(x)$.
We first show that for every dyadic subcube $J$ of a top cube,
including the top cube itself,
\begin{equation}\label{eq:dyadicadj}
 \|\mathcal L_J^*\one_J\|_{2,\eta}\le C_cG\sqrt{w(J)} .
\end{equation}
If $\ell(J)$ is below the range of lengths, then $\mathcal L_J=0$.
Observe that for any retained cube $D$ containing both $x$ and $y$,
we have $r\le\sqrt n\,\ell(D)\le R_0$, $T_{xy}\le C_1\ell(D)$ and
$\Lambda(x,y)\le C_3\ell(D)$. Since there is at most one such cube
of each side length, summing $s^{-n-1}$ over the dyadic lengths
$s\ge\max(r/\sqrt n,T_{xy}/C_1,\Lambda(x,y)/C_3)$ gives
$$
 \mathcal L_J(x,y)\le\mathcal L(x,y)\le
 \frac{C_c\one_{\{0<r\le R_0\}}}
      {\max(r,T_{xy},\Lambda(x,y))^{n+1}}
 \qquad(x\ne y).
$$
Since $\|v\|_{2,\eta}=\|tv\|_{2,\sigma}$, it suffices to estimate
$t_y\mathcal L_J^*\one_J(y)$ in $L^2(\sigma)$. We first consider
the integral over $0<r<\alpha$. Although $r$ may be arbitrarily
small, each cube in $\mathcal L_J$ has side length at least
$4\alpha$. Thus
$$
 t_y\mathcal L_J(x,y)\le C_1
    \sum_{s\ge4\alpha,\ s\ {\rm dyadic}}s^{-n}
 \le C_c\alpha^{-n}.
$$
Put $s_k=2^{-k}\alpha$ for $k\ge1$. By \eqref{eq:ann} with the
measures interchanged,
$$
 \left\|t_y\int_{J\cap\{0<r<\alpha\}}\mathcal L_J(x,y)\,dw(x)
       \right\|_{2,\sigma}
 \le C_c \A\sqrt{w(J)}\sum_{k\ge1}(s_k/\alpha)^n
 \le C_c \A\sqrt{w(J)}.
$$
Next, for $\Omega_0=\Omega(c_0,1/64,R_0)$ the above kernel bound gives
$$
 t_y\int_J \one_{\Omega_0}(x,y)\mathcal L_J(x,y)\,dw(x)
 \le C_c\one_J(y)P_{c_0,R_0}^{1/64}(\one_Jw)(y).
$$
By \eqref{eq:normaltest} with $\sigma,w$ interchanged, its
$L^2(\sigma)$ norm is at most $C_cG\sqrt{w(J)}$.

It remains to consider the pairs with $\alpha\le r\le R_0$ for which
either $r<c_0T_{xy}$ or $r<\Lambda(x,y)/64$. We treat the two
cases together. Take $(h,\beta)$ to be $(t,1/16)$ or
$(\lambda,1/64)$ and let $M_h=\max(h(x),h(y))$. For
$0<r<\beta M_h$, by the Lipschitz bound for $h$ and the estimate
for $\mathcal L(x,y)$, we have
$$
 \min(h(x),h(y))\ge M_h-\tfrac32r\ge(29/32)M_h,\qquad
 t_y\mathcal L(x,y)\le C_c M_h^{-n}.
$$
For $j\in\mathbb Z$ put $E_j=\{2^j\le h<2^{j+1}\}$ and
$E'_j=E_{j-1}\cup E_j\cup E_{j+1}$. If $y\in E_j$, then
$x\in E'_j$, $r<(2/29)2^{j+1}<2^j$ and
$t_y\mathcal L(x,y)\le C_c2^{-nj}$. For $k\ge1$ put
$$
 V_{j,k}(y)=\one_{E_j}(y)t_y
 \int_{J\cap\{2^{j-k}\le r<2^{j-k+1},\,r<\beta M_h\}}
                 \mathcal L_J(x,y)\,dw(x).
$$
By \eqref{eq:ann} with the measures interchanged,
$$
 \|V_{j,k}\|_{2,\sigma}
 \le C_c \A2^{-nj}(2^{j-k})^n\sqrt{w(J\cap E'_j)}.
$$
Since the $E_j$ are disjoint and $\sum_j\one_{E'_j}\le3$, it follows that
$$
 \Big\|\sum_{k\ge1}\sum_jV_{j,k}\Big\|_{2,\sigma}
 \le\sum_{k\ge1}\Big(\sum_j\|V_{j,k}\|_{2,\sigma}^2\Big)^{1/2}
 \le C_c \A\sqrt{w(J)}\sum_{k\ge1}2^{-nk}.
$$
Combining these bounds gives \eqref{eq:dyadicadj}.

\proofstep{Step 3. The forward test.}
For the same cubes $J$ we prove
\begin{equation}\label{eq:dyadicfor}
 \|\mathcal L_J\one_J\|_{2,w}\le C_cG\sqrt{\eta(J)} .
\end{equation}
As in the proof of \eqref{eq:sourceheight}, we decompose each
retained cube according to the height. For $k\ge0$ and each
retained $D\subseteq J$ let
$$
 E_{D,k}=D\cap\{2^{-k-1}C_1\ell(D)<t_y\le2^{-k}C_1\ell(D)\},
 \qquad a_D=\eta(E_{D,k}),\quad a_D(x)=\eta(E_{D,k}\setminus\{x\}).
$$
For fixed $k$, the value of $t_y$ determines the dyadic length
of any $D$ with $y\in E_{D,k}$. Hence these sets are pairwise
disjoint as $D$ varies, and $\sum_D a_D\le\eta(J)$. On the other
hand, for fixed $D$ they partition $D\cap\{t>0\}$, a set of full
$\eta$-measure in $D$. By \eqref{eq:off} we obtain
$$
 \int_D a_D(x)\,dw(x)
 =\int_D\int_{E_{D,k}}\one_{\{x\ne y\}}t_y^2\,d\sigma(y)\,dw(x)
 \le 2^{-2k}C_1^2\ell(D)^2 \cM(D)
 \le C_c\A^2 2^{-2k}\ell(D)^{2n+2}.
$$
We write $\mathcal L_J\one_J=\sum_{k\ge0}U_k$, where
$U_k(x)=\sum_{D\subseteq J}\ell(D)^{-n-1}a_D(x)\one_D(x)$
and the sum is over retained cubes. In the expansion of the
square, only nested pairs occur. For $D\subseteq I$ we keep
the diagonal excluded in $a_D(x)$ and bound $a_I(x)$ by $a_I$.
It follows from the preceding estimate that
\begin{align*}
 \|U_k\|_{2,w}^2
 &\le 2\sum_{I\subseteq J}\frac{a_I}{\ell(I)^{n+1}}
       \sum_{D\subseteq I}\frac{1}{\ell(D)^{n+1}}
              \int_D a_D(x)\,dw(x)\\
 &\le C_c \A^2 2^{-2k}\sum_{I\subseteq J}\frac{a_I}{\ell(I)^{n+1}}
                 \sum_{D\subseteq I}\ell(D)^{n+1}
 \le C_c \A^2 2^{-2k}\eta(J).
\end{align*}
Here we sum over cubes in $\R^n$. The exponent $n+1$ gives
$\sum_{j\ge0}2^{nj}(2^{-j}\ell(I))^{n+1}=2\ell(I)^{n+1}$.
Summing the bounds for $\|U_k\|_{2,w}$ over $k$, we obtain
\eqref{eq:dyadicfor}.

\step{The summation with the diagonal deleted}
We now deduce the norm inequality for $\mathcal L$ from the two
testing conditions \eqref{eq:dyadicadj} and \eqref{eq:dyadicfor}.
To exclude the diagonal, we group the pairs of distinct points
in each top cube according to the smallest dyadic cube containing
both points. For a testing cube $J$, we will also need to estimate
the contribution of its strict ancestors to the integral over
$J\times J$.

\proofstep{Step 1. The local forms.}
Let $v\in L^2(\eta)$ and $g\in L^2(w)$ be nonnegative. We extend
the grid to all smaller dyadic lengths. Suppose that $x\ne y$
belong to the same top cube. The dyadic cubes containing both
points are nested and their side lengths are at least $r/\sqrt n$.
Thus there is a smallest such cube $I$. Let $D,C$ be the children
of $I$ containing $y,x$, respectively. Then $D\ne C$. Conversely,
if $y$ and $x$ lie in distinct children of $I$, then $I$ is
the smallest dyadic cube containing both points. Pairs of points
in different top cubes contribute zero. Let
$$
 \alpha_I=\sum_{A\supseteq I,\ A\ {\rm retained}}\ell(A)^{-n-1}.
$$
By Tonelli's theorem,
\begin{equation}\label{eq:distinct}
 \langle\mathcal L v,g\rangle_w
 =\sum_I\alpha_I\sum_{\substack{D,C\in\ch(I)\\D\ne C}}
             \int_D v\,d\eta\int_C g\,dw .
\end{equation}
We note that in the definition of $\alpha_I$ we use only the
original range of lengths, whereas in \eqref{eq:distinct} we sum
over each top cube and all its descendants, including those below
this range.

For a dyadic cube $J$ contained in a top cube, denote by
$\Lambda_J(v,g)$ the sum in \eqref{eq:distinct} over $I\subseteq J$.
If $x\ne y$, the smallest common cube is contained in $J$ if and
only if $x,y\in J$. Separating the contributions of the strict
ancestors of $J$, we obtain
\begin{align*}
 \Lambda_J(v,g)
 &=\langle\mathcal L_J v,g\rangle_w
    +\iint_{J\times J} K_J(x,y)v(y)g(x)\,d\eta(y)\,dw(x),\\
 K_J(x,y)
 &=\one_J(x)\one_J(y)\one_{\{x\ne y\}}
          \sum_{A\supsetneq J,\ A\ {\rm retained}}\ell(A)^{-n-1}.
\end{align*}
If no strict ancestor of $J$ is retained, then $K_J=0$. Otherwise
let $s_J^+$ be the smallest side length in the last sum. The sum
is at most $(s_J^+)^{-n-1}/(1-2^{-n-1})$, and $t_y\le C_1s_J^+$ on $J$.
Hence by \eqref{eq:off},
\begin{align*}
 \|K_J\|_{L^2(w\times\eta)}^2
 &\le C(s_J^+)^{-2n-2}\iint_{J\times J}\one_{\{x\ne y\}}t_y^2\,dw(x)\,d\sigma(y)\\
 &\le C_c (s_J^+)^{-2n}\cM(J)
 \le C_c \A^2(\ell(J)/s_J^+)^{2n}\le C_c\A^2 .
\end{align*}
Combining this Hilbert--Schmidt estimate with \eqref{eq:dyadicadj}
and \eqref{eq:dyadicfor}, respectively, we have
$$
 \Lambda_J(v,\one_J)\le C_cG\|v\one_J\|_{2,\eta}\sqrt{w(J)},\qquad
 \Lambda_J(\one_J,g)\le C_cG\sqrt{\eta(J)}\|g\one_J\|_{2,w}.
$$

For distinct children $D,C$ of $I$ we also claim that
\begin{equation}\label{eq:childprod}
 \alpha_I\sqrt{\eta(D)w(C)}\le C_c \A.
\end{equation}
In fact, if $\alpha_I>0$, let $s_I$ be the smallest side length
in its defining sum, allowing $s_I=\ell(I)$. Then
$\alpha_I\le C s_I^{-n-1}$ and $t_y\le C_1s_I$ for $y\in D$.
Since $D$ and $C$ are disjoint, $\sigma(D)w(C)\le \cM(I)$.
It follows that
$$
 \alpha_I\sqrt{\eta(D)w(C)}
 \le C_c s_I^{-n}\sqrt{\cM(I)}\le C_c \A(\ell(I)/s_I)^n\le C_c \A .
$$

\proofstep{Step 2. Stopping cubes.}
It suffices to estimate a finite partial sum of \eqref{eq:distinct}
uniformly in the choice of summands. We omit terms with
$\eta(D)w(C)=0$ and consider all descendants of the corresponding
top cubes down to the smallest child length in the sum.

We construct two families of stopping cubes, starting with the
same top cubes. For $v$, given a stopping cube $F$, we select
the maximal proper dyadic subcubes $F'$ for which
$\av{v}_{F'}^\eta>2\av{v}_F^\eta$, and continue inductively.
For $g$ we use the condition $\av{g}_{B'}^w>2\av{g}_B^w$.
Let $\pi_v D,\pi_g C$ denote the smallest stopping cubes in the
respective families containing $D,C$, allowing equality.
By maximality we have
$$
 \av{v}_D^\eta\le2\av{v}_{\pi_v D}^\eta,\qquad
 \av{g}_C^w\le2\av{g}_{\pi_g C}^w.
$$
If $\av{v}_F^\eta>0$, then by the choice of the stopping children,
$$
 2\av{v}_F^\eta\sum_{F'}\eta(F')
 \le \sum_{F'}\int_{F'}v\,d\eta\le\av{v}_F^\eta\eta(F).
$$
When the average is zero, there are no stopping children. Iterating
the preceding estimate gives $\sum_{F'\subseteq F}\eta(F')\le2\eta(F)$,
where we sum over all stopping cubes contained in $F$, including
$F$ itself. For the other family we obtain
$\sum_{B'\subseteq B}w(B')\le2w(B)$. Hence, by the scalar Carleson
embedding in Subsection~\ref{elementary},
$$
 \sum_F (\av{v}_F^\eta)^2\eta(F)\le8\|v\|_{2,\eta}^2,\qquad
 \sum_B (\av{g}_B^w)^2w(B)\le8\|g\|_{2,w}^2 .
$$

\proofstep{Step 3. Summation over the stopping cubes.}
For each summand in \eqref{eq:distinct} indexed by $I,D,C$ let
$F=\pi_vD$ and $B=\pi_gC$. We consider three cases according
to the relative positions of $F$ and $B$.

Suppose first that $F\subseteq B$. As $B$ contains both $D$ and
$C$, we have $I\subseteq B$. If $I\subseteq F$, then
$C\subseteq F\subseteq B$, and hence $B=\pi_g F$. If
$F\subsetneq I$, then $F=D$ and $B=\pi_g I=\pi_g\widehat F$,
where $\widehat F$ is the dyadic parent of $F$. Thus for each
fixed $F$ there are at most two choices of $B$.

For each $B$ denote by $\mathcal F_B$ the collection of all such
$F$, and set $v_B=\sup_{F\in\mathcal F_B}\av{v}_F^\eta\one_F$,
where the supremum over the empty set is zero. By Step~2 we have
$$
 \sum_B\|v_B\|_{2,\eta}^2
 \le\sum_B\sum_{F\in\mathcal F_B}(\av{v}_F^\eta)^2\eta(F)
 \le2\sum_F(\av{v}_F^\eta)^2\eta(F)\le16\|v\|_{2,\eta}^2 .
$$
For these pairs the stopping conditions imply
$\int_Dv\,d\eta\le2\int_D v_B\,d\eta$ and
$\int_Cg\,dw\le2\av{g}_B^w w(C)$. Since the coefficients are
nonnegative and $I\subseteq B$, we may use the first estimate
for the local form in Step~1. Thus the sum in this case is bounded by
\begin{align*}
 4\sum_B\av{g}_B^w\Lambda_B(v_B,\one_B)
 &\le C_cG\sum_B\av{g}_B^w\sqrt{w(B)}\|v_B\|_{2,\eta}
 \le C_cG\|g\|_{2,w}\|v\|_{2,\eta}.
\end{align*}

Next suppose that $B\subsetneq F$. Then $I\subseteq F$.
If $I\subseteq B$, we have $D\subseteq B\subseteq F$, so
$F=\pi_v B$. Otherwise $B=C$ and $F=\pi_v I=\pi_v\widehat B$.
Let $\mathcal B_F$ be the collection of stopping cubes $B$
occurring with $F$ in this case, and set
$g_F=\sup_{B\in\mathcal B_F}\av{g}_B^w\one_B$. Since for each
$B$ there are at most two choices of $F$, we obtain
$$
 \sum_F\|g_F\|_{2,w}^2
 \le\sum_F\sum_{B\in\mathcal B_F}(\av{g}_B^w)^2w(B)
 \le2\sum_B(\av{g}_B^w)^2w(B)\le16\|g\|_{2,w}^2 .
$$
In this case $\int_Dv\,d\eta\le2\av{v}_F^\eta\eta(D)$ and
$\int_Cg\,dw\le2\int_Cg_F\,dw$. By the second estimate for the
local form in Step~1, the sum is bounded by
\begin{align*}
 4\sum_F\av{v}_F^\eta\Lambda_F(\one_F,g_F)
 &\le C_cG\sum_F\av{v}_F^\eta\sqrt{\eta(F)}\|g_F\|_{2,w}
 \le C_cG\|v\|_{2,\eta}\|g\|_{2,w}.
\end{align*}

Finally, suppose that neither stopping cube contains the other.
Then neither can contain $I$, so $F=D$ and $B=C$. Since $I$ is
the common parent of $D$ and $C$, for each $D$ there are at most
$2^n-1$ choices of $C$, and conversely. By \eqref{eq:childprod}
and the Cauchy--Schwarz inequality, this part is bounded by
\begin{align*}
 &C_c\A\sum_{(D,C)}
  \av{v}_D^\eta\sqrt{\eta(D)}\,\av{g}_C^w\sqrt{w(C)}\\
 &\qquad\le C_c\A(2^n-1)
  \Big(\sum_F(\av{v}_F^\eta)^2\eta(F)\Big)^{1/2}
  \Big(\sum_B(\av{g}_B^w)^2w(B)\Big)^{1/2}
 \le C_c\A\|v\|_{2,\eta}\|g\|_{2,w}.
\end{align*}

Combining the estimates in the three cases and applying the
monotone convergence theorem, we obtain
$\langle\mathcal L v,g\rangle_w\le C_cG\|v\|_{2,\eta}\|g\|_{2,w}$
for all nonnegative $v,g$. For $f\ge0$ we now take $v=f/t$
and average over the translations with $\alpha=a/2$ fixed.
This proves the desired estimate for the term with numerator $t_y$.
For the term with numerator $t_x$ we apply this estimate to $g$
with $w$ and $\sigma$ interchanged. By the symmetry of the region
of integration we have
$$
 \iint_{\Omega}
       \frac{t_x f(y)g(x)}{r^{n+1}}\,dw(x)\,d\sigma(y)
 \le C_cG\|g\|_{2,w}\|f\|_{2,\sigma}.
$$
Adding the two estimates and using $|P(f\sigma)|\le P(|f|\sigma)$,
we obtain \eqref{eq:positivestrong} by duality.\qed

\subsection{The norm estimate for a smooth graph}\label{model}

We now prove \eqref{eq:graphnorm}. Suppose that
\eqref{eq:graph} holds, $1\le d<n$ and $(a,b)\in\mathcal I_{R_*}$
with $b\le L$. We first explain why the two estimates in
Lemma~\ref{signed} do not directly give the polynomial tests
for an operator and its adjoint required in Theorem~\ref{abstract}.
In fact, on taking the adjoint of each component we have
$$
 m_t(y,x)\mathcal K_\tau(y,x)
 =-\chi\left(\frac{r}{\theta t_y}\right)\mathcal K_\tau(x,y),
$$
whereas in Lemma~\ref{signed} the cutoff depends on $t_x$ even
when we interchange the measures. To apply Theorem~\ref{abstract},
we will use an antisymmetric kernel and estimate the difference
of the two kernels by Proposition~\ref{prop:positive}.

To this end, let $X=\Phi(u_x)$, $Y=\Phi(u_y)$, $Z=X-Y$, $s=|Z|$ and
$$
 k_\tau(x,y)=\mathcal K_\tau(X,Y)\chi(s/t_x)\chi(s/t_y).
$$
Here we take $k_\tau=0$ when $s=0$. For $s>0$ we take any
factor with zero denominator to be one. Note
that we have taken $W$ at the two points $X,Y$ on the graph.
We will use this fact below to show that on a near cube the
Taylor polynomial depends only on the horizontal variables.
Let $U_\sigma^\tau f(x)=\int_{\R^n} k_\tau(x,y)f(y)\,d\sigma(y)$.
From the definition of $k_\tau$ and the equality
$x-y=Z+(0,h_x-h_y)$, we see that whenever $k_\tau(x,y)\ne0$,
\begin{equation}\label{eq:support}
 t_x,t_y\le s,\qquad
 s\le2|u_x-u_y|\le2r,\qquad r\le s+t_x+t_y\le3s .
\end{equation}
In particular, on the support of $k_\tau$ we have $a/2\le r\le3b$.

\step{Comparison with the Riesz kernel}
Let $c=(2+\theta^{-1})^{-1}$ and let $P_{c,3b}^{c'}$ be as in
Section~\ref{pos} with lower endpoint $\alpha=a/2$. We claim that
\begin{equation}\label{eq:model}
 |m_t(x,y)\mathcal K_\tau(x,y)-k_\tau(x,y)|
 \le C_\theta P_{c,3b}^{c'}(x,y).
\end{equation}
We first consider the support of the difference. When
$m_t\mathcal K_\tau\ne0$, we have $a<r<b$, $t_x\le\theta^{-1}r$,
$t_y\le t_x+2r$ and $\Lambda(x,y)\le256r$. On the other hand, when
$k_\tau\ne0$, it follows from \eqref{eq:support} that
$a/2\le r\le3b$ and $T_{xy}\le s\le2r$. Moreover, using
$W(X,Y)\ne0$ and the fact that $\lambda$ is $1$-Lipschitz, we obtain
$$
 \Lambda(x,y)\le\Lambda(X,Y)+T_{xy}
                \le256s+T_{xy}\le514r .
$$
Thus it suffices to prove \eqref{eq:model} on $\Omega(c,c',3b)$.
For $0<r\le8T_{xy}$, by the size estimates of the two kernels we have
$$
 |m_t\mathcal K_\tau|+|k_\tau|\le(1+3^n)r^{-n}
 \le 8(1+3^n)(t_x+t_y)r^{-n-1}.
$$
For $r>8T_{xy}$, since $|x-y-Z|\le t_x+t_y<r/4$, we have
$s\ge3r/4$ and $s>6T_{xy}$. It follows that
$m_t(x,y)=\chi(s/t_x)=\chi(s/t_y)=1$, with the convention above.
Moreover, along the line segment joining $(x,y)$ to $(X,Y)$
the distance between the two points is at least $3r/4$.
By the mean value theorem and the first derivative estimates
of $W$ and $K_\tau$, we obtain
$$
 |\mathcal K_\tau(x,y)-\mathcal K_\tau(X,Y)|
 \le C(t_x+t_y)r^{-n-1}.
$$
This proves \eqref{eq:model}, including the case $t_x=t_y=0$.
It then follows from Proposition~\ref{prop:positive} that
$$
 \|(T_{\sigma,t}^\tau-U_\sigma^\tau)f\|_{2,w}
 \le C_\theta\|P_{c,3b}^{c'}(|f|\sigma)\|_{2,w}
 \le CG\|f\|_{2,\sigma}.
$$
Applying the same proposition with $\sigma,w$ interchanged, we
obtain the corresponding estimate for $T_{w,t}^\tau-U_w^\tau$.

\step{The two kinds of polynomial tests}
We now verify the polynomial testing conditions for $U_\sigma^\tau$.
We use the transverse axes in Section~\ref{sec:dimension} and recall
the definition of $\cP(D)$ in Section~\ref{ordered} with $t(x)=|h_x|$.

Suppose first that $\inf_D t\le\ell(D)$. For any $q\in\cP_n(u)$,
by the preceding estimate and Lemma~\ref{signed} we have
\begin{align*}
 \|U_\sigma^\tau(q(u)\one_D)\|_{2,w}
 &\le \|T_{\sigma,t}^\tau(q(u)\one_D)\|_{2,w}
              +CG\|q(u)\one_D\|_{2,\sigma}
 \le CG\|q(u)\one_D\|_{2,\sigma}.
\end{align*}
We next consider a far cube $D$. In this case we need the
estimate for polynomials in all $n$ variables. In fact, the
estimate holds for any square integrable function on $D$.
To see this, note that $t_y>\ell(D)$ for $y\in D$. Thus, by
\eqref{eq:support}, $r>\ell(D)/2$ whenever $k_\tau(x,y)\ne0$.
Denote by $|\cdot|_\infty$ the maximum norm in the transverse
coordinates. For $x\notin4D$ and $y\in D$ we have
$$
 r\ge |x-c_D|_\infty-\ell(D)/2
 \ge\tfrac34 |x-c_D|_\infty\ge c_n(\ell(D)+|x-c_D|).
$$
For $x\in4D$ we have $|k_\tau(x,y)|\le C\ell(D)^{-n}$ and
$k_\tau(y,y)=0$. For $x\notin4D$ we use the above lower bound
for $r$ together with $|k_\tau(x,y)|\le Cr^{-n}$. Hence
\begin{align*}
 \int_D\int_{\R^n}|k_\tau(x,y)|^2\,dw(x)d\sigma(y)
 &\le C\frac{\cM(4D)}{\ell(D)^{2n}}
   +C\sigma(D)\int_{(4D)^c}
          \frac{dw(x)}{(\ell(D)+|x-c_D|)^{2n}}
 \le C\A^2 .
\end{align*}
In the last inequality we used \eqref{eq:off} on $4D$ for the first
term and the second tail on $D$ for the second term. By the
estimates following Lemma~\ref{lem:tails}, these bounds hold for
cubes of any orientation. In particular, the value of $\A$ in the
transverse axes is at most $C_n$ times its value in the original
axes. By the Hilbert--Schmidt estimate, we obtain
$\|U_\sigma^\tau(f\one_D)\|_{2,w}\le C\A\|f\one_D\|_{2,\sigma}$
for any $f\in L^2(\sigma|_D)$ and hence for any $f\in\cP_n(x)$.

Interchanging the measures in the above two cases gives the tests
for $U_w^\tau$. Since $k_\tau$ is antisymmetric, for each component
$U_{\sigma,i}^\tau$ we have $(U_{\sigma,i}^\tau)^*=-U_{w,i}^\tau$
on compactly supported pairs. It follows that the sum of the two
global testing constants in Theorem~\ref{abstract} is at most $CG$
for each component.

\step{Taylor approximation on near and far cubes}
It remains to verify the kernel estimates in Theorem~\ref{abstract}.
We first show that for $0\le j\le n+1$,
\begin{equation}\label{eq:derivative}
 |D_x^j k_\tau(x,y)|+|D_y^j k_\tau(x,y)|
 \le C_j' r^{-n-j},\qquad x\ne y.
\end{equation}
Since $a>0$, $k_\tau$ vanishes in a neighborhood of every pair
with $Z=0$. We may thus fix $(x,y)$ in the closure of the set
where $k_\tau\ne0$. Let $s_0=|\Phi(u_x)-\Phi(u_y)|$. By
\eqref{eq:support}, $a\le s_0\le b\le L$ and $s_0/2\le r\le3s_0$.
To estimate the derivatives in $x$, we keep $s_0$ fixed and
for $\zeta=(\zeta_u,\zeta_v)\in\R^n$ set
$$
 Z'(\zeta)=\frac{\Phi(u_x+s_0\zeta_u)-\Phi(u_y)}{s_0},
 \qquad h'(\zeta)=\frac{h_{x+s_0\zeta}}{s_0}.
$$
Observe that $|Z'(0)|=1$. By the slope estimate, the first
derivatives of both functions are bounded. Moreover, for
$2\le j\le n+1$, it follows from \eqref{eq:graph} that
$$
 \|D^j Z'\|_\infty+\|D^j h'\|_\infty
 \le 2s_0^{j-1}\|D^j\varphi\|_\infty
 \le 2C_j(s_0/L)^{j-1}\le2C_j .
$$
For $1/2\le |z|\le2$, the function $(z,h)\mapsto\chi(|z|/|h|)$
equals one for $|h|\le1/4$ and zero for $|h|\ge2$. Thus all its
derivatives up to order $n+1$ are bounded. We also have
$$
 s_0^n K_\tau(s_0z)
 =\chi(s_0|z|/a)\chi(b/(s_0|z|))\,z/|z|^{n+1}.
$$
Note that a derivative of positive order of the first cutoff
can be nonzero only when $1\le s_0|z|/a\le2$, which implies
$s_0/a\le4$. For the second cutoff we obtain $b/s_0\le4$ in
the same way. Hence the derivatives up to order $n+1$ of the last
expression are bounded independently of $a,b,s_0$ on this annulus.
For $W(Y+s_0z,Y)$ we obtain the same bounds by \eqref{eq:W},
since the factor $s_0^j$ from differentiation in $z$ cancels
$s_0^{-j}$ in the estimate of the $j$th derivative. Let
$$
 F_0(z)=W(Y+s_0z,Y)s_0^n K_\tau(s_0z).
$$
We now write
$$
 s_0^n k_\tau(x+s_0\zeta,y)
 =F_0(Z'(\zeta))
       \chi\left(\frac{|Z'(\zeta)|}{|h'(\zeta)|}\right)
       \chi\left(\frac{|Z'(\zeta)|}{t_y/s_0}\right)
$$
and apply the chain rule at $\zeta=0$ to obtain
$s_0^{n+j}|D_x^j k_\tau(x,y)|\le C$. By $r\le3s_0$ and the
antisymmetry of $k_\tau$, we obtain \eqref{eq:derivative} in both
variables. Integrating the first derivative along a line segment
of length at most $r/2$ gives the first difference estimate.

To prove \eqref{eq:third} for each component, let $J$ be a cube of
side length $l$, $x_0\in J$ and $R=\dist(y,J)\ge C_0 l$.
For $x\in J$ and $0\le\eta\le1$, let
$F(\eta)=k_\tau(x_0+\eta(x-x_0),y)$. Since the whole segment
lies in $J$, by Taylor's formula and \eqref{eq:derivative} we have
$$
 \left|F(1)-\sum_{j=0}^n\frac{F^{(j)}(0)}{j!}\right|
 \le\frac1{n!}\int_0^1(1-\eta)^n |F^{(n+1)}(\eta)|\,d\eta
 \le C l^{n+1}R^{-2n-1}.
$$
The sum is a polynomial of degree at most $n$ in $x$ and agrees
with $k_\tau(x,y)$ at $x=x_0$. This proves \eqref{eq:third} for
far cubes.

For a near cube $J$, we need to show further that this polynomial
belongs to $\cP_n(u)$. Since $\inf_J t\le l$ and $t$ is
$2$-Lipschitz, $t_x\le(1+2\sqrt n)l$ for $x\in J$. If the kernel
vanishes on $J$, we take the zero polynomial. Otherwise, there
exists $x_1\in J$ such that $k_\tau(x_1,y)\ne0$. From
\eqref{eq:support} we deduce that $s(x_1,y)\ge R/3$. As
$s(\cdot,y)$ is $2$-Lipschitz and $R\ge C_0l$, taking
$C_0\ge32\sqrt n$ gives
$$
 s(x,y)\ge R/3-2\sqrt n\,l\ge R/4>2(1+2\sqrt n)l
 \qquad(x\in J).
$$
Thus $\chi(s/t_x)=1$ in a neighborhood of $J$. Since we evaluated
$W$ at $X,Y$, all the remaining factors in $k_\tau(x,y)$ depend
on $x$ only through $u_x$. It follows that each $F^{(j)}(0)$ is
homogeneous of degree $j$ in $u_x-u_{x_0}$. This gives
\eqref{eq:third} with a horizontal polynomial. By antisymmetry,
the same assertion holds in the other variable.

The constants in these kernel estimates depend only on $n,\chi$,
the derivative bounds for $W$ and the constants in \eqref{eq:graph}.
By \eqref{eq:support}, $k_\tau$ is supported where $a/2\le r\le3b$.
We can therefore apply Theorem~\ref{abstract} to each component.
Combining the resulting estimates with \eqref{eq:model} and
Proposition~\ref{prop:positive}, we obtain
$$
 \|T_{\sigma,t}^\tau f\|_{2,w}
 \le \left(\sum_{i=1}^n\|U_{\sigma,i}^\tau f\|_{2,w}^2\right)^{1/2}
       +CG\|f\|_{2,\sigma}
 \le CG\|f\|_{2,\sigma}.
$$
The hypotheses are unchanged if we interchange the measures.
This completes the proof of \eqref{eq:graphnorm} in both directions.

\subsection{From local graphs to the whole set}\label{sec:globalset}

We now finish the proof of Proposition~\ref{ind}. For $1\le d<n$,
let $S$ vary in a fixed semialgebraic family of nonempty closed
sets of dimension at most $d$. Suppose that \eqref{eq:ind} holds
for all such families of sets of dimension at most $d-1$ and for
every ratio bound.

For a fixed $\tau\in\mathcal I_{R_*}$, we will use
\eqref{eq:graphnorm} on suitable subsets of $S$. To this end,
we first construct a nonempty closed set $E\subseteq S$ of
dimension at most $d-1$. Let $\rho_S(x)=\dist(x,S)$ and
$e(x)=\dist(x,E)$. By the induction hypothesis applied to $E$,
it suffices to estimate the difference
$$
 T_{\sigma,\rho_S}^\tau f(x)-T_{\sigma,e}^\tau f(x)
 =\int_{\R^n} \big(m_{\rho_S}(x,y)-m_e(x,y)\big)
                \mathcal K_\tau(x,y) f(y)\,d\sigma(y).
$$
Observe that the integrand vanishes for $|x-y|>2\theta e(x)$.
When $\rho_S(x)$ is small compared with $e(x)$, a nearest point
of $S$ to $x$ belongs to $S\setminus E$. We will apply
\eqref{eq:graphnorm} to a graph through this point. The estimates
for the derivatives of the graph will allow us to choose $L$
comparable to $e(x)$.

\step{A decomposition with derivative estimates}
For each $z\in S\setminus E$ we shall find a graph in
$S$ through $z$ defined over a ball of radius comparable to
$e(z)=\dist(z,E)$. We then extend the function defining the graph
from this ball to $\R^d$ so that \eqref{eq:graph} holds with $L$
equal to the radius of the ball. This will determine the range
$b\le L$ of the outer radii for which we can use \eqref{eq:graphnorm}.

\proofstep{Semialgebraic sets and families.}
Recall that a semialgebraic set is a finite union of sets defined
by finitely many polynomial equations and strict inequalities.
A map is semialgebraic if its graph is semialgebraic. By the
Tarski--Seidenberg theorem the projection of a semialgebraic set
is semialgebraic. Since the complement of such a set is also
semialgebraic, we may use both existential and universal
quantifiers over the reals in these definitions \cite[2.5(3)]{DM}.

Let $S=S_\xi$, where
$$
 \mathcal S\subseteq\R^p\times\R^n,\qquad
 S_\xi=\{x\in\R^n:(\xi,x)\in\mathcal S\}.
$$
Here $\mathcal S$ is a fixed semialgebraic set and $S_\xi$ denotes
its fiber at $\xi$. We need a bound for the number of graphs
independent of $\xi$. Moreover, to apply the induction hypothesis,
we need the exceptional sets $E$ to form a semialgebraic family.

\begin{lemma}\label{charts}
Let $1\le d<n$ and let $S$ vary in a fixed semialgebraic family of
nonempty closed sets of dimension at most $d$ in $\R^n$.
For any fixed $0<\epsilon\le1/2$ and each $S$, there exists a
nonempty closed set $E\subseteq S$ of dimension at most $d-1$
such that $S\setminus E$ can be covered by at most $N$ graphs
contained in $S$. In suitable orthonormal coordinates each graph
is of the form
{$$
 \{(u,\psi(u)):u\in U\},\qquad
 U\subseteq\R^d\ \text{open},\qquad
 \psi:U\longrightarrow\R^{n-d}\ \text{of class }C^{n+2}.
$$}
For $z=(u,\psi(u))$ put $\rho=\dist(u,U^c)$ and $e(z)=\dist(z,E)$.
Then
\begin{equation}\label{eq:scalegraph}
 e(z)\le 2\rho,\quad |D\psi(u)|\le\epsilon,\quad
 |D^j\psi(u)|\le C_{n,j}\epsilon\rho^{1-j}
 \quad (2\le j\le n+1).
\end{equation}
The sets $E$ and the graphs vary in finitely many semialgebraic
families. These families and $N$ depend only on the given family,
$n$ and $\epsilon$.
\end{lemma}

The derivative bounds in \eqref{eq:scalegraph} are of the type
used by Kurdyka and Paw\l{}ucki \cite{KP97,KP} in their
$\Lambda_p$-regular decompositions. See also Paw\l{}ucki
\cite{Paw08} for Lipschitz cell decomposition of open sets. Here we need
the slope bound $\epsilon$ in one of finitely many coordinate
systems and a bound for the number of graphs independent of $\xi$.

\begin{proof}
\proofstep{Step 1. Smooth pieces of each fiber.}
We use cylindrical $C^{n+2}$ cell decomposition
\cite[4.2(1)]{DM}, taking the parameter coordinates $\xi$ first.
At each stage the next coordinate is either a function of the
preceding ones or varies in an open interval between two such
functions, with infinite endpoints allowed. In the latter case
we call the coordinate free. For fixed $\xi$, each cell gives
either the empty set or a cell in the spatial coordinates.
Projection onto its free spatial coordinates is a $C^{n+2}$
diffeomorphism onto an open set. The number of free spatial
coordinates is the dimension of this cell.

Thus the number of cells in $S_\xi$ is bounded independently of
$\xi$. If $\dim S_\xi<d$, take $E=S_\xi$. Otherwise we set
aside the cells of dimension less than $d$ and consider each
$d$-dimensional cell $M$ separately.

\proofstep{Step 2. Choosing planes on which to project.}
For any $d$-plane $V$ through the origin, denote by $\pi_V$ the
orthogonal projection onto $V$. For each $z\in M$ we need to
choose $V$ so that the tangent plane at $z$ has slope less than
$\epsilon$ over $V$, that is,
$$
 |v-\pi_Vv|<\epsilon|\pi_Vv|\qquad(0\ne v\in T_zM).
$$
We claim that finitely many planes suffice for all $M$ and $z$.
In fact, the orthogonal projections of rank $d$ form a compact
set of matrices, since they are symmetric idempotents of trace $d$.
Thus we may choose finitely many $V$ so that for every $d$-plane
$W$ there exists such a $V$ with $\|\pi_W-\pi_V\|<\epsilon/2$.
For $0\ne v\in W$ we then have
$$
 |v-\pi_Vv|<(\epsilon/2)|v|,\qquad
 |\pi_Vv|\ge(1-\epsilon/2)|v|.
$$
Taking $W=T_zM$ and using $\epsilon\le1/2$ gives the claim.

For each of these planes $V$, let $M_V$ be the set of all points
of $M$ satisfying the slope inequality. The sets $M_V$ cover $M$
and may overlap. To see that they are semialgebraic in $(\xi,z)$,
we parametrize $M$ by its free spatial coordinates. The derivatives
of the parametrization span $T_zM$ and are semialgebraic, since
the limit defining each derivative involves only real quantifiers
with $\xi$ fixed. We can therefore express the slope inequality by
requiring it for all nonzero linear combinations of these derivatives.

\proofstep{Step 3. Writing each piece as a union of graphs.}
For fixed $M,V$ write $z=(u,v)$ in $V\oplus V^\perp$. For any
$z\in M_V$, the slope inequality implies that $\pi_V:T_zM\to V$
is injective. Since both spaces have dimension $d$, it follows
from the inverse function theorem that $\pi_V|_M$ is one-to-one
in a neighborhood of $z$ in $M$. Thus, although several points
of $M_V$ may have the same projection, for fixed $\xi$ and $u$
each point of the set
$$
 \{v\in V^\perp:(u,v)\in M_V\}
$$
is isolated. Its cell decomposition therefore consists of finitely
many points. Since the set is semialgebraic, by \cite[4.4]{DM}
the number of points is bounded independently of $\xi,u$.

We now apply the cell decomposition to the family of sets $M_V$
in the order $\xi,u,v$. If a coordinate of $v$ were free, then
the interval in this coordinate would give infinitely many points
over the same $(\xi,u)$. Consequently, for each fixed $\xi$,
all $d$ coordinates of $u$ are free on a cell of dimension $d$.
The remaining coordinates give a $C^{n+2}$ function $v=\psi(u)$
on an open cell in $V$. For $z=(u,\psi(u))$ we have
$(h,D\psi(u)h)\in T_zM$. Hence by the slope inequality,
$$
 |D\psi(u)h|\le\epsilon|h|\qquad(h\in V).
$$
As in Step~1, we set aside the cells of dimension less than $d$.

\proofstep{Step 4. Estimates for the derivatives.}
Write $U_0$ for a domain in Step~3. We use the estimate of
Kurdyka and Paw\l{}ucki \cite[pp.~87--88]{KP} in the form for
families proved by Parusi\'nski and Rainer
\cite[Corollary~2.5 and Remark~2.6]{PR}. We apply it in the
semialgebraic structure to each component of $\psi$ with
$p=n+1$ and $M=\epsilon$, by the slope bound in Step~3.
The union $Z$ of the exceptional sets is relatively closed in
$U_0$, has dimension at most $d-1$ and varies semialgebraically
with $\xi$. We may take $Z$ nonempty.

Set aside the graph over $Z$, which has dimension $\dim Z$,
and put $U=U_0\setminus Z$. For $u\in U$ the distance
$\rho=\dist(u,U^c)=\dist(u,Z\cup\partial U_0)$ is at most the corresponding
distance for each component. Since $1-j<0$ for $j\ge2$, we get
$|D^j\psi(u)|\le C_{n,j}\epsilon\rho^{1-j}$ for $2\le j\le n+1$.
Each graph in Step~3 gives one graph over $U$. Thus the bound
on the number of graphs is still independent of $\xi$.

\proofstep{Step 5. The exceptional set and the distance to it.}
For fixed $\xi$, let $A$ run over the pieces set aside in
Steps~1, 3 and 4, and let $B$ run over the remaining graphs.
For $z_*\in S_\xi$ put
$$
 E=\{z_*\}\cup\bigcup_A\overline A
            \cup\bigcup_B(\overline B\setminus B).
$$
If $B$ is the graph over $U$, continuity gives
$\overline B\setminus B=\{(u,v)\in\overline B:u\notin U\}$.
Thus $E$ is a nonempty closed subset of $S_\xi$.
By \cite[4.7(1)]{DM}, $\dim\overline A=\dim A$ and
$\dim(\overline B\setminus B)<\dim B$. Hence $\dim E\le d-1$.
The graphs cover $S_\xi\setminus E$.

We take each closure with $\xi$ fixed. For instance, if
$A_\xi=\{x:(\xi,x)\in\mathcal Y\}$, then
$$
 z\in\overline{A_\xi}
 \quad\Longleftrightarrow\quad
 (\forall r>0)(\exists x\in\R^n)
 \ \big((\xi,x)\in\mathcal Y\ \text{and}\ |x-z|^2<r^2\big).
$$
The same formula applies to each $B$. Thus the sets $E$ form
a semialgebraic family with parameters $(\xi,z_*)\in\mathcal S$.

Let $z=(u,\psi(u))\in B$. Take $u'\in U^c$ with $|u-u'|=\rho$
and put $u_s=u+s(u'-u)$. For $0\le s<t<1$ the segment
$[u_s,u_t]$ lies in $U$. By Step~3,
$|\psi(u_s)-\psi(u_t)|\le\epsilon(t-s)\rho$. Hence
$\psi(u_s)$ has a limit $v'$ as $s\uparrow1$. Since
$(u',v')\in\overline B\setminus B\subseteq E$, we obtain
$$
 e(z)\le |z-(u',v')|\le(1+\epsilon^2)^{1/2}\rho\le2\rho .
$$
This proves \eqref{eq:scalegraph}.
\end{proof}

\proofstep{Extension of a graph on a ball.}
{To apply \eqref{eq:graphnorm} we need a graph defined over all
of $\R^d$. We now extend $\psi$ from a ball in $U$ to $\R^d$
so that the constants in \eqref{eq:graph} are independent of the
ball. For $L>0$ let $u_0\in U$ satisfy $\dist(u_0,U^c)\ge8L$.
For instance, when $z_0=(u_0,\psi(u_0))$ and $e(z_0)\ge R>0$,
we may take $L=R/32$ by \eqref{eq:scalegraph}. We will use this
choice below.}

{In order to obtain a semialgebraic family of extensions, we use
a piecewise polynomial cutoff.} Let $\eta$ be equal to one on
$[0,1]$ and zero on $[4,\infty)$. For $1<s<4$ let
$$
 \eta(s)=\frac{\int_s^4 (v-1)^{n+2}(4-v)^{n+2}\,dv}
                  {\int_1^4 (v-1)^{n+2}(4-v)^{n+2}\,dv}.
$$
Then $\eta$ is semialgebraic and of class $C^{n+2}$, since
it is polynomial on $(1,4)$ and its derivatives of orders
$1,\ldots,n+2$ vanish at both endpoints. Let
$\eta_L(u)=\eta(|u-u_0|^2/L^2)$ and define
$$
 \varphi(u)=\begin{cases}
 \psi(u_0)+\eta_L(u)(\psi(u)-\psi(u_0)),& |u-u_0|<2L,\\
 \psi(u_0),& |u-u_0|\ge 2L.
 \end{cases}
$$
It follows that $\varphi$ is of class $C^{n+1}$ on $\R^d$ and
$\varphi(u)=\psi(u)$ for $|u-u_0|\le L$. For $|u-u_0|\le2L$ we have
$$
 \dist(u,U^c)\ge6L,\qquad
 |\psi(u)-\psi(u_0)|\le\epsilon|u-u_0|\le2\epsilon L.
$$
{We subtract $\psi(u_0)$ to obtain the factor $L$ in the term
where all the derivatives fall on $\eta_L$. Combining the last
estimate with \eqref{eq:scalegraph}, we get}
$$
 |D^k(\psi-\psi(u_0))(u)|\le C_{n,k}\epsilon L^{1-k},
 \qquad 0\le k\le n+1.
$$
Moreover, since $\eta_L(u_0+Lh)=\eta(|h|^2)$, the derivatives
of $\eta_L$ of order $i$ are bounded by $C_{n,i}L^{-i}$.
Hence, by the product rule,
$$
 \|D^j\varphi\|_\infty
 \le C_{n,j}\sum_{i=0}^j L^{-i}\epsilon L^{1-j+i}
 \le C'_{n,j}\epsilon L^{1-j},\qquad 1\le j\le n+1.
$$
We now choose $\epsilon$ in Lemma~\ref{charts} sufficiently small
so that $C'_{n,1}\epsilon\le\epsilon_n$ in \eqref{eq:graph}.
This choice depends only on $n$. Note that $\dist(u_0,U^c)\ge8L$
if and only if $B(u_0,8L)\subseteq U$, where the ball is open.
Thus the admissible parameters $(\xi,u_0,L)$ form a semialgebraic
set. From the formula for $\varphi$ we then obtain a semialgebraic
family of extensions for each family of graphs in Lemma~\ref{charts}.
Since there are only finitely many such families, we may take the
same constant in \eqref{eq:graphnorm} for all the extensions and
all $(a,b)\in\mathcal I_{R_*}$ with $b\le L$.

\step{The sum of the local estimates}
Recall that $\rho_S\le e$ since $E\subseteq S$. By the induction
hypothesis for $E$ we have
$$
 \|T_{\sigma,e}^\tau f\|_{2,w}\le CG\|f\|_{2,\sigma}.
$$
It remains to estimate the operator with kernel
\begin{equation}\label{eq:res}
 (m_{\rho_S}(x,y)-m_e(x,y))\mathcal K_\tau(x,y).
\end{equation}
Let $r=|x-y|$. For $e(x)=0$ we have $m_{\rho_S}=m_e=1$ whenever
$r>0$. For $e(x)>0$ we need only consider
$\theta\rho_S(x)\le r\le2\theta e(x)$. Recall that $\theta\le2^{-14}$.
If $\rho_S(x)\ge2^{-14} e(x)>0$, the absolute value of the
kernel in \eqref{eq:res} is bounded by
$$
 r^{-n}\one_{\{0<2^{-14}\theta e(x)\le r\le2\theta e(x)\}} .
$$
Since $e$ is $1$-Lipschitz, by \eqref{eq:variable} this part has
norm at most $C_\theta \A$.

\proofstep{Step 1. A graph through a nearest point.}
It remains to consider $e(x)>0$ and $\rho_S(x)<2^{-14}e(x)$.
For each such $x$ we choose a nearest point $z=z(x)$ of $S$.
Since $|x-z|<e(x)$, we have $z\notin E$. To see that we can
choose $z$ measurably, consider the nonempty compact set
$$
 \{z\in S: |x-z|^2\le |x-z'|^2\ \text{for every }z'\in S\}.
$$
We minimize the coordinates successively in the order $1,\ldots,n$.
Each minimum is attained, so this determines $z(x)$ uniquely.
The graph of $x\mapsto z(x)$ is semialgebraic, since the condition
defining each minimum can be expressed by quantifiers over the
reals. By projection, the inverse image of any open ball is
semialgebraic. Hence the map is Borel measurable.

We next partition the set of these $x$ according to the graph
containing $z$ and the distance $e(z)$. We take the first graph
in Lemma~\ref{charts} containing $z$. For each graph and each
dyadic $R>0$, choose a maximal $R/1024$-separated collection of
points $z_i$ on the graph with $R\le e(z_i)<2R$. Since the open
balls of radius $R/2048$ about these points are disjoint, the
collection is countable. By maximality, the balls of radius
$R/512$ cover this part of the graph. We enumerate the centers
for each graph and each $R$. If $R\le e(z)<2R$, we put $x$ in
$X_i$ when $z_i$ is the first center on the chosen graph for this
$R$ satisfying $|z-z_i|<R/512$. Here the index $i$ includes the
graph and $R$. The sets $X_i$ are disjoint and Borel measurable,
since the graphs are Borel and $x\mapsto z(x)$ is Borel measurable.

Put $R_i=R$ and $L_i=R_i/32$. In the coordinates of the chosen graph
write $z_i=(u_i,\psi(u_i))$. By \eqref{eq:scalegraph},
$$
 \dist(u_i,U^c)\ge e(z_i)/2\ge R_i/2\ge 8L_i .
$$
Thus we can extend $\psi$ at $u_i$ as above with $L=L_i$.
Denote the extension by $\varphi_i$ and let
$t_i(x)=|v_x-\varphi_i(u_x)|$. For $x\in X_i$, using
$|e(x)-e(z)|\le |x-z|<2^{-14}e(x)$ and $|z-z_i|<R_i/512$, we obtain
$$
 \frac{R_i}{1+2^{-14}}\le e(x)<\frac{2R_i}{1-2^{-14}},
 \qquad
 |x-z_i|
 < (3\cdot2^{-14}+1/512)R_i<R_i/256 .
$$
In particular, $|u_x-u_i|,|u_z-u_i|<L_i$. Since $\varphi_i=\psi$
on this ball, $(u_x,\varphi_i(u_x))\in S$ and
$(u_z,\varphi_i(u_z))=z$. The first relation gives
$\rho_S(x)\le t_i(x)$. On the other hand, by the second relation
and the Lipschitz estimate of $t_i$, we have
$t_i(x)\le t_i(z)+2|x-z|=2\rho_S(x)$. Thus
\begin{equation}\label{eq:heightcompare}
 \rho_S(x)\le t_i(x)\le 2\rho_S(x)\qquad(x\in X_i).
\end{equation}
This comparison holds for any choice of the nearest point.

\proofstep{Step 2. The upper endpoint on each $X_i$.}
To apply \eqref{eq:graphnorm} on $X_i$ we need an outer radius
at most $L_i$. Let $b_i=\min(b,16\theta R_i)$ and $\tau_i=(a,b_i)$.
If $a<b_i$, then $b_i\le b\le B_0$, $b_i/a\le b/a\le R_*$ and
$b_i\le16\theta R_i\le L_i$. Thus $\tau_i\in\mathcal I_{R_*}$
and we can use the same $G(R_*)$ in \eqref{eq:graphnorm} for
every such $i$. If $b_i\le a$, we take the kernel and the
operator to be zero.

We claim that replacing $b$ by $b_i$ in \eqref{eq:res} leaves
the kernel unchanged on $X_i$. In fact, for $x\in X_i$ and
$m_{\rho_S}(x,y)\ne m_e(x,y)$ we have $r\le2\theta e(x)\le6\theta R_i$.
If $b_i<b$, it follows that $b/r\ge b_i/r\ge16/6>2$ and hence
both outer cutoffs equal one. If also $b_i\le a$, we have $r<a$,
so the inner cutoff vanishes. This proves the claim.
Keeping the same $W$ for every $i$, we now write
\begin{equation}\label{eq:patchsum}
 (m_{\rho_S}-m_e)\mathcal K_\tau
 =m_{t_i} \mathcal K_{\tau_i}+(m_{\rho_S}-m_{t_i}) \mathcal K_{\tau_i}
       -m_e \mathcal K_{\tau_i},\qquad x\in X_i .
\end{equation}
We first estimate the last two terms. By \eqref{eq:heightcompare},
the second term vanishes for $\rho_S(x)=0$, and otherwise it can
be nonzero only for $\theta\rho_S(x)\le r\le4\theta\rho_S(x)$.
For the third term we have $\theta e(x)\le r\le16\theta R_i\le32\theta e(x)$.
Since the sets $X_i$ are disjoint, after restricting to $X_i$ and
summing over $i$ the absolute values of the two kernels are bounded,
respectively, by
$$
 r^{-n}\one_{\{0<\theta\rho_S(x)\le r\le4\theta\rho_S(x)\}},
 \qquad
 r^{-n}\one_{\{0<\theta e(x)\le r\le32\theta e(x)\}} .
$$
As both distance functions are $1$-Lipschitz and $32\theta\le1/8$,
it follows from \eqref{eq:variable} that the norm of each of the
two operators is bounded by $C_\theta \A$.

\proofstep{Step 3. Bounded overlap of the balls of integration.}
For the first term in \eqref{eq:patchsum}, we first determine
the region of integration in $y$. If $x\in X_i$ and the kernel
is nonzero, then
$$
 |y-z_i|\le |y-x|+|x-z_i|
 \le (16\theta+1/256)R_i<R_i/8 .
$$
Let $Y_i=B(z_i,R_i/8)$. We show that these balls have bounded
overlap. For $y\in Y_i$ we have $|e(y)-e(z_i)|<R_i/8$ and hence
$$
 \frac78R_i\le e(y)\le\frac{17}{8}R_i,\qquad
 \frac8{17}e(y)\le R_i\le\frac87e(y).
$$
In particular, $Y_i\cap E=\varnothing$. For each fixed $y$ with
$e(y)>0$, there are at most two possible dyadic lengths $R_i$,
since the ratio of the endpoints in the last interval is $17/7<4$.
For each such length $R$ and each graph, if $y\in Y_i$, then
$$
 B(z_i,R/2048)\subset B(y,257R/2048).
$$
By our choice of the centers, the balls on the left are disjoint.
Comparing their volumes with that of the ball on the right, we
obtain at most $257^n$ centers. Since there are at most $N$
graphs, it follows that for every $y\in\R^n$,
$$
 \sum_i\one_{Y_i}(y)\le 2N\,257^n .
$$
This estimate is independent of the distance between the graphs.

We can now sum the estimates for the first term in
\eqref{eq:patchsum}. By the disjointness of the $X_i$,
\eqref{eq:graphnorm} and the above bound for the overlap of the
$Y_i$, we have
\begin{align*}
 \left\|\sum_i\one_{X_i} T_{\sigma,t_i}^{\tau_i}
                      (f\one_{Y_i})\right\|_{2,w}^2
 &=\sum_i\|\one_{X_i} T_{\sigma,t_i}^{\tau_i}
                      (f\one_{Y_i})\|_{2,w}^2\\
 &\le C G^2\int_{\R^n} |f(y)|^2\sum_i\one_{Y_i}(y)\,d\sigma(y)\\
 &\le C_n N\ G^2\|f\|_{2,\sigma}^2 .
\end{align*}
Here the equality follows first for finite sums and then by
monotone convergence. Combining this estimate with those in
Step~2, the bound on $\rho_S\ge2^{-14}e>0$ and the induction
hypothesis for $E$, we obtain
$$
 \|T_{\sigma,\rho_S}^\tau f\|_{2,w}\le CG\|f\|_{2,\sigma}
 \qquad(\tau\in\mathcal I_{R_*}).
$$
The constant is independent of $\xi,a,b$. Interchanging the two
measures, we use the corresponding estimates for $E$ and for
the graphs. The bound on the annuli depends on the same $\A$,
and the overlap estimate holds at every point. Thus we have
proved \eqref{eq:ind} in both directions. Note that we have used
the induction hypothesis only for the set $\mathcal V$ in Lemma~\ref{signed}
and the set $E$ here, both of dimension at most $d-1$.
This completes the proof of Proposition~\ref{ind}.\qed

\subsection{Completion of the proof of Theorem~\ref{thm:main}}\label{conclusion}

Suppose that $G<\infty$ and fix $\tau\in\mathcal I_{R_*}$.
By Theorem~\ref{abstract} it remains to prove \eqref{eq:polytest}
in both directions. Let $Q$ be a cube in the original axes and
$0\ne p\in\Pn$. With $\mathcal F(Q)$ denoting the hyperplanes
containing the faces of $Q$, put
$$
 \mathcal V=\bigcup_{F\in\mathcal F(Q)}F\ \cup\ \{p=0\}
 \ \cup\ \bigcup_{i:\,\partial_i p\not\equiv0}\{\partial_i p=0\}.
$$
Each nonzero polynomial has a zero set of dimension at most
$n-1$. Since $\mathcal V$ contains the hyperplanes in $\mathcal F(Q)$,
we have $\dim \mathcal V=n-1$. The center and side length of $Q$ and the
$\binom{2n}{n}$ coefficients of $p$ parametrize one semialgebraic
family of sets $\mathcal V$. Thus Proposition~\ref{ind} gives both
estimates in \eqref{eq:ind} uniformly in $Q$ and $p$.

The families used in the induction form a finite tree. We start
with the family of sets $\mathcal V$ above. For a family of sets of
dimension at most $d$, where $d>0$, Lemma~\ref{charts} gives a
family of exceptional sets $E$ and finitely many families of
graphs. After the extension in Section~\ref{sec:globalset}, each
family of graphs gives a family of sets $\mathcal V$ in
Lemma~\ref{signed}. We apply the induction hypothesis to these
families of $E$ and $\mathcal V$. Each such set has dimension at
most $d-1$. Thus after at most $n-1$ steps we reach dimension zero.
All the families and the choices of $\epsilon$ and $\theta$ depend
only on $n$. Hence the constant in \eqref{eq:ind} for the original
family depends only on $n,\chi$ and $C_W$.

Since $m_0=1$ off the diagonal, Lemma~\ref{signed} with
$d=n$, $\Phi(u)=u$ and $t=0$ gives
$$
 \|T_\sigma^\tau(p\one_Q)\|_{2,w}
      \le C_{n,\chi,C_W}G\|p\one_Q\|_{2,\sigma},\qquad
 \|T_w^\tau(p\one_Q)\|_{2,\sigma}
      \le C_{n,\chi,C_W}G\|p\one_Q\|_{2,w}.
$$
Here we use only \eqref{eq:ind} for $\mathcal V$. We used the positive
kernel estimate in Section~\ref{pos} only for graphs of dimension
$1\le d<n$.

Finally, we take $t=0$ and $d=n$ in Theorem~\ref{abstract}.
By the derivative estimates of $\mathcal K_\tau$ and Taylor's
formula, we have \eqref{eq:third} as shown after that theorem.
Since the adjoint of $T_{\sigma,i}^\tau$ is $-T_{w,i}^\tau$,
the two polynomial tests above imply
$\cB_{T_{\sigma,i}^\tau}+\cB_{(T_{\sigma,i}^\tau)^*}\le C_{n,\chi,C_W}G$.
Applying Theorem~\ref{abstract} to each component, we obtain
$$
 \|T_\sigma^\tau f\|_{2,w}^2
 =\sum_{i=1}^n\|T_{\sigma,i}^\tau f\|_{2,w}^2
 \le C_{n,\chi,C_W} G^2\|f\|_{2,\sigma}^2 .
$$
In Section~\ref{pos} we used \eqref{eq:increase} to bound the
error in enlarging the truncation interval. In
\eqref{eq:patchsum} the radii in each nonzero term belong to
$\mathcal I_{R_*}$. Hence $G=G(R_*)$ with the original
$B_0,\lambda,W$. Taking the supremum over $\tau\in\mathcal I_{R_*}$
proves \eqref{eq:main}.

For $W=W_\phi$, $C_W$ is independent of $\phi$. Applying
\eqref{eq:main} in both directions and taking the supremum over
$\phi\ge\psi$ gives \eqref{input}. This proves Theorems~\ref{thm:main} and~\ref{thm}.\qed

\section{Formal adjoints and the Poisson conditions}\label{sec:further}
We return to $n\ge1$, $1<p<\infty$ and the measures $\s,\w$
of Theorem~\ref{thm}.

\subsection{A given pair of formal adjoints}\label{forms}
Let $\mathcal S$ be the linear span of the indicators of bounded
boxes with sides parallel to the axes. We allow open or closed
endpoints and sides of length zero.
Suppose we are given two linear operators
$T_\s\colon\mathcal S\to L^1_{\rm loc}(\w;\R^n)$ and
$T_\w\colon\mathcal S\to L^1_{\rm loc}(\s;\R^n)$ such that
for real-valued $f,g\in\mathcal S$,
$$
 \mathcal B(f,g)=\int_{\R^n} (T_\s f)g\,d\w=-\int_{\R^n} f(T_\w g)\,d\s,
$$
and, if $\dist(\supp f,\supp g)>0$,
$$
 \mathcal B(f,g)=\iint_{\substack{x,y\in\R^n\\x\ne y}} K(x-y) f(y)g(x)\,d\s(y)d\w(x).
$$
Write $\T_{\mathcal B}$ and $\T_{\mathcal B}^{\rm gl}$ for the
sums of the two local and the two global quadratic testing
constants, respectively, for $T_\s,T_\w$ on closed cubes.
Denote by $\|\mathcal B\|_p$ the least $C$ for which
$|\mathcal B(f,g)|\le C\nm f p\s\nm g{p'}\w$ for all
$f,g\in\mathcal S$, where we take the Euclidean norm in $\R^n$.

\begin{theorem}\label{formal}
For $n\ge1$ and $1<p<\infty$ we have
$$
 \|\mathcal B\|_p\simeq_{n,p} \T_{\mathcal B}^{\rm gl}
       \simeq_{n,p}\T_{\mathcal B},\qquad
 \N_p\lesssim_{n,p}\T_{\mathcal B}.
$$
If $\N_p<\infty$, we can choose $T_\s,T_\w$ as above with
$\|\mathcal B\|_p\le\N_p$ and
$\mathcal B(\one_{\{z\}},\one_{\{z\}})=0$ for all $z\in\R^n$.
\end{theorem}

\begin{proof}
Let $\|\mathcal B\|_p<\infty$ and fix $f\in\mathcal S$. By
duality each component of $g\mapsto\mathcal B(f,g)$ is given
by a function in $L^p(\w)$ of norm at most
$\|\mathcal B\|_p\nm f p\s$. Taking $g$ to be the indicator
of any bounded box shows that this function agrees with the
corresponding component of $T_\s f$ $\w$-almost everywhere.
Similarly, fixing $g$ gives the bound for $T_\w g$ in
$L^{p'}(\s)$. The random sign argument in Section~\ref{sec:two-tests}
now gives both global testing conditions.

\step{Estimates on cubes}
Conversely, suppose that $\T_{\mathcal B}<\infty$. For $Q\in\G$
put $h_Q=\one_Q T_\s\one_Q$ and $h_Q^*=\one_Q T_\w\one_Q$.
We first verify \eqref{diff} and the inequality $\le$ in
\eqref{comm} for these functions.

For a closed box $I$, the function $T_\s\one_I$ coincides with the
integral of $K(x-y)$ over $I$ for $\w$-almost every $x\notin I$.
Indeed, their integrals agree on every box at positive distance
from $I$, and a countable collection of such boxes covers $I^c$.
Applying this argument to $\one_Q-\one_A$ for $A\subset Q$, we
obtain \eqref{diff} for $\w$-almost every $x\in A$ satisfying
$\dist(x,Q\setminus A)>0$.

To prove the inequality in \eqref{comm}, fix $Q\in\G$ and divide $Q$ into
$2^{jn}$ subcubes $I$ of equal size. Since the boundaries of these
cubes have measure zero for both $\s$ and $\w$, it follows from
the two expressions for $\mathcal B$ that we may disregard the
values of the characteristic functions on the boundaries.
Put $c_j(x)=c_I$ on $I^\circ$. The coefficient of
$\mathcal B(\one_I,\one_J)$ is $(c_J-c_Q)-(c_I-c_Q)=c_J-c_I$.
Hence
\begin{align*}
 &\int_Q(c_j(x)-c_Q)\cdot h_Q(x)\,d\w(x)
   +\int_Q(c_j(y)-c_Q)\cdot h_Q^*(y)\,d\s(y)\\
 &=\sum_{I\ne J}(c_J-c_I)\cdot\mathcal B(\one_I,\one_J)\\
 &=\sum_{I\ne J}\int_J\int_I
       \frac{(c_J-c_I)\cdot(x-y)}{|x-y|^{n+1}}\,d\s(y)d\w(x).
\end{align*}
In the last equality we used the kernel formula on $J^\circ$.
In each coordinate the intervals either coincide or have
disjoint interiors. Thus each product in $(c_J-c_I)\cdot(x-y)$
is nonnegative for $x\in J^\circ$, $y\in I^\circ$. After taking
the inner product we can therefore use Tonelli's theorem even
when $I,J$ share a face.

Off the dyadic boundaries $c_j(x)\to x$, and any two distinct
points eventually lie in different subcubes. Since $h_Q,h_Q^*$
are locally integrable, we may use dominated convergence on the
left. Fatou's lemma on the right gives the inequality $\le$ in
\eqref{comm}. We can now apply the proof in
Sections~\ref{factor}--\ref{sec:two-tests} with $\T=\T_{\mathcal B}$,
since it uses only this inequality, \eqref{diff} and the local
quadratic testing conditions for $h_Q,h_Q^*$. We obtain
$\N_p\lesssim_{n,p}\T_{\mathcal B}$.

\step{The estimate for $\mathcal B(f,g)$}
Let $f=\sum_I f_I\one_I$ and $g=\sum_I g_I\one_I$, where the
sums are over a finite family of cubes of the same generation
in $\G_1$. For $I\ne J$ we have
$$
 \mathcal B(\one_I,\one_J)
  =\lim_{k\to\infty}\int_J R_\s^{1/k,k}\one_I\,d\w .
$$
Indeed, $\w(I\cap J)=0$ and for $\w$-almost every $x\in J\setminus I$,
$R_\s^{1/k,k}\one_I(x)=T_\s\one_I(x)$ once $k$ is sufficiently
large, depending on $x$. The uniform $L^p(\w)$ bound gives
uniform integrability on $J$ since $p>1$ and $\w(J)<\infty$.

For fixed $k$ the sum on the right with coefficients $f_I g_J$
over $I\ne J$ is
$\int_{\R^n}(R_\s^{1/k,k}f)g\,d\w
-\sum_I f_I g_I\int_I R_\s^{1/k,k}\one_I\,d\w$.
Each term is bounded in absolute value by $\N_p\nm f p\s\nm g{p'}\w$.
For the second term we apply the norm bound to each $\one_I$
and then H\"older's inequality to the sum over $I$. We now let
$k\to\infty$. For $I=J$ the local testing condition gives
$$
 \sum_I |f_I g_I|\,|\mathcal B(\one_I,\one_I)|
 \le \T_{\mathcal B}\sum_I |f_I g_I|\s(I)^{1/p}\w(I)^{1/p'}
 \le \T_{\mathcal B}\nm f p\s\nm g{p'}\w .
$$
This proves the bound for grid step functions. They are dense
in both spaces by uniform approximation of continuous functions
of compact support on half-open grid cubes in a fixed bounded set.

Fix a grid step function $g$. In the first variable the bounded
extension is represented componentwise by $L^{p'}(\s)$ functions
whose integrals on all grid cubes agree with those of $-T_\w g$.
These cubes determine locally finite signed measures. Thus the
functions agree $\s$-almost everywhere, giving equality of the
two forms for every $f\in\mathcal S$. Fixing such an $f$ and
arguing in the second variable gives equality for all $g\in\mathcal S$.

Finally, if $\N_p<\infty$, choose a subsequence along which
the pairings converge on countable dense subsets of $L^p(\s)$
and $L^{p'}(\w)$. By the uniform bound
we obtain a weak operator limit $T_\s$ of $R_\s^{1/k,k}$ with
$\|T_\s\|\le\N_p$. Put $(T_\w)_i=-(T_\s)_i^*$.
For $f,g\in\mathcal S$ with $\dist(\supp f,\supp g)>0$ the
kernel formula holds for all large $k$. For $f=g=\one_{\{z\}}$
the pairing vanishes for every $k$.
\end{proof}

For example, take $\s=\w=\delta_z$ and any $v\in\R^n$.
Setting $T_\s f(z)=vf(z)$ and $T_\w g(z)=-vg(z)$ gives a pair
as in Theorem~\ref{formal} with $\|\mathcal B\|_p=|v|$ and
$\N_p=0$. Thus the value of the form at a common point mass
can affect its norm.

\subsection{The Hilbert transform on step functions}\label{sec:step-line}

On the line we give the $L^p$ analogue of the formulation in
\cite[Section~2.1]{Hyt}. Let $E$ be the set of endpoints of a
dyadic grid on $\R$ with interval lengths $2^k$, $k\in\mathbb Z$.
Suppose that $\s$ and $\w$ have no point masses in $E$.
Denote by $\mathcal S_E$ the linear span of the
characteristic functions of all bounded intervals $[a,b)$ with
$a,b\in E$. Each such interval is a finite union of grid intervals
of equal length.

Suppose that the bilinear form $\mathcal B$ is given only on
$\mathcal S_E\times\mathcal S_E$ and that
$$
 \mathcal B(f,g)=\iint_{\substack{x,y\in\R\\x\ne y}}\frac{f(y)g(x)}{x-y}\,d\s(y)d\w(x)
$$
when the supports are at positive distance from each other.
For such a form the local quadratic testing condition reads
$$
 \left|\sum_i c_i\mathcal B(\one_{I_i},\one_{I_i}g_i)\right|
 \le C\vn{(c_i\one_{I_i})_i}{p}{\s}\vn{(g_i)_i}{p'}{\w},
$$
where $I_i=[a_i,b_i)$, $a_i,b_i\in E$, and $g_i\in\mathcal S_E$.
We use the transposed form with the measures and exponents
interchanged for the dual condition, and replace $\one_{I_i}g_i$
by $g_i$ for the global conditions. As in Theorem~\ref{formal},
the norm of the extension is comparable to the sum of the two
local testing constants and to the sum of the two global ones.

Assume the two local conditions. We first define $T_\s\one_I$
for $I=[a,b)$, $a,b\in E$. Taking just $I$ in the above
inequality and using duality gives an $L^p(\w|_I)$ function
representing $\mathcal B(\one_I,g)$ for $g=\one_Ig$.
To define $T_\s\one_I$ on $J=[b,c)$, $c\in E$, $c>b$, write
$$
 \mathcal B(\one_I,g)=\mathcal B(\one_{I\cup J},g)
                      -\mathcal B(\one_J,g),\qquad g=\one_Jg.
$$
Testing on $I\cup J$ and $J$ bounds the right hand side by
$C\big(\s(I\cup J)^{1/p}+\s(J)^{1/p}\big)\|g\|_{L^{p'}(\w)}$.
Thus $T_\s\one_I\in L^p(\w|_J)$. Increasing $c$ leaves this
function unchanged on $J$ by density of the step functions
there. Letting $c\to\infty$ in $E$ and arguing similarly to the
left of $a$, we obtain $T_\s\one_I\in L^p_{\rm loc}(\w)$.
We define $T_\w$ in the same way using $-\mathcal B(g,f)$ in
place of $\mathcal B(f,g)$. Both operators are linear by uniqueness
and satisfy the local quadratic tests by duality for finite sequences.

Fix $z_0\in E$. At every sufficiently fine generation the
endpoints are $z_0+2^k\mathbb Z$. Hence
$E=z_0+\bigcup_{k\in\mathbb Z}2^k\mathbb Z$. All the intervals
in $\G$ and their dyadic subintervals have endpoints in $E$,
and we may take them half-open since $\s(E)=\w(E)=0$.

To prove \eqref{diff} we integrate against indicators of
intervals with endpoints in $E$ and closure in $A^\circ$.
They are at positive distance from $Q\setminus A$ and determine
the integrals on $A^\circ$. The proof of the inequality $\le$ in
\eqref{comm} uses only subdivisions with endpoints in $E$.
Thus the proof of Theorem~\ref{formal} gives the bound for grid
step functions. This includes any $f,g\in\mathcal S_E$, since
both are constant on the intervals of a common generation of
$\G_1$. By density $\mathcal B$ extends uniquely to a bounded form.

Now take two bounded intervals at positive distance from each
other. Approximate them by half-open intervals with endpoints
in $E$, approaching included endpoints from outside and excluded
endpoints from inside. For a singleton take intervals shrinking
to the point. The indicators converge pointwise and we can keep
at least half the original distance between the intervals.
Dominated convergence gives the kernel formula.

If the intervals are disjoint and adjacent, one of them omits
the common endpoint. Exhaust that interval from within by
intervals at positive distance from the other. The pairings
converge by boundedness and the integrals by monotone convergence,
since $1/(x-y)$ has constant sign on the product of the two
intervals. By linearity the formula holds for step functions
supported on disjoint intervals. The random sign argument in
Section~\ref{sec:two-tests} gives both global testing conditions for
the extension, with arbitrary endpoints.

\subsection{The Poisson conditions for all exponents}\label{counter}
We now deduce both Poisson inequalities from the two local
quadratic tests and consider testing outside the cubes.

For $n\ge1$ and $1<p<\infty$, replace the outer $\one_{Q_i}$ in
\eqref{test} by $\one_{Q_i^c}$ and denote the resulting testing
constant by $\T_{p,\out}$. Let $\PP_p$ be the least constant
for which
\begin{equation}\label{poisson}
 \vn{\left(\one_{Q_i}\int_{Q_i^c}
        \frac{|f_i(y)|}{|y-c_{Q_i}|^n}\,d\s(y)\right)_i}{p}{\w}
 \le \PP_p\vn{(f_i)_i}{p}{\s}.
\end{equation}
Since $|y-c_Q|\ge\ell(Q)/2$ on $Q^c$, we have
$|y-c_Q|\le\ell(Q)+|y-c_Q|\le3|y-c_Q|$ there. Thus either
denominator gives an equivalent condition. Interchanging
$\s,\w$ and replacing $p$ by $p'$ gives $\T_{p',\out}^*$ and
$\PP_{p'}^*$.

\begin{theorem}\label{all}
Let $n\ge1$ and $1<p<\infty$. Denote by $\T$ the sum of the two
local quadratic testing constants for the sharp truncations,
the smooth truncations or a pair as in Section~\ref{forms}.
Then
$$
 \PP_p+\PP_{p'}^*\lesssim_{n,p}\T .
$$
Moreover, for any finite sequence of radii $s_i>0$,
\begin{equation}\label{seqann}
 \vn{(A_{s_i}^\s f_i)_i}{p}{\w}\lesssim_{n,p}\T
        \vn{(f_i)_i}{p}{\s}.
\end{equation}
For both the sharp and the smooth truncations the local testing
inequalities hold with constant $C_{n,p}\T$ when the radii $a_i,b_i$
are chosen separately for each $i$. The same conclusions hold with
the measures and the exponents interchanged.
\end{theorem}

\begin{proof}
By interchanging the measures and the exponents we may assume
that $p\ge2$. We use only the estimates in Sections~\ref{factor}
and~\ref{tails} and the proof of \eqref{synthetic}.

For $p>2$ let $r,q$ be as in Section~\ref{factor}. In the case of
a given pair of formal adjoints, we use the inequality proved in
Section~\ref{forms} in place of \eqref{comm}. Thus for each $v_0\ge0$
with $\|v_0\|_{L^r(\w)}\le1$ there exist $u,v$ such that
$$
 v\ge v_0,\quad \|u\|_{L^r(\s)}+\|v\|_{L^r(\w)}\lesssim_{n,p}1,
 \qquad \A(\mu,\nu)\lesssim_{n,p}\T.
$$
When $p=2$, we take $u=v=v_0=1$ and $r=\infty$.

\step{Poisson and annular operators}
We consider the following three kernels
$$
 \frac{\one_Q(x)\one_{Q^c}(y)}{|y-c_Q|^n},\qquad
 \frac{\one_{Q^c}(x)\one_Q(y)}{|x-c_Q|^n},\qquad
 s^{-n}\one_{\{s\le|x-y|<2s\}} .
$$
For each $i$, let $P^\lambda_i$ denote the operator associated
with one of these kernels and the measure $d\lambda(y)$, where
the cube or the radius may depend on $i$. We claim that
$\|P^\mu_i\|_{L^2(\mu)\to L^2(\nu)}\le C_n \A(\mu,\nu)$.
For the first kernel the square of the norm is
$\nu(Q)\int_{Q^c}|y-c_Q|^{-2n}\,d\mu(y)$, since the range
consists of multiples of $\one_Q$. The second gives the same
formula with $\mu,\nu$ interchanged by duality. In both formulas
we may first integrate over $Q^c\cap B(0,R)$ and let $R\to\infty$.
If the factor in front of the integral vanishes, so does the
operator. For the third kernel we use \eqref{ann}.

As $P_i^\s f_i=P_i^\mu(uf_i)$ and $v_0\le v$, we obtain
\begin{align*}
 \sum_i\int_{\R^n} |P_i^\s f_i|^2v_0\,d\w
 &\le \sum_i\int_{\R^n} |P_i^\mu(uf_i)|^2\,d\nu
 \lesssim_{n,p}\T^2\int_{\R^n}\sum_i|f_i|^2u\,d\s
 \lesssim_{n,p}\T^2\vn{(f_i)_i}{p}{\s}^2 .
\end{align*}
Taking the supremum over $v_0$ gives the estimate for $\PP_p$
from the first kernel and \eqref{seqann} from the third.
By duality on the sequence spaces the second kernel gives the
bound for $\PP_{p'}^*$. The third kernel is symmetric, so the
same argument gives \eqref{seqann} with $p,\s,\w$ replaced by
$p',\w,\s$.

\step{The local tests with different radii}
Fix finitely many closed cubes $Q_i$ and radii $0<a_i<b_i$.
In taking the weak limits and in both separation arguments of
Lemma~\ref{weight}, we include the $Q_i$ and all the cubes $A_C$
used in proving \eqref{synthetic} for $s=a_i,b_i$. There are
only finitely many such cubes. We use the original maximal
functions since \eqref{reg} is needed only on $\G$. Increasing
$u$ in the last step of Lemma~\ref{weight} preserves
\eqref{mixed} on the additional cubes.

The boundaries may now have positive measure. Order the closed
subcubes $C$ of $Q_i$ in the subdivision and assign each $x$ to
the first $C$ containing it. Then $x\in A_C$ and
$\dist(x,Q_i\setminus A_C)\ge t\ge s$. Thus for all
large $j$ the difference of the two truncated integrals on this
set is the integral over $Q_i\setminus A_C$. Hence \eqref{diff}
holds almost everywhere on the part assigned to $C$, including
its intersection with $\partial A_C$. For a given form the
same conclusion follows from Section~\ref{forms}.
We bound the integral over $|x-y|=s$
in absolute value by $A_s^\mu(u\one_{Q_i})$. Since $A_C\subset5C$,
the overlap including boundaries is at most $6^n$. This proves
both inequalities in \eqref{synthetic} on $Q_i$ for $a_i,b_i$
and either choice of truncation.

Denote these operators by $S_{i,\s}$ and $S_{i,\w}$. We square
the first inequality in \eqref{synthetic} for $Q_i$, multiply
by $|c_i|^2$ and sum in $i$. Taking the supremum over $v_0$
gives the forward testing condition. For the reverse test we let
$$
 F=\Big(\sum_i |c_i\one_{Q_i}S_{i,\w}\one_{Q_i}|^2\Big)^{1/2},
 \qquad G=\Big(\sum_i |c_i|^2\one_{Q_i}\Big)^{1/2}.
$$
By H\"older's inequality and the second bound in \eqref{synthetic},
$$
 \nm F{p'}\s^2\le\|u\|_{L^r(\s)}\int_{\R^n} F^2/u\,d\s
 \lesssim_{n,p}\T^2\int_{\R^n} G^2/v\,d\w
 \le C_{n,p}\T^2\int_{\R^n} G^2/v_0\,d\w .
$$
For $p>2$, taking the infimum over $v_0$ as in Lemma~\ref{weight}
gives the required bound. For $p=2$ it suffices to take $v_0=1$.
\end{proof}

\subsection{Quadratic weak boundedness}\label{remaining}
The two Poisson bounds in Theorem~\ref{all} follow from the
estimates in Sections~\ref{factor}--\ref{finish}. To prove the
norm inequality in Section~\ref{sec:two-tests} for $p\ge2$ we
also used the following estimate with $b=u$ and $b_*=v^{-1}$.
\begin{equation}\label{needed}
 \cN_L\le C_{n,p}\big(\A(\mu,\nu)+\cT_L(b)+\cT_L^*(b_*)\big).
\end{equation}
In fact, we have verified in Section~\ref{sec:two-tests} that
$(b,\mu)$ and $(b_*,\nu)$ satisfy \eqref{eq:g-reg} uniformly in
$v_0$. Hence \eqref{needed} follows from Theorem~\ref{Tb}, proved
in Section~\ref{sec:tbside}, with a constant independent of $L$
and $v_0$.

We next consider the quadratic weak boundedness condition. Two
cubes are adjacent if their closures meet and their interiors are
disjoint. We denote by $\mathfrak W_p$ the least constant such that
$$
 \sum_i |a_i b_i|\,\big|\av{R_\s^{s_i,t_i}\one_{I_i},\one_{J_i}}_\w\big|
 \le \mathfrak W_p\,\vn{(a_i\one_{I_i})_i}{p}{\s}
                  \vn{(b_i\one_{J_i})_i}{p'}{\w}
$$
for all finite families of adjacent pairs $I_i,J_i$ with
$\ell(I_i)=\ell(J_i)$, all scalars $a_i,b_i$ and all radii
$0<s_i<t_i$. The absolute value on the left denotes the Euclidean
length of the pairing. For a given form $\mathcal B$ we define
$\mathfrak W_p(\mathcal B)$ by replacing the pairing in this
inequality by $\mathcal B(\one_{I_i},\one_{J_i})$.
For intervals on the line, the absolute value is inside the sum
as in \cite[(4.9)]{HV}. Placing it outside gives the same constant,
since we may choose the sign of each $b_i$ separately.

\begin{corollaryplain}
For $\T=\T_{p,\loc}+\T^*_{p',\loc}$ and $1<p<\infty$ we have
$$
 \N_p\simeq_{n,p}\T_p+\T^*_{p'}\simeq_{n,p}\T
 \simeq_{n,p}\T+\PP_p+\PP_{p'}^*+\mathfrak W_p .
$$
The same estimates hold for smooth truncations. For a pair as in
Section~\ref{forms} we have
$$
 \|\mathcal B\|_p\simeq_{n,p}\T_{\mathcal B}^{\rm gl}
 \simeq_{n,p}\T_{\mathcal B}
 \simeq_{n,p}\T_{\mathcal B}+\PP_p+\PP_{p'}^*+\mathfrak W_p(\mathcal B).
$$
\end{corollaryplain}
\begin{proof}
We first estimate the sum for arbitrary pairs of cubes.
By the Cauchy--Schwarz inequality in $i$ and H\"older's inequality
in $x$, we have
\begin{align*}
 \sum_i |a_i b_i|\,\big|\av{R_\s^{s_i,t_i}\one_{I_i},\one_{J_i}}_\w\big|
 &\le \vn{(a_i R_\s^{s_i,t_i}\one_{I_i})_i}{p}{\w}
           \vn{(b_i\one_{J_i})_i}{p'}{\w}\\
 &\lesssim_{n,p}\T\,\vn{(a_i\one_{I_i})_i}{p}{\s}
                 \vn{(b_i\one_{J_i})_i}{p'}{\w}.
\end{align*}
In the last inequality we used Theorem~\ref{thm}, since the
radii $s_i,t_i$ may depend on $i$. For a given form, the first
norm on the right with $T_\s$ in place of $R_\s^{s_i,t_i}$ is
bounded by the global testing condition in Theorem~\ref{formal}.
Combining these estimates with Theorem~\ref{all} gives both
assertions. When $n=1$ this proves the equivalence in \cite[(4.10)]{HV},
both for the truncations and for the given form. In fact the
above argument applies to intervals of arbitrary lengths and
with any choice of endpoints, since we have the norm inequality.
For countable families the estimates follow by
applying the finite inequalities to the first $m$ terms and
letting $m\to\infty$ by monotone convergence.
\end{proof}

\subsection{Testing outside the cubes}\label{sec:outside-line}
\begin{proposition}\label{outone}
For $n\ge1$, $1<p<\infty$ and either family of truncations,
$$
 \PP_{p'}^*\lesssim_{n,p}\T_{p,\out},\qquad
 \PP_p\lesssim_{n,p}\T^*_{p',\out}.
$$
The same bounds hold for a given pair of formal adjoints.
\end{proposition}

\begin{proof}
It suffices to consider $p\ge2$, since we may interchange the two
measures and the exponents. For $x\in Q^c$ let
$k_Q(x)=\int_Q K(x-y)\,d\s(y)$. The truncated integrals converge
pointwise to $k_Q$ on $Q^c$. By Fatou's lemma the functions
$\one_{Q^c}k_Q$ satisfy the exterior testing inequality with the
same constant. For a given pair this follows from the integral
representation off $Q$ in Section~\ref{forms}.

To prove the first inequality, assume that $\T_{p,\out}<\infty$.
We note that the two separation arguments in Lemma~\ref{weight}
can be used separately. Applying the first one to $\one_{Q^c}k_Q$
gives
$$
 \int_{Q^c}|k_Q|^2\,d\nu\lesssim_{n,p}\T_{p,\out}^2 U(Q)
 \qquad(Q\in\G).
$$
Here we take $q=(r+1)/2$ if $p>2$ and use constant densities
if $p=2$. For $|x-c_Q|\ge2\sqrt n\,\ell(Q)$ the component of
$k_Q(x)$ in the direction $x-c_Q$ is bounded below by
$c_n\s(Q)|x-c_Q|^{-n}$. Multiplying the preceding estimate by
$\mu(Q)$ and using \eqref{a2}, we obtain
\begin{equation}\label{faronly}
 \mu(Q)\int_{|x-c_Q|\ge 2\sqrt n\,\ell(Q)}
       |x-c_Q|^{-2n}\,d\nu(x)\lesssim_{n,p}\T_{p,\out}^2 .
\end{equation}
To estimate the integral closer to $Q$, we first bound $\cM(B)$
for an arbitrary cube $B$. For each dyadic $s$ we consider the
pairs $x,y\in B$ with $s\le|x-y|<2s$. We cover $B$ in the
$y$ variable by cubes $Q\in\G_1$ of side $\eta s$, where
$0<\eta<1/(8\sqrt n)$ is dyadic and depends only on $n$.
If $y\in Q$, then $2\sqrt n\,\ell(Q)<s/2\le|x-c_Q|\le3s$.
Thus by \eqref{faronly} the measure of these pairs for each $Q$
is at most $C_{n,p}\T_{p,\out}^2s^{2n}$. Summing over the cubes
and then over $s$ as in the proof of \eqref{puncture}, we get
$\cM(B)\lesssim_{n,p}\T_{p,\out}^2\ell(B)^{2n}$.

For the given cube $B$, let $Q=P_0$ be the cube chosen in
Section~\ref{tails} with $B$ as the initial cube. For
$|x-c_Q|\ge2\sqrt n\,\ell(Q)$ we use \eqref{faronly} and
$\mu(B)\le\mu(Q)$. In the remaining region the pairs $y\in B$,
$x\in B^c$ lie off the diagonal in a fixed dilate of $B$.
The estimate for $\cM$ on this dilate gives the desired bound
for this part. This proves the one-tailed estimate with the
factor $\mu(B)$. It is precisely the estimate needed for the
second kernel in the proof of Theorem~\ref{all}. By duality,
the corresponding sequence inequality gives the bound for
$\PP_{p'}^*$.

For the other inequality we assume $\T^*_{p',\out}<\infty$.
The second separation argument gives
$\int_{Q^c}|k_Q^*|^2\,d\mu\lesssim_{n,p}(\T^*_{p',\out})^2V(Q)$,
where $k_Q^*$ is defined with $\w$ in place of $\s$. Using
$\nu(Q)V(Q)\le C_{n,p}\w(Q)^2$ in the preceding argument,
we obtain the one-tailed estimate with the factor $\nu(B)$.
The bound for $\PP_p$ now follows by considering the first
kernel in the proof of Theorem~\ref{all}.
\end{proof}

\step{The case $n=1$}
We show that for the
truncations and also for a given pair of formal adjoints,
$$
 \T_{p,\out}+\T_{p',\out}^*\simeq_p\PP_p+\PP_{p'}^* .
$$
In view of Proposition~\ref{outone}, it suffices to estimate the
two testing constants by the sum of the two Poisson constants.

We may use intervals with either choice of endpoints in
\eqref{poisson}. Indeed, approximate each interval by closed
intervals, keeping an included endpoint fixed and approaching an
excluded endpoint from inside. For a singleton we use decreasing
closed intervals with the given point as center. The indicators
converge pointwise and the centers converge. Applying Fatou's
lemma first in $y$ and then in $x$ proves the assertion.

For each $i$ let $L_i$ and $R_i$ be complementary half-lines with
common endpoint $e_i$. Either half-line may be on the left, and
we assign $e_i$ to just one of them. We claim that
$$
 \vn{\left(\one_{R_i}(x)\int_{L_i}
                 \frac{|f_i(y)|}{|x-y|}\,d\s(y)\right)_i}{p}{\w}
 \lesssim_p(\PP_p+\PP_{p'}^*)\vn{(f_i)_i}{p}{\s}.
$$
For $y\in L_i$ and $x\in R_i$ we have
$|x-y|=|x-e_i|+|y-e_i|$. Hence the kernel in this estimate is
bounded by $L_{e_i}(x,y)$ of Lemma~\ref{rad}. The proof of that
lemma uses only the two one-tailed conditions. We shall deduce
these conditions for a new pair of measures from the two Poisson
inequalities.

Let $\PP=\PP_p+\PP_{p'}^*<\infty$. For an interval $I$ let
$P_I^\s$ denote either of the two operators with kernels
$$
 \frac{\one_I(x)\one_{I^c}(y)}{|y-c_I|},\qquad
 \frac{\one_{I^c}(x)\one_I(y)}{|x-c_I|}.
$$
The first family satisfies the sequence inequality in
\eqref{poisson}. For the second family the sequence inequality
follows by duality from the one defining $\PP_{p'}^*$.

Suppose first that $p>2$. Let $r=p/(p-2)$ and fix $v_0\ge0$ in
the unit ball of $L^r(\w)$. By H\"older's inequality and the two
sequence inequalities, for $\lambda_j\ge0$ and $g_j\in L^p(\s)$,
$$
 \sum_j\lambda_j\int_{\R} |P_{I_j}^\s g_j|^2v_0\,d\w
 \le \PP^2\left\|\sum_j\lambda_j |g_j|^2\right\|_{L^{r'}(\s)}.
$$
Here we sum separately over the indices for the two kernels.
In each sum the $L^{r'}(\s)$ norm is bounded by the norm of the
full sum on the right. Also $\PP_p^2+(\PP_{p'}^*)^2\le \PP^2$.
If $\PP=0$, both families vanish as operators and we may choose
any nonnegative $u$ of norm at most one in the next estimate.
For $\PP>0$ we use the first separation argument in Lemma~\ref{weight},
with $|g_j|^2$ in place of $\one_{Q_j}$. Since $r'=p/2$, the
maps $u\mapsto\int_{\R} |g_j|^2u\,d\s$ are weakly continuous on
$L^r(\s)$. Thus we can choose one nonnegative $u$ in its unit
ball such that
$$
 \int_{\R} |P_I^\s g|^2v_0\,d\w\le \PP^2\int_{\R} |g|^2u\,d\s
$$
for all $I,g$ and both kernels. As in Lemma~\ref{weight}, we
add to $u$ a function of norm at most one which has a positive
lower bound on each compact set. Thus $\|u\|_{L^r(\s)}\le2$.

Set $d\mu=u^{-1}d\s$ and $d\nu=v_0\,d\w$. For bounded $f$ of
compact support, take $g=f/u$ in the last inequality. We have
$g\in L^p(\s)$ and
$$
 \|P_I^\mu f\|_{2,\nu}\le \PP\|f\|_{2,\mu}.
$$
By the formulas for the norms of these two operators in the proof
of Theorem~\ref{all}, we obtain $\A(\mu,\nu)\le\sqrt2\,\PP$.
For $p=2$ the same bound follows directly by taking $u=v_0=1$.

We now apply Lemma~\ref{rad} with $z=e_i$ to $u|f_i|$. The
constant in that lemma is independent of $e_i$. Thus
\begin{align*}
 \sum_i\int_{R_i}\left(\int_{L_i}
      \frac{|f_i(y)|}{|x-y|}\,d\s(y)\right)^2 v_0(x)\,d\w(x)
 &\lesssim \PP^2\sum_i\int_{\R} |u f_i|^2\,d\mu\\
 &=\PP^2\int_{\R}\sum_i|f_i|^2u\,d\s
 \lesssim \PP^2\vn{(f_i)_i}{p}{\s}^2 .
\end{align*}
For $p>2$ we take the supremum over $v_0$. For $1<p<2$ we
interchange the measures and the two half-lines and apply the
estimate at $p'$ by duality. This proves the claim.

For a closed interval $I_i$ take first the left and then the
right component of $I_i^c$ as $R_i$, and let $f_i=c_i\one_{I_i}$.
The absolute value of either truncated kernel is bounded by
$1/|x-y|$, even if we choose different radii for different $i$.
For a given form we use the integral representation off $I_i$ in
Section~\ref{forms}. The claim gives the bound for $\T_{p,\out}$.
Interchanging the measures and the exponents gives the bound
for $\T_{p',\out}^*$.

\step{Adjacent intervals}
If $I_i$ and $J_i$ are disjoint adjacent intervals, choose
$L_i\supseteq I_i$ and $R_i\supseteq J_i$. Applying the claim to
$c_i\one_{I_i}$ and using the Cauchy--Schwarz inequality in $i$ and H\"older's
inequality in $x$ with $(|b_i|\one_{J_i})_i$, we obtain
$$
 \sum_i |c_i b_i|\left|\int_{J_i}H_\s^{s_i,t_i}\one_{I_i}\,d\w\right|
 \lesssim_p \PP\vn{(c_i\one_{I_i})_i}{p}{\s}
                  \vn{(b_i\one_{J_i})_i}{p'}{\w}.
$$
Here $0<s_i<t_i$ and the lengths of $I_i$ and $J_i$ may be
different. The estimate holds also for the smooth truncations.
If both intervals contain their common endpoint $e_i$, apply the
estimate to $I_i\setminus\{e_i\},J_i$ and to
$\{e_i\},J_i\setminus\{e_i\}$. The kernel of each truncation
vanishes at $(e_i,e_i)$.

For a given form the same estimate holds on disjoint intervals.
Indeed, testing on intervals at positive distance from $I$ gives
the kernel formula off $\overline I$. At an
excluded endpoint $e$ with $\w(\{e\})>0$, the adjoint identity gives
$$
 \w(\{e\})T_\s\one_I(e)=-\int_I T_\w\one_{\{e\}}\,d\s
       =\w(\{e\})\int_I\frac{d\s(y)}{e-y}.
$$
The last integral converges absolutely since
$T_\w\one_{\{e\}}\in L^1_{\rm loc}(\s)$ and this function equals
$\w(\{e\})/(y-e)$ off $e$ for $\s$-almost every $y$.

If both intervals contain $e_i$, we also have to estimate
$\mathcal B(\one_{\{e_i\}},\one_{\{e_i\}})$. For $h>0$ put
$A_{i,h}=[e_i-h,e_i+h]$. Pair
$c_i\one_{A_{i,h}}T_\s\one_{A_{i,h}}$ with $b_i\one_{\{e_i\}}$.
Summing the absolute values and applying the local quadratic testing
condition gives the bound
$\T_{\mathcal B}\vn{(c_i\one_{A_{i,h}})_i}{p}{\s}
\vn{(b_i\one_{\{e_i\}})_i}{p'}{\w}$.
By the adjoint identity, as $h\downarrow0$,
$$
 \mathcal B(\one_{A_{i,h}},\one_{\{e_i\}})
 =-\int_{A_{i,h}}T_\w\one_{\{e_i\}}\,d\s
 \longrightarrow \mathcal B(\one_{\{e_i\}},\one_{\{e_i\}}).
$$
By dominated convergence in the first norm and
$\{e_i\}\subset I_i\cap J_i$, we obtain
$$
 \sum_i|c_i b_i\,\mathcal B(\one_{\{e_i\}},\one_{\{e_i\}})|
 \le \T_{\mathcal B}\vn{(c_i\one_{I_i})_i}{p}{\s}
                   \vn{(b_i\one_{J_i})_i}{p'}{\w}.
$$
In the example following the proof of Theorem~\ref{formal}, both
Poisson constants vanish whereas the value of the form at the common
point mass may be nonzero.

\step{A counterexample for $n\ge2$}
In the plane, Grigoriadis and Paparizos \cite{GP} gave a
counterexample to off-testing for $p=2$. We now give an example
for every $n\ge2$ and $1<p<\infty$ for which the two Poisson
conditions and quadratic weak boundedness hold, while testing
outside the cubes fails.

\begin{proposition}\label{bad}
For each $n\ge2$ and $1<p<\infty$ there are measures such that
$$
 \PP_p+\PP_{p'}^*<\infty,\qquad
 \T_{p,\out}+\T_{p',\out}^*=\infty .
$$
For this pair $\mathfrak W_p<\infty$ and at least one of the
two local testing conditions fails.
\end{proposition}

\begin{proof}
We first consider the case $p\ge2$. Let $m=n-1$ and write
$x=(u,t)\in\R^m\times\R$. We define the measures by
$$
 d\s=du\,\delta_0(dt),\qquad d\w=\one_{\{t>0\}}t^{p-1}\,du\,dt .
$$
Let $Q=[-1,1]^m\times[-2,0]$. For $|u|_\infty\le1/2$ and
$2a<t<1/4$ the last component of the kernel has the same sign
for all $y=(y',0)$. Restricting the integral to $|y'-u|\le t$,
we obtain
$$
 (R_\s^{a,2}\one_Q)_n(u,t)\ge
 \int_{|y'-u|\le t}\frac{t\,dy'}{(t^2+|u-y'|^2)^{(n+1)/2}}
 \gtrsim_n t^{-1}.
$$
Since $(u,t)\notin Q$, integration with respect to
$t^{p-1}\,du\,dt$ gives a lower bound of
$c_{n,p}\int_{2a}^{1/4}dt/t$ for the $p$th power of the
exterior testing ratio. This tends to infinity as $a\to0$.
On the other hand, if we take $[-1,1]^m\times[0,2]$, the
same points are inside the cube and the local test fails.
Both conclusions hold for smooth truncations as well.
To obtain cubes with null boundaries, we translate the first
cube up by $a$ and the second down by $a$. The same estimates
hold on the indicated set of points for $0<a<1/8$.

\step{The two Poisson inequalities}
By duality and positivity it suffices to prove the
$L^p(du;\ell^2)$ to $L^p(\w;\ell^2)$ estimates for the two
families defined, for $f\ge0$, by
$$
 A_Qf(x)=\frac{\one_{Q^c}(x)}{|x-c_Q|^n}\int_Q f\,d\s,\qquad
 B_Qf(x)=\one_Q(x)\int_{Q^c}\frac{f(y)}{|y-c_Q|^n}\,d\s(y).
$$
Indeed, the first family is the adjoint of the one defining
$\PP_{p'}^*$, while the second gives $\PP_p$.
Let $c_Q=(z,h)$ and $s=\ell(Q)$. We denote by $M$ the
Hardy--Littlewood maximal operator on $\R^m$ and set
$M_{q_0}f=(M(|f|^{q_0}))^{1/q_0}$ with $q_0=3/2$.
Let $\beta=m/q_0'>0$.

We first estimate $A_Q f$ for $t>0$. It vanishes on $Q$.
If $Q$ meets the plane and $x\notin Q$, then
$D_x=|x-c_Q|\ge s/2$ and $t\le D_x+s/2$. In particular,
$D_x\gtrsim_n s+t$. The intersection of $Q$ with the plane
has measure at most $s^m$ and lies in the ball $B(u,C_nD_x)$
in $\R^m$. By H\"older's inequality and the definition of
$M_{q_0}$, we have
$$
 A_Q f(u,t)\lesssim_n s^\beta(s+t)^{-1-\beta} M_{q_0}f(u).
$$
If $Q$ does not meet the plane, $A_Q f=0$.

To estimate $B_Q f$, note that for $x\in Q$ and
$y=(y',0)\notin Q$ we have $|y-c_Q|\gtrsim_n s+|h|+|u-y'|$.
Let $l=s+|h|$. We split the integral into the part over
$|u-y'|<l$ and those over $2^jl\le|u-y'|<2^{j+1}l$, $j\ge0$.
Then
$$
 B_Q f(u,t)\lesssim_n \one_{\{0<t\le l\}} l^{-1}Mf(u)
 \qquad(t>0).
$$
In fact, the integral over the ball is at most $C_n l^{-1}Mf(u)$,
and the one over the $j$th annulus is at most
$C_n 2^{-j}l^{-1}Mf(u)$. We note that the two factors depending
on $t$ have uniformly bounded $L^p(t^{p-1}dt)$ norms. For the
first one, the change of variables $t=s\tau$ gives the integral
$\int_0^\infty \tau^{p-1}(1+\tau)^{-p(1+\beta)}\,d\tau<\infty$
since $\beta>0$. For the second one, $l^{-p}\int_0^l t^{p-1}dt=1/p$.

For any family of such factors $\psi_i(t)$, it follows from
Minkowski's inequality in $L^{p/2}(t^{p-1}dt)$ that
$$
 \vn{(\psi_i(t)F_i(u))_i}{p}{\w}
 \le \sup_i\|\psi_i\|_{L^p(t^{p-1}dt)}\,
          \vn{(F_i)_i}{p}{du}.
$$
Since $p/q_0>1$ and $2/q_0>1$, the Fefferman--Stein inequality
\cite{FS} applied to $|f_i|^{q_0}$ with these two exponents
gives the required estimate for $(M_{q_0}f_i)_i$. This proves
both inequalities, since $Mf_i\le M_{q_0}f_i$.

\step{Adjacent cubes}
It remains to verify quadratic weak boundedness. Let $I_i,J_i$
be adjacent cubes of side length $s_i$. For any $0<\rho_i<\rho_i'$
we will show that
$$
 \sum_i |a_i b_i\langle R_\s^{\rho_i,\rho_i'}\one_{I_i},\one_{J_i}\rangle_\w|
 \lesssim_{n,p}\vn{(a_i\one_{I_i})_i}{p}{\s}
                   \vn{(b_i\one_{J_i})_i}{p'}{\w},
$$
where the pairing is vector-valued. We may assume that
$\s(I_i)\w(J_i)>0$. Let $\lambda_i=\sup_{(u,t)\in J_i}t$.
Since $I_i$ meets the plane and the two cubes are adjacent,
$0<\lambda_i\le2s_i$. Hence the vertical interval of $J_i$
contains $[\lambda_i/2,\lambda_i]$ up to endpoints.
Integrating $|K|$ over the plane we obtain
$|R_\s^{\rho_i,\rho_i'}\one_{I_i}(u,t)|\le C_n/t$ for $t>0$,
uniformly in the two radii. The same estimate holds for the
smooth truncations. Thus
$$
 |\langle R_\s^{\rho_i,\rho_i'}\one_{I_i},\one_{J_i}\rangle_\w|
 \lesssim_{n,p} s_i^m\lambda_i^{p-1}
 \lesssim_{n,p}\w(J_i)/\lambda_i .
$$
Let $I_i'$ be the horizontal projection of $I_i$. For $t>0$,
$$
 \lambda_i^{-1}\one_{J_i}(u,t)
 \lesssim_n \lambda_i^{-1}\one_{\{0<t\le\lambda_i\}}
                                  M\one_{I_i'}(u).
$$
Indeed, for $(u,t)\in J_i$ the ball $B(u,C_n s_i)$ contains
$I_i'$. The functions $\lambda_i^{-1}\one_{\{0<t\le\lambda_i\}}$
have uniformly bounded $L^p(t^{p-1}dt)$ norms. Applying the
preceding vector-valued estimate to $|a_i|\one_{I_i'}$ and
then H\"older's inequality with $(|b_i|\one_{J_i})_i$, we
obtain the desired inequality.

Finally, for $1<p<2$ we take the example for $p'$ and interchange
the two measures. This interchanges the two Poisson conditions
and the two exterior tests. Since the kernel is odd, interchanging
$I_i$ and $J_i$ in the preceding inequality gives quadratic weak
boundedness for this pair.
\end{proof}

\bigskip
\noindent\textbf{Acknowledgements.}\par\nopagebreak[4]
Ji Li is supported by the Australian Research Council through grant
DP260100485. Chun-Yen Shen is supported in part by the National
Science and Technology Council of Taiwan through grant
111-2115-M-002-010-MY5. Brett D. Wick is partially supported by the
National Science Foundation under grant DMS-2349868 and by the
Australian Research Council under grant DP260201083.

ChatGPT helped us develop and write parts of the proofs,
in particular the estimates for the change of measure in
Lemma~\ref{lem:tbside}. In reviewing an earlier draft, Claude
pointed out that our argument for affine functions on the line
also applies to the more general kernels in Corollary~\ref{cor:line}.
We also used these tools to check calculations and revise the
text. We have checked all the proofs and take full responsibility
for the paper.

\end{document}